\documentclass[11pt,a4paper,reqno]{amsart}
\usepackage[T1]{fontenc}
\usepackage{lmodern,amsmath,amssymb,mathtools}
\usepackage[expansion=false]{microtype}
\usepackage[margin=29mm,top=29mm,bottom=29mm,headheight=15pt,headsep=8mm]{geometry}
\usepackage{xcolor}
\definecolor{link}{HTML}{174D74}
\usepackage[colorlinks=true,linkcolor=link,citecolor=link,urlcolor=link,bookmarksnumbered=true,
bookmarksdepth=2,linktoc=all,
pdfauthor={Zikang Dong, Qiyu Yang, Shengbo Zhao, Guang-Liang Zhou},
pdftitle={Small values of the Riemann zeta function and Dirichlet L-functions in the strip and on the 1-line}]{hyperref}
\usepackage{fancyhdr}
\allowdisplaybreaks[1]
\newtheorem{thm}{Theorem}[section]
\newtheorem{lem}[thm]{Lemma}
\newtheorem{prop}[thm]{Proposition}
\newtheorem{cor}[thm]{Corollary}
\theoremstyle{remark}
\newtheorem*{rem}{Remark}
\numberwithin{equation}{section}
\newcommand{\dd}{\,\mathrm d}
\newcommand{\eps}{\varepsilon}
\newcommand{\Z}{\mathbb Z}
\newcommand{\R}{\mathbb R}
\newcommand{\E}{\mathbb E}
\newcommand{\PP}{\mathbb P}
\newcommand{\1}{\mathbf 1}
\newcommand{\J}{{\boldsymbol j}}
\newcommand{\K}{{\boldsymbol k}}
\newcommand{\ep}{\boldsymbol e_p}
\newcommand{\D}{\mathcal D}
\newcommand{\HH}{\mathcal H}
\newcommand{\cB}{\mathcal B}
\newcommand{\cP}{\mathcal P}
\newcommand{\cI}{\mathcal I}
\newcommand{\cS}{\mathcal S}
\newcommand{\ip}[2]{\langle #1,#2\rangle}
\newcommand{\Cb}{C_{\rm bin}}
\newcommand{\Cz}{C_{\Z}}
\newcommand{\RE}{\operatorname{Re}}
\newcommand{\meas}{\operatorname{meas}}
\newcommand{\Var}{\operatorname{Var}}
\newcommand{\sech}{\operatorname{sech}}
\newcommand{\Hent}{\mathsf H}
\newcommand{\diag}{\operatorname{diag}}
\newcommand{\iu}{\mathrm i}
\newcommand{\CE}{\mathcal E_\sigma}
\newcommand{\CD}{\mathcal D_\sigma}
\newcommand{\CB}{\mathcal B_\sigma}
\newcommand{\CU}{\mathcal U_\sigma}
\newcommand{\dist}{\mathsf D}
\newcommand{\HHb}{\mathsf H_{\rm b}}
\newcommand{\GG}{\mathsf G}
\newcommand{\PO}{\mathcal P}
\newcommand{\M}{M_\sigma}
\newcommand{\Is}{I_\sigma}
\newcommand{\Iu}{J_\sigma}
\newcommand{\splus}{\{-1,1\}}
\title[Small values in the strip and on the 1-line]{Small values of zeta and \texorpdfstring{$L$}{L}-functions for \texorpdfstring{$1/2<\sigma\le1$}{1/2 < sigma <= 1}}
\makeatletter
\let\amsauthor\author
\renewcommand{\author}[1]{\amsauthor{#1}\g@addto@macro\addresses{\authorname{#1}}}
\renewcommand{\@setaddresses}{%
  \par\bigskip\begingroup\small\raggedright
  \def\author##1{}%
  \def\authorname##1{\par\addvspace{10pt}\noindent\textbf{##1}\par\nobreak}%
  \def\address##1##2{\noindent ##2\par\nobreak}%
  \def\email##1##2{\noindent\href{mailto:##2}{\texttt{##2}}\par}%
  \interlinepenalty\@M
  \addresses\endgroup}
\makeatother

\author{Zikang Dong}
\address{1. School of Mathematical Sciences, Soochow University, Suzhou 215006, P. R. China}
\email{zikangdong@gmail.com}

\author{Qiyu Yang}
\address{2. School of Mathematics and Statistics, Henan Normal University, Xinxiang 453007, CHINA}
\email{qyyang.must@gmail.com}

\author{Shengbo Zhao}
\address{3. School of Mathematical Sciences, Key Laboratory of Intelligent Computing and Applications (Tongji University), Ministry of Education, Tongji University, Shanghai 200092, China}
\email{shengbozhao@hotmail.com}

\author{Guang-Liang Zhou}
\address{4. Department of Applied Mathematics, Nanjing Forestry University, Nanjing 210037, People's Republic of China}
\email{guangliangzhou@126.com}

\date{}
\begin{document}
\begin{abstract}
We estimate how often the Riemann zeta function and Dirichlet $L$-functions take small values for fixed $1/2<\sigma\le1$. Uniformly for $T\ge H\to\infty$ we obtain
\[
 \min_{T\le t\le T+H}|\zeta(1+it)|
 \le \frac{\zeta(2)e^{-\gamma}}{\log_2 H+0.62727}.
\]
The same bound holds with $q$ in place of $H$ for each parity modulo every sufficiently large prime $q$. The denominator gains a term $\log_3 q$ for almost all prime moduli, and the corresponding term for quadratic characters is $\log_4 X$ for fundamental discriminants and $\log_3 X$ under GRH for prime conductors of size $X$.
\end{abstract}
\maketitle

\section{Introduction}
We count small nonzero values of $F=\zeta$ and $F=L(\cdot,\chi)$. The table gives the scales of our thresholds for $-\log|F|$ in the open strip. We write $\log_j$ for the $j$-fold iterated logarithm.
\begin{center}
\small
\renewcommand{\arraystretch}{1.5}
\begin{tabular*}{\linewidth}{@{\extracolsep{\fill}}lll@{}}
\hline
Family & Scale of $-\log|F|$ & Results\\
\hline
$\zeta$, $T^\beta\le t\le T$ & $(\log T)^{1-\sigma}/(\log_2 T)^\sigma$ & \ref{th:zeta}\\
$\zeta$, $T\le t\le T+H$ & $(\log H)^{1-\sigma}/\log_2 H$ & \ref{th:every}--\ref{th:short}\\
Almost all prime moduli $q$ & $(\log q)^{1-\sigma}/(\log_2 q)^\sigma$ & \ref{th:almost}--\ref{th:matrixq}\\
Every large prime modulus $q$ & $(\log q)^{1-\sigma}/\log_2 q$ & \ref{th:every}\\
Fundamental discriminants & $(\log X\log_3 X)^{1-\sigma}/\log_2 X$ & \ref{th:uncond}\\
Prime quadratic conductors (GRH) & $(\log X)^{1-\sigma}/(\log_2 X)^\sigma$ & \ref{th:prime}--\ref{th:signcount}\\
\hline
\end{tabular*}
\end{center}

Through Theorem~\ref{th:short} we fix $1/2<\sigma<1$ and write $\M(Y)=(\log Y)^{1-\sigma}/(\log_2 Y)^\sigma$.

\subsection{Prime quadratic conductors under GRH}
For fundamental discriminants $D$ write $\chi_D(n)=(D/n)$. Let $\nu=\pm1$ and put
\begin{equation}\label{binaryconstant}
 \Is=\int_0^\infty \left(\frac{\sinh u}{u}\right)^{1/\sigma}
 u\sech^2u\,\dd u,\qquad
 \CB=\frac{\Is^\sigma}{1-\sigma}.
\end{equation}
Since $1/\sigma<2$, the integral converges. Put $g(x)=1$ on $(0,1]$ and, for $x>1$, define
\begin{equation}\label{bcurve}
 g(x)=\sech u,\qquad \sinh u=u x^\sigma,\quad u>0 .
\end{equation}
With $0\log0=0$ define
\[
 H(t)=-t\log t-(1-t)\log(1-t),\qquad
 \HHb(v)=H\big((1-\sqrt{1-v^2})/2\big).
\]

\begin{thm}\label{th:prime}
Assume GRH for Dirichlet $L$-functions. Fix $0<\lambda\le1/2$ and $\nu,\epsilon\in\{-1,1\}$. For all sufficiently large $X$, at least $X^{1-\lambda}$ discriminants with $X<\nu D\le2X$, $|D|$ prime and $\chi_D(2)=\epsilon$ satisfy
\begin{equation}\label{secondary}
\epsilon\log |L(\sigma,\chi_D)|\ge \CB\lambda^{1-\sigma}\M(X)
 \left(1+\frac{b_{\sigma,\lambda}-\sigma\log_3 X}{\log_2 X}
 -O_{\sigma,\lambda}\!\left(\frac{(\log_3 X)^2}{(\log_2 X)^2}\right)\right),
\end{equation}
where
\[
 b_{\sigma,\lambda}=\sigma\left(\frac{1}{1-\sigma}-\log\frac{\lambda}{\Is}
       -\frac1{\Is}\int_0^\infty\HHb(g(x))\log x\,\dd x\right).
\]
More precisely, for the unique $y_\lambda>0$ satisfying
$\sum_p\HHb(g(p/y_\lambda))=\lambda\log X$, one has
\begin{equation}\label{implicit}
\epsilon\log |L(\sigma,\chi_D)|\ge
 \sum_p\frac{g(p/y_\lambda)}{p^\sigma}
 +\sum_p\left(-\epsilon\log(1-\epsilon p^{-\sigma})-p^{-\sigma}\right)-o(1).
\end{equation}
\end{thm}

The choices $\epsilon=-1$ and $1$ give small values for $D\equiv5\pmod8$ and large values for $D\equiv1\pmod8$, respectively. The expansion describes the attained thresholds. The asymptotics of the extrema remain open.

\begin{cor}\label{cor:strict}
For $1/2<\sigma<1$ we have $2^{\sigma-1}\CB>(2\log 2)^{\sigma-1}/(1-\sigma)$. Thus at real arguments Theorem~\ref{th:prime} with $\lambda=1/2$ improves the coefficient in Lamzouri \cite[Theorem 1.8]{Lam} for both signs.
\end{cor}

\subsection{Two local constructions for prime conductors}
For $0\le v\le1$ put $J(v)=\log 2-H((1-v)/2)$. A matrix and a convolution on the sign group give the respective costs in
\begin{equation}\label{localcosts}
 C_*(v)=\min\left\{
  \min_{0\le a\le\sqrt{1-v^2}}\left[
  H\left(\frac{1-a}{2}\right)
  -\frac12 H\left(\frac{1-\sqrt{a^2+v^2}}2\right)\right],
 J(\sqrt v)\right\}.
\end{equation}
Put $\Phi(z)=\max_{0\le v\le1}\{zv-C_*(v)\}$ and
\begin{equation}\label{hybconstant}
 I_\sigma^+=\frac{1-\sigma}{\sigma}\int_0^\infty\Phi(x^{-\sigma})\dd x,\qquad
 \mathcal B_\sigma^+=\frac{(I_\sigma^+)^\sigma}{1-\sigma}.
\end{equation}

\begin{thm}\label{th:hybrid}
Under the hypotheses of Theorem~\ref{th:prime} the same counts hold for both signs in \eqref{secondary} with
\[
 \CB\ \longmapsto\ \mathcal B_\sigma^+>\CB,\qquad
 b_{\sigma,\lambda}\ \longmapsto\
 -\sigma\left(\log\frac{\lambda}{I_\sigma^+}
  +\frac{\int_0^\infty\Phi(x^{-\sigma})\log x\dd x}
        {\int_0^\infty\Phi(x^{-\sigma})\dd x}\right).
\]
For both small and large values the first prime sum in the more precise bound can be replaced as follows.
\[
 \sum_p\frac{g(p/y_\lambda)}{p^\sigma}
 \ \longmapsto\
 \inf_{y>0}y^{-\sigma}\left(\lambda\log X+\sum_p\Phi((y/p)^\sigma)\right).
\]
\end{thm}

\begin{thm}\label{th:signcount}
Assume GRH. Let $v:(0,\infty)\to[0,1]$ be a compactly supported step function with
\[
 \int_0^\infty C_*(v(x))\dd x<\frac12,\qquad
 0<c<\int_0^\infty x^{-\sigma}v(x)\dd x,\qquad
 \int_0^\infty J(v(x))\dd x<\tau<1.
\]
For each $\nu,\epsilon\in\{-1,1\}$ at least $X^{1-\tau}$ discriminants with $X<\nu D\le2X$, $|D|$ prime and $\chi_D(2)=\epsilon$ satisfy $\epsilon\log|L(\sigma,\chi_D)|\ge c\M(X)$.
\end{thm}

\subsection{Fundamental discriminants without GRH}
We use $\Theta(u)$ for a quantity between $C_1u$ and $C_2u$, with fixed $0<C_1\le C_2$. With $\mathrm B$ denoting Euler's beta integral, put
\begin{equation}\label{unconditionalconstant}
 \Iu=\frac12\,\mathrm B\left(\frac12+\frac1{2\sigma},1-\frac1{2\sigma}\right),
 \qquad \CU=\frac{(\log 2)^{\sigma-1}\Iu^\sigma}{1-\sigma}.
\end{equation}

\begin{thm}\label{th:uncond}
For either sign $\nu=\pm1$ and fixed $0<c<\CU$,
\begin{multline*}
 \#\left\{X<\nu D\le2X:
   0<|L(\sigma,\chi_D)|\le
    \exp\left(-c\,\frac{(\log X\log_3 X)^{1-\sigma}}{\log_2 X}\right)\right\}\\
 =X\exp\left\{-\Theta_{\sigma,c}\left(\frac{\log X\log_3 X}{\log_2 X}\right)\right\}.
\end{multline*}
The same estimate holds for $D\equiv5\pmod8$. In either case we may take
\[
 c=\CU\left(1-\frac{(1-\sigma)\log_4 X+C_\sigma}{\log_3 X}\right)
\]
for some fixed $C_\sigma>0$, with implied constants depending only on $\sigma$. Section~\ref{sub:smoothsecond} gives an explicit bound on the logarithm of the reciprocal proportion.
\end{thm}

\subsection{The zeta function and characters of a prescribed parity}
For a probability vector $P$ of finite support on $\Z$ put
\[
 \Hent(P)=-\sum_jP_j\log P_j,\qquad
 \GG(P)=\sum_j\sqrt{P_jP_{j+1}},\qquad
 \dist(P)=\frac12\sum_{j,k}|j-k|P_jP_k.
\]
We use profiles $x\mapsto P_x$ that are constant on finitely many intervals and equal to $\delta_0$ outside a compact subinterval of $(0,\infty)$. Define
\begin{equation}\label{entropy}
 \CE=\sup_P\frac{\displaystyle\int_0^\infty x^{-\sigma}\GG(P_x)\dd x}
                    {\displaystyle\left(\int_0^\infty\Hent(P_x)\dd x\right)^{1-\sigma}},
 \qquad
 \CD=\sup_{P\ {\rm symmetric}}\frac{\displaystyle\int_0^\infty x^{-\sigma}\GG(P_x)\dd x}
                    {\displaystyle\left(\int_0^\infty\dist(P_x)\dd x\right)^{1-\sigma}} .
\end{equation}
We require positive denominators and, for $\CD$, the symmetry $P_x(j)=P_x(-j)$. Both quotients are dilation invariant and both suprema are finite and positive (Section~\ref{sec:endpoints}).

Define $\log\zeta$ by horizontal continuation from the right, excluding ordinates of nontrivial zeros.

\begin{thm}\label{th:zeta}
Fix $0<\beta<1$, $0<\kappa\le\min\{1-\beta,\sigma-1/2\}$ and $0<c<\kappa^{1-\sigma}\CE$. For all sufficiently large $T$, uniformly in $\theta\in\R$,
\[
 \meas\{t\in[T^\beta,T]:\RE(e^{-i\theta}\log\zeta(\sigma+it))\ge c\M(T)\}
 \ge T^{1-\kappa}.
\]
For $0<c<\tfrac12\kappa^{1-\sigma}\CE$ this extends to $0<\kappa\le\min\{1-\beta,(2\sigma-1)/(2-\sigma)\}$ unconditionally and to $0<\kappa\le1-\beta$ under RH.
\end{thm}

At $\theta=\pi$ the condition becomes $0<|\zeta(\sigma+it)|\le e^{-c\M(T)}$. For a prime $q$ let $\mathcal X_\nu(q)$ denote the set of nonprincipal characters modulo $q$ with $\chi(-1)=\nu$. Put
\[
 N_\nu(q,c)=\#\{\chi\in\mathcal X_\nu(q):0<|L(\sigma,\chi)|\le e^{-c\M(q)}\}.
\]
In Theorems~\ref{th:almost}--\ref{th:matrixq} the counts hold for each parity outside $O(Q^{1-\delta})$ primes $Q<q\le2Q$, with $\delta>0$ depending on the fixed parameters and profile.

\begin{thm}\label{th:almost}
If $0<\kappa\le\min\{1,2(2\sigma-1)/(2-\sigma)\}$ and $0<c<\kappa^{1-\sigma}\CE$, then $N_\nu(q,c)\ge q^{1-\kappa}$. The full range $0<\kappa\le1$ holds under GRH and unconditionally for $\sigma\ge4/5$.
\end{thm}

We can count more characters by bounding the weight where most of its mass lies. For Haar probability $m$ on $\mathbb T$ define $f_P(z)=|\sum_j\sqrt{P_j}\,z^j|^2$ and $\mathsf K(P)=\int_{\mathbb T}f_P\log f_P\dd m$. Write
\[
 H_*=\int_0^\infty\Hent(P_x)\dd x,\qquad
 K_*=\int_0^\infty\mathsf K(P_x)\dd x,\qquad
 J_*=\int_0^\infty x^{-\sigma}\GG(P_x)\dd x.
\]

\begin{thm}\label{th:typical-entropy}
Suppose $H_*<1$ and $K_*<2(2\sigma-1)/(2-\sigma)$. For $0<c<J_*$ and $K_*<\tau<1$, we have $N_\nu(q,c)\ge q^{1-\tau}$. Under GRH the condition $K_*<2(2\sigma-1)/(2-\sigma)$ may be omitted.
\end{thm}

Let $R$ be a real positive semidefinite matrix of trace one on a finite subset of $\Z$, extended by zeros. Write $P$ for its diagonal and $S(R)$ for the entropy of its eigenvalues. Set $H_c(R)=\Hent(P)-S(R)/2$, $G_c(R)=\sum_jR_{j,j+1}$ and
\[
 \mathcal E_\sigma^+=\sup_R
 \frac{\int_0^\infty x^{-\sigma}G_c(R_x)\dd x}
      {(\int_0^\infty H_c(R_x)\dd x)^{1-\sigma}},
\]
using finite step profiles with $R_x=\delta_0\delta_0^t$ off the support and positive denominator.

\begin{thm}\label{th:matrixq}
We have $\CE<\mathcal E_\sigma^+\le 2^{1-\sigma}\CE$. The bound $N_\nu(q,c)\ge q^{1-\kappa}$ holds unconditionally for
\[
 0<\kappa\le \min\left\{1,\max\left\{\sigma,\frac{2(2\sigma-1)}{2-\sigma}\right\}\right\},
 \qquad 0<c<\kappa^{1-\sigma}\mathcal E_\sigma^+.
\]
Under GRH one may take $0<\kappa\le1$. Theorem~\ref{th:typical-entropy} holds also with
\[
 \Hent(P_x)\longmapsto H_c(R_x),\qquad
 \GG(P_x)\longmapsto G_c(R_x),\qquad
 f_{P_x}(z)\longmapsto\sum_{j,k}(R_x)_{jk}z^{k-j}.
\]
For either type of profile, the single hypothesis $H_*<\sigma$ may replace the two initial conditions on $H_*$ and $K_*$. The bounds on $c$ and $\tau$ are unchanged.
\end{thm}

To refine $\dist(P)$, write $V_j=(\sum_{i<j}P_i)(\sum_{i\ge j}P_i)$. Counting the cuts between two independent samples gives $\dist(P)=\sum_jV_j$. For each $V_j>0$ choose $\eta_j\ge0$. With $\rho(t)=2t/\sqrt{1+4t^2}$ put
\[
 D_*(P,\boldsymbol\eta)=\sum_{V_j>0}(1-\rho(\eta_j))V_j,\qquad
 G_*(P,\boldsymbol\eta)=\sum_{V_j>0}\sqrt{P_{j-1}P_j}\,e^{-\eta_j^2/V_j}.
\]
For the same symmetric profiles, with parameters constant on each interval and positive denominator, set
\begin{equation}\label{eq:spherequotient}
 \mathcal D_\sigma^+=
 \sup_{P,\boldsymbol\eta}
 \frac{\displaystyle\int_0^\infty x^{-\sigma}
        G_*(P_x,\boldsymbol\eta_x)\dd x}
      {\displaystyle\left(\int_0^\infty
        D_*(P_x,\boldsymbol\eta_x)\dd x\right)^{1-\sigma}}.
\end{equation}
Zero parameters recover $\CD$. Section~\ref{sec:transfer} proves $\CD<\mathcal D_\sigma^+<\infty$.

\begin{thm}\label{th:every}
Fix $0<c<\mathcal D_\sigma^+$. For every sufficiently large $T$ and every sufficiently large prime $q$ we have
\begin{align*}
 \meas\big\{t\in[T,2T]:0<|\zeta(\sigma+it)|\le e^{-c(\log T)^{1-\sigma}/\log_2 T}\big\}
 &=T\exp\{-\Theta_{\sigma,c}(\log T/\log_2 T)\},\\
 \#\big\{\chi\in\mathcal X_\nu(q):0<|L(\sigma,\chi)|\le e^{-c(\log q)^{1-\sigma}/\log_2 q}\big\}
 &=q\exp\{-\Theta_{\sigma,c}(\log q/\log_2 q)\}.
\end{align*}
\end{thm}

\begin{thm}\label{th:short}
Fix $\epsilon>0$ and $0<c<\mathcal D_\sigma^+$. For $T^{\frac{2546}{4053}(1-\sigma)+\epsilon}\le H\le T$ we have uniformly
\[
 \meas\{t\in[T,T+H]:0<|\zeta(\sigma+it)|\le e^{-c(\log H)^{1-\sigma}/\log_2 H}\}
 =H\exp\{-\Theta_{\sigma,c,\epsilon}(\log H/\log_2 H)\}.
\]
Under RH this holds for $(\log T)^{2(1-\sigma)/(\sigma-1/2)+\epsilon}\le H\le T$.
\end{thm}

\subsection{Small values on the 1-line}\label{sec:oneline}
The choice $p^{-it}\approx-1$ or $\chi(p)\approx-1$ leads to $\prod_{p\le y}(1+1/p)^{-1}\sim\zeta(2)e^{-\gamma}/\log y$, where $\gamma$ is Euler's constant. The next two results give the same additive constant.

\begin{thm}\label{one:zeta}
For fixed $c\le0.62727$, uniformly for $T\ge H\to\infty$,
\[
 \meas\left\{t\in[T,T+H]:|\zeta(1+it)|\le\frac{\zeta(2)e^{-\gamma}}{\log_2 H+c}\right\}
 =H\exp\{-\Theta_c(\log H/\log_2 H)\}.
\]
\end{thm}

\begin{thm}\label{one:fixed}
For fixed $c\le0.62727$ and either parity, as $q$ tends to infinity through primes,
\[
 \#\left\{\chi\in\mathcal X_\nu(q):|L(1,\chi)|\le\frac{\zeta(2)e^{-\gamma}}{\log_2 q+c}\right\}
 =q\exp\{-\Theta_c(\log q/\log_2 q)\}.
\]
\end{thm}

Taking $c=0.62727$ gives the bounds in the abstract. We can also require small values throughout a neighborhood of each selected point.

\begin{cor}\label{one:interval}
Fix $a,\eta>0$ and a real $c$ with $c+a^2/4<0.62727$. For $r=a/(\log_2 H)^{3/2}$,
\begin{multline*}
 \meas\left\{T+r\le u\le T+H-r:
 \max_{|w|\le r}|\zeta(1+i(u+w))|
 \le\frac{\zeta(2)e^{-\gamma}}{\log_2 H+c}\right\}\\
 =H\exp\left\{-\Theta_{c,a,\eta}\left(\frac{\log H}{\log_2 H}\right)\right\}.
\end{multline*}
This holds uniformly for $(\log T)^{2+\eta}\le H\le T$ unconditionally and for $(\log_2 T)^{1+\eta}\le H\le T$ under RH.
\end{cor}

\subsection{Secondary terms on the 1-line}
Fix $\eps>0$ and put
\[
 \Cb=\gamma+2\log\frac{2\Gamma(3/4)}{\Gamma(1/4)},\qquad
 \Cz=\Cb+3\log 2-2\sqrt2\log(1+\sqrt2).
\]

\begin{thm}\label{one:almost}
Fix $0<\lambda<1$. With at most $O_{\lambda,\eps}(Q^\lambda)$ exceptions among the primes $Q<q\le2Q$, each parity satisfies
\[
 \#\left\{\chi\in\mathcal X_\nu(q):
 |L(1,\chi)|\le
 \frac{\zeta(2)e^{-\gamma}}{\log_2 q+\log_3 q+\Cz+\log\lambda-\eps}\right\}
 \ge Q^{1-\lambda}.
\]
For almost all primes $q$ the minimum over $\mathcal X_\nu(q)$ thus satisfies the same upper bound with $\log\lambda$ omitted (use $\eps/2$ and $e^{-\eps/2}<\lambda<1$).
\end{thm}

\begin{thm}\label{one:quad}
For either sign $\nu=\pm1$,
\begin{multline*}
 \#\left\{X<\nu D\le2X:
 L(1,\chi_D)\le
 \frac{\zeta(2)e^{-\gamma}}{\log_2 X+\log_4 X+\log(2/\log2)-\eps}\right\}\\
 =X\exp\left\{-\Theta_\eps\left(\frac{\log X\log_3 X}{\log_2 X}\right)\right\}.
\end{multline*}
The same estimate holds upon restricting to $D\equiv5\pmod8$.
\end{thm}

For prime conductors the two costs in \eqref{localcosts} give a further positive shift. With $\Phi$ from \eqref{hybconstant} and $\HHb$ as in Section~1.1, put
\begin{equation}\label{one:gap}
 \Delta_{\rm b}
 =\int_0^\infty\left[\Phi(1/x)-
   \max_{0\le v\le1}\left\{\frac vx-\HHb(v)\right\}\right]\dd x .
\end{equation}
Section~\ref{one:profiles} proves $0<\Delta_{\rm b}<\infty$.

\begin{thm}\label{one:grh}
Assume GRH for Dirichlet $L$-functions. For $0<\lambda\le1/2$ fixed and $\nu=\pm1$,
\[
 \#\left\{\substack{X<\nu D\le2X,\ |D|\ {\rm prime}\\D\equiv5\pmod8}:
 L(1,\chi_D)\le\frac{\zeta(2)e^{-\gamma}}
 {\log_2 X+\log_3 X+\Cb+\Delta_{\rm b}+\log(2\lambda)-\eps}\right\}
 \ge X^{1-\lambda}.
\]
\end{thm}
The binary construction omits $\Delta_{\rm b}$. Section~\ref{one:profiles} also gives
$\lim_{\sigma\uparrow1}(2^{\sigma-1}\mathcal B_\sigma^+-1/(1-\sigma))=\Cb+\Delta_{\rm b}$.
At $\sigma=1$ we need a separate argument since a bounded error in the logarithm would obscure the shift.

\subsection{A pointwise bound under RH}\label{sec:lastintro}
\begin{thm}\label{one:rh}
Assume RH. As $t\to\infty$,
\begin{align*}
 e^{-\gamma}\max\left\{\frac{\zeta(2)}{|\zeta(1+it)|},|\zeta(1+it)|\right\}
 &\le 2\log_2 t\,\exp\left(-\frac1{2\log_2 t}\right)
        +O\left(\frac{(\log_2 t)^5}{\log t}\right),\\
 \left|\frac{\zeta'}{\zeta}(1+it)\right|
 &\le 2\log_2 t-\gamma-1+O\left(\frac{(\log_2 t)^4}{\log t}\right).
\end{align*}
\end{thm}

Thus $\zeta(2)e^{-\gamma}/\min_{T\le t\le2T}|\zeta(1+it)|$ is at least $\log_2 T+0.62727$ unconditionally by Theorem~\ref{one:zeta}, and at most $2\log_2 T-1+1/(4\log_2 T)-1/(24(\log_2 T)^2)+O((\log_2 T)^{-3})$ under RH.

\subsection{Context and strategy}
Lamzouri \cite{Lam} studied large deviations in the strip for zeta and several families of $L$-functions. His Theorem~1.8 includes nonreal arguments. Our comparison at real $\sigma$ concerns the same characters since $\chi_D(n)=(n/|D|)$ for prime $|D|$ by reciprocity. For the directional maximum of $\log\zeta$, Jaskari \cite[Theorem~1.1, Eqs.~(4)--(5)]{Jas} obtained the scale $\M(T)$ with coefficient $\upsilon(\sigma)\kappa^{1-\sigma}\sqrt{|\log(2\sigma-1)|}$ and bounded $\upsilon(\sigma)$ from below up to an absolute constant. Theorem~\ref{th:zeta} gives a measure estimate at this scale with the entropy quotient \eqref{entropy}. See also Dong and Wei \cite{DW} for zeta and Lamzouri \cite{LamF} for characters of fixed order.

Granville and Soundararajan \cite[Eq.~(1.1b), Theorems~1 and~3]{GSz} studied the distributions on the 1-line for zeta and characters modulo a prime. Their conjecture
\[
 \max_{T\le t\le2T}\frac{\zeta(2)e^{-\gamma}}{|\zeta(1+it)|}
 =\log_2 T+\log_3 T+C_1+o(1)
\]
predicts a growing second term beyond the constant in Theorem~\ref{one:zeta}. See Dong \cite{Dong} for the upper tail and Vaughan \cite{Vaughan} for small $L(1,\chi)$. Under RH, Theorem~\ref{one:rh} refines the lower-order terms in the explicit bounds of Chirre and Molero Ravines \cite[Theorems~2 and~3]{CM} asymptotically, without an explicit starting height.

For fundamental discriminants \cite[Theorem~4]{GSq} reaches $\log_2 X+\log_4 X-O(1)$ unconditionally. Theorem~\ref{one:quad} gives the order of the logarithm of the reciprocal proportion at the shift $\log(2/\log2)-\eps$, for each sign and even with $D\equiv5\pmod8$. Under GRH, Theorem~\ref{one:grh} at $\lambda=1/2$ improves the limiting shift $-\log(2\log 2)$ of \cite[Theorem~5a]{GSq}. Indeed \eqref{one:Ab} and the strict form of Jensen's inequality give
$\Cb+\log2=-\int_0^1\log\HHb'(v)\dd v>-\log(\log2)$, and $\Delta_{\rm b}>0$.

We use Soundararajan's resonance method \cite{Sound}. An unramified prime flips a binary coordinate for quadratic characters and translates an exponent on $\Z$ for general characters. In the first case we control Fourier coefficients for prime conductors under GRH and product sizes for fundamental discriminants. In the second we use entropy on averaging over moduli and mean distance for a prescribed modulus or interval.

Sections~\ref{sec:input}--\ref{sec:endpoints} treat the open strip. Sections~\ref{sec:reduction}--\ref{sec:upper} treat the 1-line using the kernels of Section~\ref{one:kernels} and Appendix~\ref{app:cert}. Section~\ref{sec:limit} bounds the scope of the distance argument. Section~\ref{one:pointwise} proves Theorem~\ref{one:rh} independently.

\section{Analytic input and weights}\label{sec:input}
Throughout Sections~\ref{sec:input}--\ref{sec:endpoints} take $1/2<\sigma<1$ and $Y=T,q,Q$ or $X$, using $Q$ for averages over primes $Q<q\le2Q$. Put $L=\log Y$, $\ell=\log L$, $h=\log\ell$ and $z=L^A$ with $A$ sufficiently large. Implied constants may depend on fixed parameters.

\begin{lem}\label{lem:approx}
Fix $1/2<\alpha<\sigma$ and write $\eta_\alpha=(2\alpha-1)/(2-\alpha)$. For sufficiently large $A$ the approximation
\begin{equation}\label{approx}
 \log F=\sum_{p^j\le z}\frac{f(p)^j}{jp^{j\sigma}}+O(L^{-2})
\end{equation}
holds with the following exceptions. The logarithm is continued from the right.
\begin{enumerate}
\item Fix $0<\beta<1$. For $F=\zeta(\sigma+it)$, $f(n)=n^{-it}$, $T^\beta\le t\le2T$, the exceptional measure is at most $T^{1-\eta_\alpha+o(1)}$.
\item For $F=L(\sigma,\chi)$ and $f=\chi$ there are at most $q^{1-\eta_\alpha+o(1)}$ exceptional nonprincipal characters modulo a given prime $q$. Over all primes $Q<q\le2Q$ there are at most $Q^{2-2\eta_\alpha+o(1)}$ exceptions in total.
\item For $F=L(\sigma,\chi_D)$ and $f=\chi_D$ there are at most $X^{1-\eta_\alpha+o(1)}$ exceptional fundamental discriminants with $X<\nu D\le2X$.
\end{enumerate}
Under RH or GRH as appropriate there are no exceptions in the corresponding assertion. For the convention in Theorem \ref{th:zeta}, a null set of ordinates may always be removed.
\end{lem}

\begin{proof}
Exclude a zero of real part $>\alpha$ within $z+2$ of the target ordinate. For zeta, $T^\beta>z+3$ also excludes the pole. With intermediate abscissa $\alpha+1/\log z$, the error in \cite[Lemmas 2.2 and 2.3]{Lam} is $\ll L(\log z)^2 z^{\alpha-\sigma}$, sufficient for $A>4/(\sigma-\alpha)$. The same argument applies to primitive characters of conductor $|D|$ as in \cite[\S5]{Lam}. Indeed Borel--Carath\'eodory on disks centered at $2+iv$ of radius approaching $2-\alpha$ gives $|\log L(b+iv,\chi)|\ll L/(b-\alpha)$ for $\alpha<b\le2$, $|v|\le z$. In Perron's formula for $\log L(\sigma+w,\chi)z^w/w$, shift from $1-\sigma+1/\log z$ to $\alpha-\sigma+1/\log z$ at height $z$. A half-integer cutoff within one of $z$ gives truncation error $O(z^{-\sigma}\log z)$, and the horizontal sides contribute $O(L z^{-\sigma}\log z)$. The vertical integral gives the stated error.

Set $U=z+2=Y^{o(1)}$ and $b=1-\eta_\alpha=3(1-\alpha)/(2-\alpha)$. Ingham \cite{Ingham} gives $N(\alpha,3T)\ll T^b(\log T)^5$, each zero costing $O(U)$ in length. Montgomery's bounds \cite[Ch.~12]{Mont} for a fixed modulus and for primitive characters of conductor at most $2Q$ are $(qU)^b$ and $(Q^2U)^b$ up to logarithmic factors. For $\alpha\ge4/5$ the exponent $2(1-\alpha)/\alpha$ in the second bound is at most $b$. For fundamental discriminants use Heath-Brown \cite{HB} (see also \cite[\S5]{Lam}),
\[
 \sum_{|D|\le2X}^{\flat}N(\alpha,U,\chi_D)
 \ll_\eps (XU)^\eps X^b U^{(3-2\alpha)/(2-\alpha)} .\qedhere
\]
\end{proof}

Since $2\sigma>1$, \eqref{approx} gives $-\log|F|=P(f)+O_\sigma(1)$ off the exceptional set, where $P(f)=-\RE\sum_{p\le z}f(p)p^{-\sigma}$. The following lemma removes the weight.

\begin{lem}\label{lem:extraction}
On a probability space with measure $\mu$, suppose $0\le W\le N$, $\E_\mu W=1+o(1)$, and $|P|\le M$. Outside a set $\cB$ suppose $F\ne0$ and $|P+\log|F||\le E$. If $|v|\le M$ and
\[
 \E_\mu((P-v)W)\ge\Delta>0,\qquad
 E+NM\mu(\cB)=o(\Delta),
\]
then $\mu\{0<|F|\le e^{-v}\}\gg \Delta/(NM)$.
\end{lem}
\begin{proof}
Off $\cB$ we have $P-v\le E$ when $|F|>e^{-v}$. Hence
\[
 \Delta\le E\E_\mu W+2NM\big(\mu(\cB)+\mu\{0<|F|\le e^{-v}\}\big).
 \qedhere
\]
\end{proof}

\medskip\noindent\emph{Binary correlations.}
Fix $\chi_D(2)$ and let $\PO$ consist of odd primes $p\le z$ with $\chi_D(p)\in\splus$ throughout the average. For $0<t_p\le1/2$ give $S\subseteq\PO$ probability $a_S^2=\prod_{p\in S}t_p\prod_{p\in\PO\setminus S}(1-t_p)$, with $a_S>0$, and set $n_S=\prod_{p\in S}p$. For $\cS\ne\varnothing$ let $u$ be the normalized restriction of $a$ to $\cS$, extended by zero. Then $\|u-a\|_2^2=2-2(\sum_{S\in\cS}a_S^2)^{1/2}\le2\sum_{S\notin\cS}a_S^2$. Cauchy--Schwarz gives
\begin{equation}\label{weight}
 W_\epsilon(D)=\left|\sum_{S\in\cS}\epsilon^{|S|}u_S\chi_D(n_S)\right|^2
 \le |\cS|=N\qquad(\epsilon=\pm1).
\end{equation}
Suppose $|\E_\mu\chi_D(m)|\le E_0$ whenever $m>1$ is $n_{S\triangle T}$ or the product of primes of odd multiplicity in $pn_{S\triangle T}$ for $S,T\in\cS$ and odd $p\le z$. Then
\begin{align}
 \E_\mu W_\epsilon&=1+O(NE_0),\notag\\
 \epsilon\E_\mu(\chi_D(p)W_\epsilon)
 &=\begin{cases}
 2\sqrt{t_p(1-t_p)}+O(NE_0+\|u-a\|_2),&p\in\PO,\\
 O(NE_0),&2<p\le z,\ p\notin\PO .
 \end{cases}\label{binarymean}
\end{align}
Indeed nonsquares cost at most $E_0(\sum_S u_S)^2\le NE_0$. A square $pn_Sn_T$ requires $p\in\PO$ and $T=S\triangle\{p\}$, giving sign $\epsilon$. The flip preserves the norm, so replacing $u$ by $a$ in this correlation costs at most $2\|u-a\|_2$, and $\sum_S a_Sa_{S\triangle\{p\}}=2\sqrt{t_p(1-t_p)}$.

\section{Binary entropy and prime conductors}\label{sec:grh}
\subsection{The variational identity}
For $v=\sech u$ we have $\HHb(v)=\log(2\cosh u)-u\tanh u$ and $\HHb'(v)=u/\sinh u$. As $v$ increases from zero to one, so does $\HHb'(v)$. Thus $g$ in \eqref{bcurve} uniquely maximizes $x^{-\sigma}v-\HHb(v)$ on $[0,1]$. As $x\to\infty$, $u\asymp_\sigma\log x$ gives
\begin{equation}\label{tails}
 g(x)\ll_\sigma \frac{x^{-\sigma}}{\log x},\qquad
 \HHb(g(x))\ll_\sigma \frac{x^{-2\sigma}}{\log x}.
\end{equation}

Let $x(v)=\HHb'(v)^{-1/\sigma}$ for $0<v<1$. Integrating over the region $v<g(x)$ gives
\begin{align}
 \int_0^\infty\HHb(g(x))\dd x
 &=\int_0^1\HHb'(v)x(v)\dd v
 =\int_0^1\HHb'(v)^{-(1-\sigma)/\sigma}\dd v=\Is,\notag\\
 \int_0^\infty x^{-\sigma}g(x)\dd x&=\frac{\Is}{1-\sigma}.\label{binaryintegrals}
\end{align}
The first identity agrees with \eqref{binaryconstant} by the change $v=\sech u$. For any measurable profile $0\le f\le1$ with positive finite cost $\int\HHb(f)$, dilate its argument so that its cost equals $\Is$. Integrating the pointwise maximizing inequality proves
\begin{equation}\label{bestbinary}
 \sup_f\frac{\int_0^\infty x^{-\sigma}f(x)\dd x}
 {(\int_0^\infty\HHb(f(x))\dd x)^{1-\sigma}}=\CB .
\end{equation}
Compactly supported step functions suffice by truncating and approximating $g$.

\begin{proof}[Proof of Corollary \ref{cor:strict}]
Since $\HHb'$ is nonconstant with integral $\log2$ on $[0,1]$, strict convexity in \eqref{binaryintegrals} gives $\Is>(\log2)^{-(1-\sigma)/\sigma}$. This improves on $f=\1_{(0,1]}$ in \eqref{bestbinary}.
\end{proof}

\subsection{Fourier coefficients of the weight}
On the uniform sign group put $x_S=\prod_{p\in S}x_p$, $\widehat W(S)=\E W(x)x_S$ and $\|\widehat W\|_1=\sum_S|\widehat W(S)|$. We take logarithms only on atoms of positive mass.

\begin{lem}\label{lem:hyb}
Assign to at most $L^A$ coordinates gains $v_p\in[0,1]$ and choose one of the constructions in \eqref{localcosts} on each. Write $B$ for the sum of the chosen costs, assumed $O(L)$, and $r=\sqrt L\,\ell^3$. One may also use any admissible $a$ in the matrix construction and pay its displayed cost. There is a nonnegative function $W$ of mean one satisfying
\[
 \|\widehat W\|_1\le e^{B+4r},\quad
 \widehat W(\{p\})=v_p+O(e^{-c\ell^2}),\quad
 \widehat W(\{p,p'\})=v_pv_{p'}+O(e^{-c\ell^2})\quad(p\ne p')
\]
for some $c>0$. The function is invariant under permutations within groups using identical local data.
\end{lem}
\begin{proof}
It suffices to multiply the two weights on disjoint coordinate sets, since Fourier coefficients factor. On the matrix coordinates form the positive semidefinite matrix of trace one
\[
 R=\bigotimes_p\tfrac12\begin{pmatrix}1+a_p&v_p\\v_p&1-a_p\end{pmatrix}.
\]
Its diagonal and spectral entropies are $H_0=\sum_p H((1-a_p)/2)$ and $S_0=\sum_p H((1-\sqrt{a_p^2+v_p^2})/2)$, with $S_0\le H_0\le2B$.

In either product distribution the information $-\log p$ of an atom of mass $p$ deviates from its mean by at most $r$ outside mass $O(e^{-c\ell^2})$. Indeed, truncating the local information at $\ell^2$ affects a set of mass at most $2L^Ae^{-\ell^2}$ and changes the mean by at most $2L^A\ell^2e^{-\ell^2}$. The capped variances sum to $O(L\ell^2)$, so Bernstein's inequality applies.

Let $P$ project onto the coordinates with diagonal entry at least $e^{-H_0-r}$, and let $R_1$ be obtained by deleting the eigenvalues of $R$ larger than $e^{-S_0+r}$. Set $R_2=PR_1P$. The trace norm of $R-R_2$ is $O(e^{-c'\ell^2})$. In fact $R-R_1$ is positive with this trace bound, and
\[
 \|R_1-PR_1P\|_1\le2\sqrt{\operatorname{tr}((1-P)R_1)}
 \le2\sqrt{\operatorname{tr}((1-P)R)}
\]
by factoring through $R_1^{1/2}$ and applying the Hilbert--Schmidt inequality. Here $\|\cdot\|_1$ for matrices denotes trace norm. Normalize $R_2$ to trace one, obtaining $R_3$. For the column $b(x)=(x_S)_S$ use $W_1(x)=b(x)^tR_3b(x)$. It has mean one. Each Fourier coefficient is $\operatorname{tr}(R_3 U_S)$, where $U_S$ flips precisely the coordinates in $S$. Replacing $R_3$ by $R$ costs at most their trace distance and yields exactly $\prod_{p\in S}v_p$.

There are at most $e^{H_0+r}$ retained coordinate indices. Cauchy--Schwarz and the bound on the surviving eigenvalues give
\[
 \|\widehat W_1\|_1\le\sum_{i,j}|(R_3)_{ij}|
 \le e^{H_0+r}\sqrt{\operatorname{tr}(R_3^2)}
 \le (1+o(1))e^{H_0-S_0/2+3r/2}.
\]

On the remaining coordinates use the density $w(x)=\prod_p(1+\sqrt{v_p}\,x_p)$. Under this law $\log w$ has mean $B_2=\sum_p J(\sqrt{v_p})$ and variance $O(B_2)$, since $\tfrac12\sum_\pm(1\pm b)\log^2(1\pm b)\ll J(b)$ by Taylor expansion at zero and continuity. Each centered summand is bounded above by $\log2$. One-sided Bernstein therefore bounds the mass of $\log w>B_2+r$ by $O(e^{-c\ell^2})$. Delete this set and normalize to $w_0$. The density $W_2=w_0*w_0$ has coefficients $\widehat w_0(S)^2=\prod_{p\in S}v_p+O(e^{-c'\ell^2})$ by $L^1$ approximation. Parseval gives $\|\widehat W_2\|_1=\E w_0^2\le\|w_0\|_\infty\le(1+o(1))e^{B_2+r}$. Both weights preserve the stated symmetries.
\end{proof}

\subsection{Optimization and the secondary term}\label{sec:costs}
Write $C_{\rm mat}$ and $C_{\rm conv}$ for the first and second entries of the minimum in \eqref{localcosts}. The continuous cost $C_*$ vanishes at zero. It satisfies $C_*(v)\le\HHb(v)$ by taking $a=\sqrt{1-v^2}$, and $C_*(v)\gg v^2\log(e/v)$ for $0<v\le1$. For the latter inequality use $C_{\rm mat}\ge\HHb/2$ and $J(\sqrt v)\ge v/2$. In fact $C_{\rm mat}(v)<\HHb(v)$ for $0<v<1$. Set $\sqrt{a^2+v^2}=1-\delta$ with small positive $\delta$. The diagonal entropy increases by $O_v(\delta)$ while the subtraction is $\gg\delta\log(1/\delta)$. Also $C_{\rm conv}(1-\delta)=\log2-(\delta/4)\log(1/\delta)+O(\delta)$ whereas $\HHb(1-\delta)=\log2-\delta+O(\delta^2)$.

Let $g_+(x)$ be the largest maximizer in $\Phi(x^{-\sigma})$ and put $c_+(x)=C_*(g_+(x))$. Comparing the maximizing inequalities shows both functions are nonincreasing. At infinity $g_+(x)\ll x^{-\sigma}/\log x$ by the lower bound on $C_*$, and $c_+(x)\le x^{-\sigma}g_+(x)$. Since $\Phi(z)\le z$ and $\Phi'(x^{-\sigma})=g_+(x)$ almost everywhere by convexity, integration by parts gives
\[
 \int_0^\infty\Phi(x^{-\sigma})\dd x
 =\sigma\int_0^\infty x^{-\sigma}g_+(x)\dd x,\qquad
 \int_0^\infty c_+(x)\dd x=I_\sigma^+ .
\]
The smallest maximizer agrees almost everywhere. For $\HHb$ we get $\Is$ by \eqref{binaryintegrals}. The strict cost decrease at $g(x)$ for $x>1$ proves $\mathcal B_\sigma^+>\CB$.

For $B>0$ take the first $y$ with $\sum_p c_+(p/y)\ge B$. The sum increases from zero to infinity. Compactness, monotonicity and locally uniform tail convergence identify its right and left limits with the sums for the largest and smallest maximizers, respectively. Take the largest if equality holds. Otherwise start with the smallest and switch tied primes one at a time until the next switch would exceed $B$. This takes finitely many steps even with infinitely many ties. Each increment is at most $\log2$, so the chosen $v_p$ satisfy $B-\log2\le B'=\sum_p C_*(v_p)\le B$.
For any other gains $w_p\in[0,1]$ of total cost at most $B$, pointwise maximization at each scale gives
\[
 \sum_p\frac{w_p}{p^\sigma}
 \le\inf_{u>0}u^{-\sigma}\left(B+\sum_p\Phi((u/p)^\sigma)\right)
 =:\mathcal V_\sigma(B).
\] The chosen maximizers give
\begin{equation}\label{hybsqueeze}
 \mathcal V_\sigma(B)-y^{-\sigma}\log2
 \le \sum_p p^{-\sigma}v_p
 =y^{-\sigma}\left(B'+\sum_p\Phi((y/p)^\sigma)\right)
 \le\mathcal V_\sigma(B).
\end{equation}

We use the following form of the prime number theorem for nonnegative decreasing $f$ satisfying $f(x)\ll x^{-\sigma}$ at zero and $f(x)\ll x^{-2\sigma}\log(2x)$ at infinity.
\begin{equation}\label{pnt2}
 \sum_p f(p/y)=\frac y{\log y}
 \left(\int_0^\infty f(x)\dd x
 -\frac{\int_0^\infty f(x)\log x\dd x}{\log y}
 +O_f((\log y)^{-2})\right).
\end{equation}
The ranges $p<\sqrt y$ and $p>y^{3/2}$ give power savings, as do the corresponding integrals with up to two logarithmic factors. On the intervening dyadic blocks, partial summation costs $\ll y e^{-c\sqrt{\log y}}\sum_a a f(a)$ for dyadic left endpoints $a$ on the $x$-scale. The sum is bounded by monotonicity and integrability. Expanding $1/(\log y+\log x)$ gives \eqref{pnt2}.

With $r=\sqrt L\,\ell^3$ and $B=\lambda L+O(r)$, \eqref{pnt2} for the two extreme costs gives $u=yI_\sigma^+/(\lambda L\ell)=1+O(h/\ell)$. Let $m_\sigma^+$ be the mean of $\log x$ with density proportional to $\Phi(x^{-\sigma})$. At $B=\lambda L$, \eqref{pnt2} and \eqref{hybsqueeze} give
\begin{align*}
 \frac{\ell^\sigma\mathcal V_\sigma(\lambda L)}
      {(\lambda L)^{1-\sigma}\mathcal B_\sigma^+}
 &=(1-\sigma)u^{-\sigma}+\sigma u^{1-\sigma}\\
 &\quad-\sigma u^{1-\sigma}\frac{h+\log(\lambda/I_\sigma^+)+m_\sigma^+}{\ell}
   +O(h^2/\ell^2)\\
 &=1-\sigma\frac{h+\log(\lambda/I_\sigma^+)+m_\sigma^+}{\ell}
   +O(h^2/\ell^2).
\end{align*}
In the last step we used $(1-\sigma)u^{-\sigma}+\sigma u^{1-\sigma}=1+O_\sigma((u-1)^2)$. The loss from using the maximizing choices at $B=\lambda L-6r$ instead of $\lambda L$ is at most $(6r+\log2)y^{-\sigma}=o(1)$ by the same comparison at the reduced scale.

For the binary cost $\HHb$ the same calculation applies with $\Phi_{\rm b}(z)=\max_{0\le v\le1}\{zv-\HHb(v)\}$ and $I_\sigma^+$ replaced by $\Is$. In this case $\sum_p\HHb(g(p/y))$ is continuous and strictly increasing from zero to infinity by \eqref{tails} and the terms $p>y$. At $B=\lambda L$ the cost is attained exactly at $y=y_\lambda$, so $\mathcal V_\sigma(\lambda L)=\sum_p p^{-\sigma}g(p/y_\lambda)$. For the logarithmic moment, put $m_\sigma=\Is^{-1}\int_0^\infty\HHb(g(x))\log x\dd x$. Integrating as in \eqref{binaryintegrals}, the normalized log moments of $\HHb(g(x))$ and $x^{-\sigma}g(x)$ are the means of $\log x(v)-1$ and $\log x(v)-1/(1-\sigma)$ under $x(v)^{1-\sigma}\dd v/\Is$. Subtraction with the masses in \eqref{binaryintegrals} gives
\[
 \frac{\int_0^\infty\Phi_{\rm b}(x^{-\sigma})\log x\dd x}
      {\int_0^\infty\Phi_{\rm b}(x^{-\sigma})\dd x}
 =m_\sigma-\frac1{1-\sigma}.
\]
This gives exactly $b_{\sigma,\lambda}$ in \eqref{secondary}.

\subsection{Application to quadratic characters}
\begin{proof}[Proof of Theorems~\ref{th:prime} and~\ref{th:hybrid}]
Give $D=\nu q$ weight proportional to $\log q$ for primes $X<q\le2X$ with $D\equiv5$ or $1\pmod8$ according as $\epsilon=-1$ or $1$. For odd squarefree $m>1$ all twists of $(\cdot/m)$ modulo $8$ are nonprincipal. Thus GRH and $\chi_D(m)=(\nu/m)(q/m)$ give $|\E_\mu\chi_D(m)|\ll X^{-1/2}\log^2(8mX)$.

For either cost take the maximizers at $B=\lambda L-6r$. Apply Lemma~\ref{lem:hyb} to $x_p=\epsilon\chi_D(p)$, $2<p\le z$, with $a_p=\sqrt{1-v_p^2}$ in the binary case. Since $\log m\ll z$ for sign products and inserting signs permutes Fourier coefficients, the discrepancy from uniform averaging is $\ll X^{-1/2}L^{2A+2}\|\widehat W\|_1\ll e^{-r}$ even after one or two insertions.
Here $W\le\|\widehat W\|_1\le e^{\lambda L-2r}$. For either cost, the omitted tail in the prime sum is $\ll y^\sigma z^{1-2\sigma}=o(1)$ for sufficiently large $A$, and $v_p\to1$ at each fixed prime. At $2$ the prescribed sign supplies the same limit. Dominated convergence for the higher powers in \eqref{approx} now gives, with $\mathcal V_\sigma$ formed using the chosen cost,
\[
 \frac{\E_\mu(W\epsilon\log|L(\sigma,\chi_D)|)}{\E_\mu W}
 =\mathcal V_\sigma(\lambda L)
 +\sum_p\big(-\epsilon\log(1-\epsilon p^{-\sigma})-p^{-\sigma}\big)+o(1).
\]
By \eqref{approx}, $|\log|L(\sigma,\chi_D)||\ll L^C$ for some fixed $C$. Splitting the mean at its value minus $1/\ell$ and using the bound $O(L/X)$ for the mass of a prime gives $\gg X^{1-\lambda}e^{2r}/(\ell L^{C+1})$ such primes. The expansion above absorbs the bounded correction for fixed $\sigma$ and proves both assertions.
\end{proof}

\begin{proof}[Proof of Theorem \ref{th:signcount}]
Use $y=L\ell$ and assign $v_p=v(p/y)$ to odd primes up to $z$. Use identical minimizing data on each fixed interval. The total cost is $(\int C_*(v(x))\dd x+o(1))L$ by the prime number theorem, giving a power saving in the preceding discrepancy estimate. Denote by $\lambda_W$ the normalized weighted prime measure. On each nontrivial interval $I$ there are $n_I\sim |I|L$ coordinates. Lemma \ref{lem:hyb} and the discrepancy bound show by the second moment that their empirical average tends in $\lambda_W$-probability to $v_I$, the assigned gain. Likewise the full signed prime sum divided by $L^{1-\sigma}/\ell^\sigma$ tends to $\int x^{-\sigma}v(x)\dd x$. Indeed the diagonal in its variance is $O_\sigma(1)$ and the other errors are bounded by a fixed power of $L$ times $O(e^{-c\ell^2})$. Higher prime powers contribute $O_\sigma(1)$.

Take constant weights at zero gain. With $k_I$ minus signs per interval, permutation invariance and uniform mean one give $W\le\prod_I 2^{n_I}/\binom{n_I}{k_I}$ over the remaining intervals. By Stirling and empirical convergence the logarithm of this bound divided by $L$ tends in probability to $\int J(v(x))\dd x$. For $\int J(v(x))\dd x<\tau_0<\tau$ the desired inequality and $W\le X^{\tau_0}$ thus hold together with $\lambda_W$-probability $1-o(1)$. Removing the weight gives $\gg X^{1-\tau_0}/L$ primes.
\end{proof}

\section{Quadratic characters without GRH}\label{sec:smooth}

\subsection{Character sums with smooth moduli}
Take $Y=X$. Fix $A>0$ and let $m>1$ be odd and squarefree with largest prime factor $P^+(m)\le L^A$. We use Graham--Ringrose differencing \cite{GR,GSq} to bound
\[
 S_0=\frac1N\sum_{n\in J}\left(\frac{an+b}{m}\right)
\]
uniformly in $(a,m)=1$, $b\in\Z$ and intervals $J$ of $N$ consecutive integers as $X\to\infty$.

\begin{lem}\label{lem:smooth}
For $0<\alpha<1/\log2$ there exist $\xi>0$ and $0<\rho<1$ such that $|S_0|\le\exp(-L/\ell^\rho)$ whenever $\log m\le\alpha Lh$ and $N\ge X^{1-\xi}$.
\end{lem}

\begin{lem}\label{lem:varsmooth}
For integers $2\le k\le h/\log2$, if $\log m\le(k-1)L$ and $N\ge X^{1-1/\sqrt\ell}$, then $|S_0|\le\exp(-c_0 L/2^k)$ with an absolute $c_0>0$.
\end{lem}

\begin{proof}[Proof of Lemmas~\ref{lem:smooth} and~\ref{lem:varsmooth}]
In the first case choose $0<\xi<1/20$ so that $\rho_0=\alpha\log 2/(1-2\xi)<1$, and set $k=\lceil(\alpha h+1)/(1-2\xi)\rceil$. In the second put $\xi=1/\sqrt\ell$ and retain the given $k$. In both cases $k\le h/\log 2$, $N\ge X^{1-\xi}$ and
$\log m\le(k(1-2\xi)-1/2)L$ for large $X$.

For $m<X^{1/10}$ use complete periods. Otherwise accumulate prime factors to obtain $m_0\mid m$ with $X^{1/20}\le m_0\le X^{1/10}$. For $1\le j\le k$ put $\tau_j=2^{j-k}/100$ and $H_j=\lfloor X^{\tau_j}\rfloor$. Group the remaining primes greedily into factors $m_j\le X^{1-2\xi-2\tau_j}$, allowing empty groups. An unused prime would imply
\[
 \log(m_1\cdots m_k)\ge L\Big(k(1-2\xi)-2\sum_{j=1}^k\tau_j\Big)-kA\ell
 >(k(1-2\xi)-1/2)L,
\]
a contradiction since $\sum_j\tau_j<1/50$.

For independent uniform integers $h_j\in[1,H_j]$ put
\[
 F_0(n)=an+b,\quad F_j(n)=F_{j-1}(n)F_{j-1}(n+h_jm_j),\quad
 S_j=\frac1N\sum_{n\in J}\left(\frac{F_j(n)}{m_0m_{j+1}\cdots m_k}\right).
\]
Write the summand in $S_{j-1}$ as $A(n)B(n)$ with $A$ the factor modulo $m_j$. Average over shifts $tm_j$, $1\le t\le H_j$, at cost $O(H_jm_j/N)=O(H_j^{-1})$. By periodicity and Cauchy--Schwarz, $|S_{j-1}|^2$ is at most the mean square over $J$ of $H_j^{-1}\sum_t B(n+tm_j)$ up to the same error. The diagonal costs at most $H_j^{-1}$. Grouping the remaining pairs by positive difference and translating back to $J$ gives
\begin{equation}\label{eq:varrec}
 |S_{j-1}|^2\ll H_j^{-1}+\E_{h_j}|S_j|.
\end{equation}
Let $B_j$ be the product of primes $p\mid m_0$ for which $F_{j-1}$ has distinct roots modulo $p$ but $F_j$ has a repeated root. For such a prime, some root of $F_{j-1}$ is a translate of another, possibly the same root, by $h_jm_j$. As $p\nmid am_j$, there are at most $4^k$ possible residue classes for $h_j$ modulo $p$.

If $B_j>H_j^{1/4}$, then $B_j$ has a divisor in $[H_j^{1/4},H_j^{1/3}]$, since $L^A\le H_j^{1/12}$ for large $X$. Thus, conditionally on all earlier shifts, the Chinese remainder theorem gives
\begin{align*}
 \PP_{h_j}(B_j>H_j^{1/4})
 &\le 2\sum_{\substack{b'\mid m_0\\ H_j^{1/4}\le b'\le H_j^{1/3}}}
      \frac{(4^k)^{\omega(b')}}{b'}\\
 &\le 2H_j^{-1/8}\prod_{p\mid m_0}(1+4^k/\sqrt p)
 \le H_j^{-1/9}.
\end{align*}
Indeed $4^k\le\ell^2$ and $\sum_{p\mid m_0}p^{-1/2}\ll\sqrt L$ by counting distinct integers, whereas $\log H_j\gg L/\ell$.

Let $V_j$ be the supremum of $|S_j|$ over histories with $B_i\le H_i^{1/4}$ for every $i\le j$. On each such final history the product of all primes lost to collisions is at most $\prod_j H_j^{1/4}\le X^{1/200}$. The polynomial $F_k$ has $2^k$ distinct roots modulo every other prime dividing $m_0$. Completing modulo $m_0$ and using the Weil bound \cite[Theorem 11.23]{IK} gives
\[
 V_k\ll m_0/N+(2^k)^{\omega(m_0)}(m_0 X^{-1/200})^{-1/2}\le X^{-1/60}
\]
since $k\omega(m_0)\ll hL/\ell=o(L)$. Bounding $|S_j|$ by one on the excluded shifts, \eqref{eq:varrec} gives $V_{j-1}^2\ll H_j^{-1/9}+V_j$. As $\log H_j\ge2^{j-k}L/200$, backward induction gives $V_j\le C_1\exp(-2^{j-k}L/2000)$ for an absolute $C_1$. At $j=0$ this proves Lemma~\ref{lem:varsmooth} and, since $2^k\ll\ell^{\rho_0}$ in the first case, Lemma~\ref{lem:smooth} for $\rho_0<\rho<1$.
\end{proof}

\subsection{Restricting to fundamental discriminants}\label{sec:sieving}
Let $y\asymp Lh$, $1<R\ll h^{O(1)}$, $\PO=\{p:2<p\le Ry\}$ and $P_R(y)=\prod_{p\in\PO}p$. On
\[
 \D_\nu=\{D:X<\nu D\le2X,\ D\equiv5\pmod8,\
      \mu^2(|D|)=1,\ (D,P_R(y))=1\}
\]
use the uniform measure. Here $\mu(n)$ is the M\"obius function. All these $D$ are fundamental and $\chi_D(2)=-1$. Expanding the squarefree condition first, with $(e,2P_R(y))=1$ for $e^2\mid |D|$, and then imposing coprimality on $|D|/e^2$, gives
\[
 |\D_\nu|=\frac X8\frac{\varphi(P_R(y))}{P_R(y)}
 \prod_{p\nmid2P_R(y)}(1-p^{-2})+O(\sqrt X\,d(P_R(y)))\asymp X/\ell .
\]
Indeed $\log d(P_R(y))\ll Ry/\log y=o(L/\sqrt\ell)$. The error allows one endpoint term per $e\le\sqrt{2X}$ and $f\mid P_R(y)$ and extends the sum of $\mu(e)/e^2$ to infinity.

For $m$ in either lemma write $|D|=e^2fn$ in the same expansion. Terms with $e$ or $f$ exceeding $X^{\xi/10}$ cost $\ll X^{1-\xi/10}d(P_R(y))$ before normalization, by summing $2X/(e^2f)$. Terms with $(ef,m)>1$ vanish. Otherwise $n=8j+b$ with $j$ in an interval of length $\asymp X/(8e^2f)\ge X^{1-\xi}$. Since $\sum_{f\mid P_R(y)}1/f\ll\ell$, we obtain
\begin{equation}\label{eq:sieved}
 |\E_{\D_\nu}\chi_D(m)|\ll \ell^2 E_m+X^{-\xi/20},
 \qquad E_m=\begin{cases}
 e^{-L/\ell^\rho}&\text{in Lemma~\ref{lem:smooth}},\\
 e^{-c_0 L/2^k}&\text{in Lemma~\ref{lem:varsmooth}}.
 \end{cases}
\end{equation}
Here $\xi=1/\sqrt\ell$ in the second case.

\subsection{The quadratic threshold}\label{sub:smoothsecond}
Truncating \eqref{weight} by the size of $n_S$ gives cost $2t=C(v)=1-\sqrt{1-v^2}$ for $v=2\sqrt{t(1-t)}$ and $0\le t\le1/2$. The maximizer of $x^{-\sigma}v-C(v)$ is $f(x)=(1+x^{2\sigma})^{-1/2}$. Integration by parts and $t=x^{2\sigma}$ give
\[
 \int_0^\infty C(f(x))\dd x
 =\sigma\int_0^\infty\frac{x^\sigma}{(1+x^{2\sigma})^{3/2}}\dd x=\Iu .
\]
Integrating over $v<f(x)$ as in \eqref{binaryintegrals} gives $\int x^{-\sigma}f(x)\dd x=\Iu/(1-\sigma)$. Hence $\widetilde g(x)=f(\Iu x)$ satisfies
\begin{equation}\label{costprofile}
 \int_0^\infty C(\widetilde g(x))\dd x=1,\qquad
 \int_0^\infty x^{-\sigma}\widetilde g(x)\dd x=\frac{\Iu^\sigma}{1-\sigma}.
\end{equation}
Pointwise maximality and dilation prove optimality at cost one. Put $d=2\sigma-1$, $t(x)=C(\widetilde g(x))/2$ and $K_\sigma=(\log 2)^{-1}\int_0^\infty H(t(x))\dd x$, finite since $t(x)\asymp_\sigma x^{-2\sigma}$ at infinity. For large fixed $B=B(\sigma)$ take
\[
 k=\left\lfloor\frac{h-\log h-B}{\log 2}\right\rfloor,\qquad
 y=\frac{L}{\log 2}(h-\log h-B-6\log 2),\qquad R=h^{2/d}.
\]
Then $y+2L+A\ell\le(k-1)L$ and $2^k\le e^{-B}\ell/h$. By \eqref{eq:sieved} every modulus in Lemma~\ref{lem:varsmooth} satisfies
\[
 |\E_{\D_\nu}\chi_D(m)|\le\exp\left(-\tfrac12c_0 e^B Lh/\ell\right).
\]

Use the product law with $t_p=t(p/y)$. For $I(S)=-\log(a_S^2)$ we have
\begin{align*}
 \E\log n_S &\le y/2+O_\sigma(y/\ell),&
 \Var\log n_S&\ll_\sigma y\ell,\\
 \E I &\le \frac{y}{\log y}\left(K_\sigma\log 2+O_\sigma(1/\ell)\right),&
 \Var I &\ll_\sigma (\log h)Lh/\ell.
\end{align*}
For the means extend to all primes. Apply partial summation with $\sum_{p\le u}\log p=u+O(u/\log u)$ and $\int t=1/2$ for the first, and \eqref{pnt2} for $H(t(x))$ for the second. Independence gives the variance bounds since local contributions are $O(\ell)$ and $O_\sigma(\log h)$, respectively, for $p/y\le R$.

Retain the subsets satisfying both $\log n_S\le y/2+L$ and $I(S)\le\E I+L/\ell$. Chebyshev's inequality and the probability of each retained point give
\[
 \|u-a\|_2\ll_\sigma\sqrt{h\ell\log h/L},\qquad
 \log N\le \E I+L/\ell\le
 K_\sigma\frac{Lh}{\ell}\left(1-\frac{\log h}{h}+O_\sigma(1/h)\right).
\]
We take $A>2$ as large as required in Lemma \ref{lem:approx}, and fix $B$ so that $c_0 e^B/2>K_\sigma+2$. Every squarefree modulus required in \eqref{binarymean} has logarithm at most $y+2L+A\ell$ and largest prime factor at most $z$. Thus $NE_0\le e^{-Lh/\ell}$. The preceding bound on $\|u-a\|_2$ is $o(h^{-2}R^{\sigma-1})$. Applying \eqref{binarymean} to $W_{-1}$ and using \eqref{costprofile} gives
\begin{align*}
 \frac{\E_\mu(P(\chi_D)W_{-1})}{\E_\mu W_{-1}}
 &=\frac{y^{1-\sigma}}{\log y}
   \left(\frac{\Iu^\sigma}{1-\sigma}+O_\sigma(h^{-2})\right)\\
 &=\CU\,\frac{(Lh)^{1-\sigma}}{\ell}
   \left(1-(1-\sigma)\frac{\log h}{h}+O_\sigma(1/h)\right).
\end{align*}
Indeed the full prime sum uses \eqref{pnt2} with $x^{-\sigma}\widetilde g(x)$, and the tail $p>Ry$ costs $\ll_\sigma R^{-d}y^{1-\sigma}/\log y$ by partial summation. The fixed prime $2$ contributes $O(1)$.

Apply Lemma~\ref{lem:extraction} at this mean minus $(Lh)^{1-\sigma}/(\ell h^2)$. The margin tends to infinity and the exceptional probability in Lemma~\ref{lem:approx} is power saving. Thus the varying threshold in Theorem~\ref{th:uncond}, with $C_\sigma$ sufficiently large, holds at nonzero values for at least
\[
 X\exp\left\{-K_\sigma\frac{Lh}{\ell}
          \left(1-\frac{\log h}{h}+O_\sigma(1/h)\right)\right\}
\]
members of $\D_\nu$. The coefficient tends to $\CU$, giving the same lower bound for fixed $0<c<\CU$. Section~\ref{sec:counts} supplies the upper bounds.

\section{Entropy for zeta and almost all prime moduli}\label{sec:entropy}
Recall $\M(Y)=(\log Y)^{1-\sigma}/(\log_2 Y)^\sigma$ and put $d=2\sigma-1$.
For a finite set of primes $\cP$ and $\J\in\Z^{\cP}$ write
\[
 r_\J=\prod_{p\in\cP}p^{j_p},\qquad
 \xi_\J=\log r_\J,\qquad
 \epsilon_\J=(-1)^{\sum_p j_p},\qquad
 D(\J,\K)=\sum_{p\in\cP}|j_p-k_p|\log p .
\]
Here $D(\J,\K)$ denotes a distance. Write $\ep$ for the unit vector in the $p$-coordinate. Take $y=L\ell$ and $\cP=\{p:ay\le p\le by\}$, with $[a,b]\subset(0,\infty)$ covering the nontrivial part of the profile.

\subsection{A matrix weight for characters}\label{sec:matrixweight}
We prove Theorems~\ref{th:almost}--\ref{th:matrixq} together using matrix profiles, taking $R_{jk}=\sqrt{P_jP_k}$ in the scalar case. Define $H_*,K_*,J_*$ accordingly, with density $f_R(z)=\sum_{j,k}R_{jk}z^{k-j}$ relative to $m$. Take $Y=Q$, $H_*<1$ and $0<c<J_*$. Extend $\chi$ multiplicatively to rationals with numerator and denominator coprime to $q$. Averaging over $\chi(-1)=\nu$, including $\chi_0$ if $\nu=1$, gives
\begin{equation}\label{parity}
 \E_{\nu,q}\chi(r)=\1_{r\equiv1\bmod q}+\nu\1_{r\equiv-1\bmod q}.
\end{equation}
Write $\mu_q$ for this probability. All assertions below hold for both parities outside $O(Q^{1-\delta})$ primes $Q<q\le2Q$ for some $\delta>0$, which may decrease at each step.

Apply the two truncations in Lemma~\ref{lem:hyb} to $\mathcal R=\bigotimes_{p\in\cP}R_{p/y}$ with slack $L^{3/4}$. Write $\Pi$ for the coordinate projection and $R_3$ for the normalized matrix. Both information sums have $O(L)$ independent bounded terms since the local probabilities take finitely many values. Bernstein gives discarded mass $O(e^{-c_1\sqrt L})$. The trace and entry estimates in that proof yield
\begin{equation}\label{eq:afe-vector}
 \|R_3-\mathcal R\|_1\ll e^{-c_2\sqrt L},\qquad
 N:=\sum_{\J,\K}|(R_3)_{\J\K}|
 \le\exp\left(\sum_{p\in\cP} H_c(R_{p/y})+O(L^{3/4})\right)
 \le Q^{H_*+o(1)} .
\end{equation}
The last step uses the prime number theorem. Set $b_\J=\epsilon_\J\chi(r_\J)$ and $W=b^*R_3b$, so $0\le W\le N$.

Consider $L^{O(1)}$ positive rational multipliers $r$ independent of $q$, with numerator and denominator coprime to $q$ and of logarithmic size $O(L\ell)$. If $rr_\J/r_\K=A_1/A_2\ne1$ in lowest terms, then $\log(A_1+A_2)\ll L\ell$ by boundedness of the exponents. At most $O(\ell)$ primes in $(Q,2Q]$ divide $(A_1-A_2)(A_1+A_2)$. Hence the total absolute contribution of unequal pairs, summed over primes and multipliers, is $\ll L^{O(1)}N$. By \eqref{parity}, for any fixed $C$ we may thus retain just the exact equalities $rr_\J=r_\K$ with total error $O(L^{-C})$ per remaining modulus. In particular $\E_{\mu_q}W=1+o(1)$. Let $\lambda_q$ have density $W/\E_{\mu_q}W$ relative to $\mu_q$.

\subsection{Typical size of the weight}
Partition $[a,b]$ into intervals $I$ of constancy of $R_x=R_I$. Write $\cP_I=\{p:p/y\in I\}$ and $n_I=|\cP_I|\sim |I|L$. For each fixed continuous $\phi$ on $\mathbb T$ we have, in $\lambda_q$-probability,
\begin{equation}\label{eq:empirical-chars}
 \int\phi\dd\omega_I\longrightarrow\int\phi f_{R_I}\dd m,
 \qquad \omega_I=\frac1{n_I}\sum_{p\in\cP_I}\delta_{-\chi(p)}.
\end{equation}
Indeed, insert $(-\chi(p))^r$ for $1\le r\le\ell$ and products of two such factors at distinct primes, with or without conjugation. These multipliers meet the preceding bounds. For a single insertion the signs cancel on $\K=\J+r\ep$. The exact sum is a trace against a partial shift of norm at most one. By \eqref{eq:afe-vector} we may replace $R_3$ by $\mathcal R$, giving $\sum_j(R_I)_{j,j+r}=\int z^r f_{R_I}\dd m$ up to $o(1)$. Double shifts factor in $\mathcal R$. Thus the variance of each empirical moment is $O(1/n_I)+o(1)$, and trigonometric approximation proves \eqref{eq:empirical-chars}.

Deletion of spectral values decreases the matrix in the positive semidefinite order, so $W\le(1+o(1))\|\mathcal R^{1/2}\Pi b\|^2$. The vector inside the norm is the sum of a subset of the coefficients of
\[
 \bigotimes_I\bigotimes_{p\in\cP_I}
 R_I^{1/2}\big((v_{I,j}(-\chi(p))^j)_j\big),
\]
since the diagonal cutoff depends only on the counts of the indices within each interval. There are $L^{O(1)}$ monomials, and Fourier inversion bounds each coefficient norm by the maximum norm on the torus. With $F_{I,v}(z)=\|R_I^{1/2}((v_j z^j)_j)\|^2$, for fixed $\epsilon>0$ this gives
\[
 \log W\le O(\log L)+\sum_I n_I
 \max_{|v_j|=1}\int\log(F_{I,v}+\epsilon)\dd\omega_I
 \qquad(W>0).
\]
A finite net in the compact family of integrands makes \eqref{eq:empirical-chars} uniform in the phases. Since $\int F_{I,v}\dd m=1$, Jensen's inequality applied to $(F_{I,v}+\epsilon)/f_{R_I}$ under $f_{R_I}\dd m$ gives
$\int f_{R_I}\log(F_{I,v}+\epsilon)\dd m\le\mathsf K(R_I)+\log(1+\epsilon)$,
where $\mathsf K(R)=\int f_R\log f_R\dd m$. Taking $\epsilon$ sufficiently small proves
\begin{equation}\label{eq:weight-cap}
 \lambda_q\{W>Q^{\tau_0}\}=o(1)\qquad(\tau_0>K_*).
\end{equation}

\medskip\noindent\emph{The zero-density range.}
The same calculation with primes from any two intervals gives mean $(J_*+o(1))\M(Q)$ and variance
$\ll\sum_{p\in\cP}p^{-2\sigma}+o(1)(\sum_{p\in\cP}p^{-\sigma})^2=o(\M(Q)^2)$
for the part of $P(\chi)$ supported on $\cP$. For the remaining primes up to $z$, the mean square of their complex sum is $O_\sigma(1)$ since exact equalities with multiplier $p/p'$ require $p=p'$. Thus $P(\chi)/\M(Q)\to J_*$ in $\lambda_q$-probability.

Put $\delta_\sigma=2(2\sigma-1)/(2-\sigma)$ unconditionally and $\delta_\sigma=+\infty$ under GRH. If $\min(H_*,K_*)<\tau_0<\min(1,\delta_\sigma)$, then $W\le Q^{\tau_0}$ on a set of $\lambda_q$-probability $1-o(1)$ by \eqref{eq:afe-vector} or \eqref{eq:weight-cap}. Unconditionally choose $1/2<\alpha<\sigma$ with $2\eta_\alpha>\tau_0$. Lemma~\ref{lem:approx} gives at most $Q^{2-2\eta_\alpha+o(1)}$ exceptional nonprincipal characters in total. Thus their $\mu_q$-probability is $O(Q^{-\tau_0-\delta})$ outside $O(Q^{1-\delta})$ further moduli, on taking $2\delta<2\eta_\alpha-\tau_0$. Under GRH there are no such exceptions. The principal character has $\mu_q$-probability $O(1/q)$ when present. On $W\le Q^{\tau_0}$ the combined exceptional mass under $\lambda_q$ is therefore $o(1)$. Since $\M(q)\sim\M(Q)$, undoing the weight gives $N_\nu(q,c)\gg qQ^{-\tau_0}$.

\subsection{A direct second moment for characters}
\begin{prop}\label{prop:afe}
If $H_*<\sigma$ and $0<c<J_*$, then outside $O(Q^{1-\delta})$ primes the nonprincipal characters satisfying $0<|L(\sigma,\chi)|\le e^{-c\M(q)}$ have $\lambda_q$-probability $1-o(1)$.
\end{prop}

\begin{proof}
Choose $0<\rho<1/8$ with $H_*+(1+2\rho)(1-\sigma)<1$. In $\E_{\mu_q}(W|\sum_n b_n(q)\chi(n)|^2)$ assume $n\le Q^{1/2+\rho}$ and $|b_n(q)|\le b_n^+$ with $\sum_n b_n^+\ll Q^{(1/2+\rho)(1-\sigma)}$. As in Section~\ref{sec:matrixweight}, terms with $nr_\J\ne mr_\K$ contribute $\ll\ell N(\sum b_n^+)^2\le Q^{1-\delta_1}$ in absolute value over all $q$, for some $\delta_1>0$. This is $O(Q^{-\delta_1/2})$ per prime outside $O(Q^{1-\delta_1/2})$ exceptions, also for $\bar\chi$ by symmetry. Positivity gives $|(R_3)_{\J\K}|\le u_\J u_\K$ with $u_\J=\sqrt{(R_3)_{\J\J}}$ and $\|u\|_2=1$.
For the exact contribution we use, for each fixed $s>1/2$,
\begin{align}
 \sum_{\J,\K} u_\J u_\K
 \sum_{\substack{n,m\ge1\\nr_\J=mr_\K}}(nm)^{-s}
 &=\zeta(2s)\sum_{\J,\K}u_\J u_\K e^{-sD(\J,\K)}\notag\\
 &\le\zeta(2s)\prod_{p\in\cP}\frac{1+p^{-s}}{1-p^{-s}}=Q^{o(1)}.
 \label{eq:afe-diag}
\end{align}
In fact the least pair $(n,m)$ is coprime with product $\exp D(\J,\K)$, and every other pair is a common multiple. The inequality follows by summing the kernel over a whole lattice row and using $2u_\J u_\K\le u_\J^2+u_\K^2$. There are $O(L)$ primes, each of size $\asymp L\ell$. In particular if $|b_n(q)|\ll Q^{-\gamma}n^{-s}$ with $\gamma>0$, the exact contribution is $O(Q^{-2\gamma+o(1)})$.

Write $Z=Q^\rho$ and define
\[
 S(\chi)=\sum_{n\le Z}\frac{\chi(n)}{n^\sigma},\qquad
 B(\chi)=\sum_{n\le Z}\frac{\mu(n)\chi(n)}{n^\sigma}.
\]
We claim that outside $O(Q^{1-\delta})$ primes one has
\begin{equation}\label{eq:afe-short}
 \E_{\mu_q}\left(W\1_{\chi\ne\chi_0}|L(\sigma,\chi)-S(\chi)|^2\right)
 \ll Q^{-\delta}.
\end{equation}
Here and below $\delta>0$ may be decreased a finite number of times.

Put $e=(1-\nu)/2$ and $\gamma_e(s)=\pi^{-(s+e)/2}\Gamma((s+e)/2)$. Use the weights
\[
 V_s(x)=\frac{1}{2\pi i}\int_{(2)}e^{w^2}
 \frac{\gamma_e(s+w)}{\gamma_e(s)}\,x^{-w}\frac{\dd w}{w}.
\]
For $s=\sigma,1-\sigma$ and $0<b<\min(1-\sigma,\sigma-1/2)$, shifting to $\RE w=-b$ gives $V_s(x)=1+O(x^b)$ for $0<x\le1$, and shifting to the right gives rapid decay for $x\ge1$. For a nonprincipal character modulo $q$ the functional equation gives
\begin{align*}
 L(\sigma,\chi)
 &=\sum_{n\ge1}\frac{\chi(n)}{n^\sigma}V_\sigma(n/\sqrt q)\\
 &\quad+\varepsilon_\chi q^{1/2-\sigma}
 \frac{\gamma_e(1-\sigma)}{\gamma_e(\sigma)}
 \sum_{n\ge1}\frac{\bar\chi(n)}{n^{1-\sigma}}V_{1-\sigma}(n/\sqrt q),
 \qquad |\varepsilon_\chi|=1 .
\end{align*}
Indeed replace $x^{-w}$ by $q^{w/2}L(\sigma+w,\chi)$ in $V_\sigma$, shift to $\RE w=-2$ across $w=0$ and use the functional equation followed by $w\mapsto-w$. The completed function is entire.

Truncate at $Q^{1/2+\rho}$ with error $O(Q^{-10})$ and subtract $S$ from the first sum. Both polynomials have coefficients $\ll n^{-\sigma}$. In the first difference we also have $\ll Q^{-\rho b}n^{-(\sigma-b)}$ by the bound for $V_\sigma-1$ up to $Z$ and $n^{-b}\le Q^{-\rho b}$ thereafter. In the dual sum the ratio to $n^{-(\sigma-b)}$ is $\ll q^{-b/2}x^{2\sigma-1-b}|V_{1-\sigma}(x)|\ll Q^{-b/2}$ for $x=n/\sqrt q$, also valid at $b=0$. Squaring separately removes the root number and allows extension to all characters of the given parity. The preceding estimates give \eqref{eq:afe-short}.

The same estimates give
\[
 \E_{\mu_q}(W|B|^2)\ll Q^{o(1)},\qquad
 \E_{\mu_q}(W|SB-1|^2)\ll Q^{-\delta}.
\]
For the second assertion the coefficients vanish up to $Z$ by M\"obius inversion, and beyond $Z$ are bounded by $d_2(n)n^{-\sigma}$ up to $Z^2$, where $d_2(n)$ counts divisors. Their absolute sum is $\ll Z^{2(1-\sigma)}$, by the original product, and $d_2(n)\ll_b n^{b/2}$ supplies the saving $Q^{-\rho b/2}$ in \eqref{eq:afe-diag} with $s=\sigma-b$. By Cauchy--Schwarz the $\lambda_q$-mean of $|L(\sigma,\chi)B(\chi)-1|$ restricted to nonprincipal characters is power saving. Hence zeros have $\lambda_q$-probability $o(1)$, and the principal character has probability $O(N/Q)=o(1)$.

It remains to compute the signed diagonal for $S$. Extending $n,m$ to infinity in the exact equalities costs $O(Q^{-\rho b+o(1)})$ by \eqref{eq:afe-diag} with $s=\sigma-b$. Thus
\[
 \E_{\mu_q}(W|S|^2)
 =\zeta(2\sigma)\sum_{\J,\K}\epsilon_\J\epsilon_\K
(R_3)_{\J\K} e^{-\sigma D(\J,\K)}+O(Q^{-\delta}).
\]
The signed kernel has operator norm at most its absolute row sum $\exp(O(\M(Q)))$. Since $\M(Q)=o(\sqrt L)$, the trace error in replacing $R_3$ by $\mathcal R$ is $O(e^{-c_3\sqrt L})$ by \eqref{eq:afe-vector}. The resulting sum factors as
\[
 \prod_{p\in\cP}\big(1-2p^{-\sigma}G_c(R_{p/y})+O(p^{-2\sigma})\big)
 =\exp\big((-2J_*+o(1))\M(Q)\big).
\]
Indeed, the shifts by one have negative sign and every higher shift has trace against the local matrix bounded by one in absolute value. The prime number theorem gives the last equality. Now \eqref{eq:afe-short}, Markov's inequality and the nonvanishing estimate prove the proposition.
\end{proof}

\begin{proof}[Conclusion of the proofs of Theorems~\ref{th:almost}--\ref{th:matrixq}]
For the profile count with $K_*<\tau<1$, take $K_*<\tau_0<\min(\tau,\delta_\sigma)$ in the zero-density range. If $H_*<\sigma$ choose any $K_*<\tau_0<\tau$ and use Proposition~\ref{prop:afe} with \eqref{eq:weight-cap}. In either case $N_\nu(q,c)\gg qQ^{-\tau_0}$, which exceeds $q^{1-\tau}$ for large $Q$. For the quotient bounds, dilation gives a profile with $H_*<\kappa$ and $J_*>c$. Choose $H_*<\tau_0<\kappa$. For $\kappa\le\delta_\sigma$ use the zero-density estimate, and for $\kappa\le\sigma$ use Proposition~\ref{prop:afe} and $W\le N$. Taking the union of the excluded sets for the two parities preserves the power saving.

The diagonal is a doubly stochastic average of the eigenvalues, so $S(R)\le\Hent(P)$ by concavity. Together with $|G_c(R)|\le\GG(P)$ this gives $\mathcal E_\sigma^+\le2^{1-\sigma}\CE$. Rank one recovers the scalar quotient.

To prove strictness, normalize profiles approaching $\CE$ to have entropy integral one. Their gain on some fixed compact interval in $(0,\infty)$ is at least $\CE/2$, by $\GG\le1$ near zero and $\GG^2\ll\Hent$ with Cauchy--Schwarz at infinity (Section~\ref{sec:endpoints}). Thus $\GG\ge c_\sigma>0$ on a union of intervals of measure $\gg_\sigma1$, where the same section gives $1-\max P_j\ge c'_\sigma>0$. On this set replace $aa^t$, $a_j=\sqrt{P_j}$, by $R=(1-\epsilon)aa^t+\epsilon\diag(P)$. Its top eigenvalue lies in $[1-\epsilon,1-\epsilon c'_\sigma]$. Grouping the other eigenvalues gives $S(R)\ge c'_\sigma\epsilon\log(1/\epsilon)$. The gain falls by at most a fraction $\epsilon$ and the cost by at least $c''_\sigma\epsilon\log(1/\epsilon)$. Passing to the limit at fixed small $\epsilon>0$ gives strict improvement.
\end{proof}
\subsection{A positive average for zeta}
For zeta we use the scalar profile with $Y=T$. Let $P_x$ be a profile as in \eqref{entropy} with cost $\int\Hent(P_x)\dd x=\kappa'>0$ and write $J_0=\int x^{-\sigma}\GG(P_x)\dd x$. Put $a_\J=\prod_p\sqrt{P_{p/y}(j_p)}$. By independence and the prime number theorem, under the probability law $a_\J^2$,
\begin{align*}
 \E I&=(\kappa'+o(1))L,\quad \Var I=O(L),\quad I=-\log a_\J^2,\notag\\
 \sum_{p\in\cP}p^{-\sigma}\GG(P_{p/y})&=(J_0+o(1))\M(Y).
\end{align*}
There are only finitely many nonzero local probabilities. Retain $F=\{\J:I\le\E I+L^{3/4}\}$ and normalize the restricted vector to $u$. Chebyshev's inequality and the mass of a retained point give
\[
 \|u-a\|_2=O(L^{-1/4}),\qquad N=|F|\le Y^{\kappa'+o(1)} .
\]
All exponents are uniformly bounded, so $\sum_p|j_p|\log p\ll y$ on $F$.

Let $c_p\ge0$ on $\cP$ and put $S(t)=\sum_{p\in\cP}c_p\cos(t\log p)$.

\begin{lem}\label{lem:spectral}
There is a probability measure $\mu$ on $[0,T/2]$ with density at most $4N/T$, such that $\E_\mu\cos(tv)\ge0$ for every real $v$ and
\[
 \E_\mu S(t)\ge\sum_{p\in\cP}c_p\GG(P_{p/y})
                -2\|u-a\|_2\sum_{p\in\cP}c_p .
\]
\end{lem}
\begin{proof}
On $\ell^2(\Z^{\cP})$ consider
$(Af)(\J)=\tfrac12\sum_p c_p(f(\J+\ep)+f(\J-\ep))$.
The operator norm is at most $\sum c_p$. The largest eigenvalue $\lambda$ of its compression to $F$ is at least $\ip{Au}{u}$, which is bounded below by the right side by comparison with $a$. Its matrix is nonnegative. Taking absolute values of a maximizing unit vector therefore gives a nonnegative unit eigenvector $b$. Extend by zero, so $(A-\lambda)b\ge0$ entrywise on the whole lattice.

Let $R(t)=\sum_{\J\in F}b_\J e^{it\xi_\J}$ and $w(t)=(1-2|t|/T)_+$. The coefficients of $(S-\lambda)R$ are nonnegative, and remain so after multiplication by $\overline R$. The identity
\[
 \int_0^{T/2}w(t)\cos(tv)\dd t
 =\frac T4\left(\frac{\sin(vT/4)}{vT/4}\right)^2
\]
therefore gives $\int_0^{T/2}w(S-\lambda)|R|^2\dd t\ge0$. The integral of $w|R|^2$ is at least $T/4$ by its diagonal, and insertion of any $\cos(tv)$ keeps the integral nonnegative. Normalize $w|R|^2\dd t$ and use $|R|^2\le N$.
\end{proof}

\subsection{Frequency selection}
We use the elementary mean value estimate on any interval $I$ of length $T$,
\begin{equation}\label{dpmean}
 \frac1T\int_I\left|\sum_{n\le M}a_nn^{-it}\right|^2\dd t
 \le \left(1+O\left(\frac{M\log(2M)}{T}\right)\right)\sum_{n\le M}|a_n|^2.
\end{equation}
The off-diagonal integral for $m\ne n$ has modulus at most $2M/|m-n|$, so this follows by $2|a_na_m|\le |a_n|^2+|a_m|^2$.

Let $\omega=\log y$, $w=\sqrt{\omega}$ and $Z=\exp(2\omega-2w)$, so $\log Z=(2-o(1))\ell$ for large $T$. We claim that
\begin{equation}\label{shortlog}
 \log\zeta(\sigma+it)=\sum_{p\le Z}p^{-\sigma-it}+o(\M(T))
\end{equation}
uniformly outside a set in $[T^\beta,T]$ of measure at most $T^{1-d/2+o(1)}$. Choose $\alpha<\sigma$ with $\eta_\alpha>d/2$, possible since $2-\sigma<2$. Start with Lemma \ref{lem:approx}, taking $A>3$, and split $Z<p\le z$ into $O_A(\ell)$ dyadic blocks with left endpoints $U$, truncating the last block. Take $a_U=\log U/\ell$ and $k=\lfloor L/\log(2U)\rfloor$. The $k$th power of the block has length at most $T$ and squared coefficient norm at most $k!(C_\sigma U^{-d})^k$ by unique factorization. By \eqref{dpmean} the proportion of $[0,T]$ on which this block exceeds $\M(T)/\ell^2$ in modulus is
\[
 \ll L\left(\frac{C_\sigma kU^{-d}\ell^4}{\M(T)^2}\right)^k
 =T^{-d(1-1/a_U)+o(1)}\le T^{-d/2+o(1)} .
\]
Indeed the logarithm of the quantity in parentheses is $-d(a_U-1)\ell+O_A(\log\ell)$ and $2-o(1)\le a_U\le A$. Summing the bounds and using the bounded contribution of higher powers proves \eqref{shortlog}.

\medskip\noindent\emph{Selecting a direction.}
For a fixed positive integer $m$ define
\[
 k_w(v)=\frac w{2\pi}\left(\frac{\sin(wv/2)}{wv/2}\right)^2,\qquad
 K(v)=\frac{k_w(v)}{m+1}\left|\sum_{j=0}^m e^{ij(\omega v+\theta)}\right|^2 .
\]
With convention $\widehat K(\xi)=\int_\R K(v)e^{-iv\xi}\dd v$ and $\Delta_w(\xi)=(1-|\xi|/w)_+$, the Fourier transform is
\[
 \widehat K(\xi)=\sum_{|j|\le m}
 \left(1-\frac{|j|}{m+1}\right)e^{ij\theta}\Delta_w(\xi-j\omega).
\]
In particular $K$ is a probability density for large $T$. For $U=Z$, or for $U=z$ when $m=1$, the only possible bands at positive frequencies $\log p$ with $p\le U$ have indices zero and one. Thus
\begin{align}
 &\int_\R K(v)\RE\left(e^{-i\theta}\sum_{p\le U}
                       p^{-\sigma-i(t+v)}\right)\dd v\notag\\
 &\hspace{6mm}=\frac{m}{m+1}\sum_{p\le U}
 \frac{\Delta_w(\log p-\omega)}{p^\sigma}\cos(t\log p)
 +O\left(\sum_{p\le e^w}p^{-\sigma}\right).
 \label{band}
\end{align}
The error is $L^{o(1)}=o(\M(T))$.

\begin{proof}[Proof of Theorem \ref{th:zeta}]
In the first range take $\kappa'<\kappa$ and a profile of cost $\kappa'$ with $J_0>c$. Choose fixed $m$ large enough that $mJ_0/(m+1)>c$ and use $U=Z$. In the second range take $J_0>2c$ and $m=1$, $U=z$. In both cases use Lemma \ref{lem:spectral} with $c_p=p^{-\sigma}\Delta_w(\log p-\omega)$ on $\cP$. These triangular factors equal $1+o(1)$ uniformly there. The other primes in the displayed main sum of \eqref{band} have nonnegative mean by the same lemma. Consequently the mean of the left side of \eqref{band} is at least $(mJ_0/(m+1)-o(1))\M(T)$.

Under the product law $\dd\mu(t)K(v)\dd v$, $s=t+v$ has density at most $4N/T$. Apart from a set of probability
\[
 \ll NT^{\beta-1}+\frac{m+1}{wT^\beta}+\frac{N}{T}\meas\cB ,
\]
we have $s\in[T^\beta,T]$ and the required approximation to the logarithm at $s$. Indeed it suffices that $t\ge2T^\beta$, $|v|\le T^\beta$ and $s\notin\cB$. Here $\cB$ is the exceptional set in \eqref{shortlog} in the first range. In the second range use Lemma \ref{lem:approx}, choosing $\alpha$ with $\eta_\alpha>\kappa'$ unconditionally, or using RH. In all cases the displayed probability is power saving. The polynomial inside the integral is bounded by $L^{O(1)}$, uniformly in $\theta$. On the good set its real projection agrees with $\RE(e^{-i\theta}\log\zeta(\sigma+is))$ up to $o(\M(T))$. Splitting the mean at $c\M(T)$ now gives probability at least $L^{-O(1)}$ of reaching the threshold in the good set. Dividing by the density bound proves the stated measure, since $T^{1-\kappa'-o(1)}\ge T^{1-\kappa}$.
\end{proof}

\section{Resonance on a given interval and modulo a given prime}\label{sec:transfer}
For Proposition~\ref{prop:transfer} let $Y=H$ on $I=[T,T+H]$ with $T\ge H\to\infty$, or $Y=q$ for a prescribed prime. In both cases take $L=\log Y$, $\ell=\log L$ and $z$ any fixed positive power of $L$. In the first case use the probability measure on $I$ proportional to
$\exp(-L^2(t-T-H/2)^2/H^2)\dd t$. For the second use the uniform measure of \eqref{parity}. The functions $f$ have modulus one on the rational numbers under consideration. In the character case we always require $p<q$ for $p\in\cP$.

Let $F\subset\Z^{\cP}$ be finite, $N=|F|\le\exp(O(L/\ell))$, and let $u$ be a nonnegative unit vector on $F$. Let $K$ be a real positive semidefinite matrix indexed by $F$, with nonnegative entries and diagonal one. Assume that $F$ splits into at most $L^{O(1)}$ layers, and that on each layer there is a symmetric matrix $U$ satisfying
\begin{equation}\label{eq:distance}
 U\circ K\succeq0,\qquad
 U_{\J\K}=\theta L-\tfrac12D(\J,\K)+o(L)
\end{equation}
uniformly for some fixed $0<\theta<1$. Here $\circ$ denotes the entrywise product and the matrix on the left is restricted to this layer. In the character case we further require
\begin{equation}\label{eq:cut}
 |\xi_\J|\le L^{4/5}\qquad(\J\in F).
\end{equation}
The constraint on $U$ is imposed within each layer, whereas $K$ is defined on their union.

\begin{prop}\label{prop:transfer}
With these hypotheses, put
\[
 K'_{\J\K}=K_{\J\K}\exp(-\ell^2D(\J,\K)/L),\qquad
 W(f)=\sum_{\J,\K\in F}u_\J u_\K\epsilon_\J\epsilon_\K K'_{\J\K} f(r_\J/r_\K).
\]
Then $0\le W\le N$. Uniformly for integers $1\le n\le z$ in either setting,
\begin{equation}\label{eq:transfer}
 \E_\mu(f(n)W)=
 \sum_{nr_\J=r_\K}u_\J u_\K\epsilon_\J\epsilon_\K K'_{\J\K}
 +O(e^{-\ell^2}).
\end{equation}
\end{prop}

\begin{proof}
For $s>0$ the sequence $e^{-s|j|}$ consists of Fourier coefficients of the positive Poisson kernel. The Schur product theorem applied one coordinate at a time yields $K'\succeq0$. Evaluating the quadratic form and then using $\|u\|_1^2\le N$ proves the first assertion.

\medskip\noindent\emph{Separation.}
Write $nr_\J/r_\K=A_1/A_2$ in lowest terms. We have $A_1A_2\le n\exp D(\J,\K)$. For real frequencies put $\Delta=L^2/H$. If $0<|\log(A_1/A_2)|\le\Delta$, then
$1\le|A_1-A_2|\le(e^\Delta-1)\min(A_1,A_2)$. Thus
\[
 D(\J,\K)\ge2L-O_A(\ell).
\]
For characters, if $A_1\ne A_2$ and $A_1\equiv\pm A_2\pmod q$, then $\max(A_1,A_2)\ge q/2$. By \eqref{eq:cut}, $|\log(A_1/A_2)|\le2L^{4/5}+\log z$. Hence in this case
\[
 D(\J,\K)\ge2L-O_A(L^{4/5}+\ell).
\]
The extra cutoff is what gives this bound for both signs in the congruence.

\medskip\noindent\emph{Weight of close pairs.}
In the interval case group the vectors $\J$ according to the half-open intervals of length $\Delta$ containing $\xi_\J$, using endpoints in $\Delta\Z$. In the character case use the class of $r_\J$ in $(\Z/q\Z)^\times/\{\pm1\}$. In either case write
\[
 \mathcal A=\sum_{\text{groups }G}\sum_{\J,\K\in G}u_\J u_\K K_{\J\K}.
\]
Fix a group and intersect it with one layer, obtaining $C_1$. For distinct vectors in $C_1$ the separation estimate with $n=1$ applies, since unique factorization makes $\J\mapsto r_\J$ injective. Positivity in \eqref{eq:distance} implies
\[
 \frac{1-\theta}{2}L
 \sum_{\substack{\J,\K\in C_1\\\J\ne\K}}u_\J u_\K K_{\J\K}
 \le 2L\sum_{\J\in C_1}u_\J^2 .
\]
Write $K_{\J\K}=\ip{b_\J}{b_\K}$ for unit vectors $b_\J$. For each group, Cauchy--Schwarz bounds the squared norm of $\sum_{\J\in G}u_\J b_\J$ by the number of layers times the sum of the corresponding squared norms on the intersections. Summing gives $\mathcal A\le L^{O(1)}$.

For the interval, the condition $|\xi_\J-\xi_\K+\log n|\le\Delta$ allows at most four differences of interval indices. For each difference, the sum of $u_\J u_\K K_{\J\K}$ is at most $\mathcal A$ by nonnegativity and Cauchy--Schwarz applied to the group vectors. In the character case multiplication by $[n]$ permutes the groups, giving a bound $\mathcal A$ by the same argument.

\medskip\noindent\emph{Averaging.}
The separated pairs just counted cost at most $4\mathcal A e^{-(2-o(1))\ell^2}$ after the exponential factor in $K'$. For characters these are all the extra terms by \eqref{parity}. For real frequencies, extending the Gaussian to the real line and correcting its normalization costs $O(e^{-L^2/5})$ per term. Its normalized transform at frequency $v$ has modulus $e^{-H^2v^2/(4L^2)}$, at most $e^{-L^2/4}$ when $|v|>\Delta$. The total additional error is $O(Ne^{-L^2/5})$. This proves \eqref{eq:transfer}.
\end{proof}

\subsection{A spherical kernel}
We now introduce a separate kernel for each cut of the exponent lattice. Call a function $P$ positive definite on $S^{m-1}$ if $(P(\ip{x_i}{x_j}))_{ij}$ is positive semidefinite for every finite set of unit vectors in $\R^m$.

\begin{lem}\label{lem:sphere}
Fix $\eta>0$, with $\rho$ as in the introduction. For $m\ge3$ there are real polynomials $g_m$ and real numbers $\lambda_m\to\rho(\eta)$ such that $g_m(1)=1$ and both $g_m(t)$ and $(t-\lambda_m)g_m(t)$ are positive definite on $S^{m-1}$. For each fixed $C$,
\[
 g_m(1-z/m)=e^{-\eta^2z}+o(1)\qquad(0\le z\le C)
\]
uniformly as $m\to\infty$.
\end{lem}

\begin{proof}
For $m\ge3$ put
$P_k(t)=C_k^{(m-2)/2}(t)/C_k^{(m-2)/2}(1)$. They are positive definite by Schoenberg's theorem, as stated in \cite[\S3]{CZ}. Their recurrence \cite[\S18.9]{DLMF} is
\[
 tP_k=a_k P_{k+1}+b_kP_{k-1},\qquad
 a_k=\frac{k+m-2}{2k+m-2},\qquad b_k=\frac{k}{2k+m-2}.
\]
Choose $\tau>0$ with $\tau(1+\tau)=\eta^2$ and $d=\lfloor\tau m\rfloor$. Compress multiplication by $t$ to indices $0,\ldots,d$. Its irreducible nonnegative matrix has a positive Perron eigenvector. Use this vector as the coefficients of $g_m$, normalizing their sum to one. If $\lambda_m$ is its eigenvalue, the only omitted term has degree $d+1$, whence
\begin{equation}\label{eq:perron}
 (t-\lambda_m)g_m(t)=(1-\lambda_m)P_{d+1}(t).
\end{equation}
The coefficient is positive, as it equals $a_d$ times the last coefficient of $g_m$. The tridiagonal matrix is diagonally similar to a symmetric matrix with off-diagonal entries $\sqrt{a_kb_{k+1}}$. These equal $\sqrt{x(1+x)}/(1+2x)+o(1)$ uniformly for $x=k/m$ in the indicated range. The main term is increasing. The maximum row sum gives the upper bound and the constant vector on the last $\lfloor\sqrt m\rfloor$ indices gives the lower bound for the Rayleigh quotient. Thus $\lambda_m\to2\sqrt{\tau(1+\tau)}/(1+2\tau)=\rho(\eta)$.

The Gegenbauer differential equation \cite[\S18.8]{DLMF} gives
\[
 P_k^{(r)}(1)=\prod_{j=0}^{r-1}\frac{(k-j)(k+m-2+j)}{m-1+2j}
 \qquad(0\le r\le k).
\]
For $k=d+1$ and fixed $r$, $m^{-r}P_k^{(r)}(1)\to\eta^{2r}$, with a bound $C_\eta^r$ for all $r$. Taylor expansion and dominated convergence give the stated limit for $P_{d+1}$. Use \eqref{eq:perron} and $\rho(\eta)<1$ to finish.
\end{proof}

\subsection{Projections associated with cuts}
For Theorem~\ref{th:every} take $H=T$ in the interval case. Let $0<c<\mathcal D_\sigma^+$. By \eqref{eq:spherequotient} and dilation choose a symmetric step profile and parameters with
\[
 \int_0^\infty D_*(P_x,\boldsymbol\eta_x)\dd x=\theta\in(0,1),\qquad
 \int_0^\infty x^{-\sigma}G_*(P_x,\boldsymbol\eta_x)\dd x=J_*>c.
\]
Take $y=L$, $\cP=\{p:aL\le p\le bL\}$ with $[a,b]\subset(0,\infty)$ covering the nontrivial profile, and $a_\J=\prod_p\sqrt{P_{p/L}(j_p)}$. For independent $J_p\sim P_{p/L}$ put
\[
 X_j(i)=\begin{cases}\1_{i\ge j},&j\ge1,\\ \1_{i<j},&j\le0,\end{cases}
 \qquad
 Z(\J)=\bigoplus_{p\in\cP}\sqrt{\log p}\,\big(X(j_p)-\E X(J_p)\big).
\]
Then $\|Z(\J)-Z(\K)\|^2=D(\J,\K)$ by counting separating cuts.
Each cut indicator has variance $V_j$. The step profile has finitely many intervals $I$ in $[a,b]$. For each pair $s=(I,j)$ with $\eta_j>0$ and $V_j>0$ on $I$ project $Z$ onto the coordinates for cut $j$ and primes $p/L\in I$. Denote this vector by $Z_s$ and put $R_s=\|Z_s\|$, $\eta_s=\eta_j$ and $V_s=V_j$. The projections are mutually orthogonal. Write $Z_0$ for the residual projection.

If $m_s$ is the number of primes in this block then
\[
 m_s\sim |I|L/\ell,\qquad
 \E R_s^2=(V_s|I|+o(1))L,\qquad \Var R_s^2\ll L\ell .
\]
These estimates follow by the prime number theorem and independence. Likewise
$\E\|Z\|^2=\sum_p\dist(P_{p/L})\log p=L\int\dist(P_x)\dd x+o(L)$,
since the mean squared norm is half the mean squared distance to an independent copy. By bounded local support, $\Var\|Z\|^2+\Var\xi_\J\ll L\ell$, and $\E\xi_\J=0$ by symmetry. Retain the vectors of $\operatorname{supp}(a)$ satisfying \eqref{eq:cut} for which $\|Z\|^2$ and every $R_s^2$ differ from their means by at most $L^{4/5}$. On this set $F$ we have $R_s\gg\sqrt L$ for every selected projection and $|F|\le\exp(O(L/\ell))$ by bounded support. Normalizing $a$ on $F$ gives $\|u-a\|_2=o(1)$ by Chebyshev's inequality.

For a pair $\J,\K\in F$ put
\[
 t_s=\frac{\ip{Z_s(\J)}{Z_s(\K)}}{R_s(\J)R_s(\K)},\qquad
 K_{\J\K}=\prod_s g_{m_s}(t_s)^2,
\]
where Lemma \ref{lem:sphere} is used with parameter $\eta_s$ and eigenvalue $\lambda_s$. Define
\[
 U_{\J\K}=\ip{Z_0(\J)}{Z_0(\K)}
      +\sum_s R_s(\J)R_s(\K)(t_s-\lambda_s).
\]
By the Schur product theorem, $K$ is positive semidefinite, entrywise nonnegative and has diagonal one. Moreover $U\circ K$ is positive semidefinite. Indeed the first term is a Gram term, and each remaining term uses the positive definite functions $(t-\lambda_s)g_{m_s}(t)$ and $g_{m_s}(t)$, followed by diagonal scaling and entrywise multiplication by the other factors. Polarization and concentration give, uniformly on $F$,
\begin{align*}
 U_{\J\K}
 &=\ip{Z(\J)}{Z(\K)}-\sum_s\lambda_s R_s(\J)R_s(\K)\\
 &=L\left(\int_0^\infty\dist(P_x)\dd x
            -\sum_{s=(I,j)}\rho(\eta_s)V_s|I|\right)
          -\tfrac12D(\J,\K)+o(L)\\
 &=\theta L-\tfrac12D(\J,\K)+o(L).
\end{align*}
This is \eqref{eq:distance} with one layer.

For $\K=\J+\ep$ in $F$, only the cut $j=j_p+1$ in the interval containing $p/L$ changes. If selected, its projection satisfies
\[
 m_s(1-t_s)=m_s\frac{\log p-(R_s(\J)-R_s(\K))^2}
                      {2R_s(\J)R_s(\K)}
           =\frac1{2V_s}+o(1).
\]
Indeed only one coordinate changes, so the two squared norms differ by $O(\log p)$, and the norms differ by $O(\ell/\sqrt L)$. Thus this factor of $K$ is $\exp(-\eta_s^2/V_s)+o(1)$ by Lemma \ref{lem:sphere}. All unchanged factors equal one. The same conclusion for an unselected cut with $V_j>0$ holds with $\eta_j=0$. The errors are uniform because the profile is fixed. Inserting the limiting factors, which are bounded by one, we can replace $u$ by $a$ at a cost $\le2\|u-a\|_2$ by Cauchy--Schwarz. Independence yields
\[
 \sum_{\J:\,\J,\J+\ep\in F}
   u_\J u_{\J+\ep}K_{\J,\J+\ep}
   = G_*(P_{p/L},\boldsymbol\eta_{p/L})+o(1).
\]
The signs on each such pair are opposite and the damping factor is $e^{-\ell^2\log p/L}=1+o(1)$. Thus Proposition~\ref{prop:transfer} and the prime number theorem give
\[
 \E_\mu W=1+O(e^{-\ell^2}),\qquad
 \E_\mu(PW)=(J_*+o(1))\frac{L^{1-\sigma}}{\ell}.
\]
The exceptional probabilities in Lemma~\ref{lem:approx} remain power saving under the Gaussian, whose density relative to uniform measure is $O(L)$. Lemma~\ref{lem:extraction} and the same change of measure give the lower bounds $Y\exp(-O(L/\ell))$. Setting all $\eta_j=0$ recovers the case $K_{\J\K}=1$ and the constant $\CD$.

\subsection{Strict gain in the distance quotient}
First we show that $\mathcal D_\sigma^+$ is finite and has the same leading endpoint asymptotics as $\CD$. Cauchy--Schwarz gives
\[
 G_*^2\le D_*
 \sum_{j:V_j>0}\frac{P_{j-1}P_j}{V_j}
      \frac{e^{-2\eta_j^2/V_j}}{1-\rho(\eta_j)} .
\]
Since $ab/(a+b)$ increases in each variable, using $P_{j-1}\le\sum_{i<j}P_i$ and $P_j\le\sum_{i\ge j}P_i$ gives $P_{j-1}P_j\le V_j(P_{j-1}+P_j)$. The second ratio in the sum is bounded uniformly by
$2(1+4\eta_j^2)e^{-8\eta_j^2}\le2$, since $V_j\le1/4$. Thus $G_*^2\le4D_*$. Moreover as $D_*\to0$ the second ratio is at most $1+o(1)$ uniformly. To see this, fix $\varepsilon>0$. For $\eta_j\le\varepsilon$ it is at most $1/(1-\rho(\varepsilon))$. For $\varepsilon\le\eta_j\le1/\varepsilon$ we have $V_j\le D_* /(1-\rho(1/\varepsilon))$, so the ratio tends uniformly to zero. For $\eta_j\ge1/\varepsilon$ use the exponential bound above. Letting $\varepsilon\downarrow0$ proves $G_*^2\le(2+o(1))D_*$ at small cost.

Normalize $\int D_*\dd x=1$. On $0<x\le1$ use $G_*\le1$ and above one use $G_*^2\le4D_*$ with Cauchy--Schwarz, giving an upper bound $1/(1-\sigma)+2/\sqrt{2\sigma-1}$. On $x>1$, splitting at a fixed small value of $D_*$ instead gives at most
$\sqrt{(2+\varepsilon)/(2\sigma-1)}+O_\varepsilon(1)$, since $G_*\le1$ on the larger-cost set of bounded measure. Together with $\mathcal D_\sigma^+\ge\CD$ and Proposition \ref{prop:end} these prove both endpoint equivalences.

For strictness at fixed $\sigma$, take profiles approaching $\CD$, normalized by $\int\dist(P_x)\dd x=1$. There exist $0<a_0<b_0<\infty$, depending only on $\sigma$, such that
\[
 \int_{a_0}^{b_0}x^{-\sigma}\GG(P_x)\dd x\ge\CD/2
\]
for all sufficiently advanced profiles. Indeed the omitted ends are bounded by $a_0^{1-\sigma}/(1-\sigma)$ and $2b_0^{1/2-\sigma}/\sqrt{2\sigma-1}$. If $m$ is a median of $P$, Cauchy--Schwarz on the two sides of $m$ gives
\[
 \GG(P)\le\sqrt{\PP(J<m)}+\sqrt{\PP(J>m)}
 \le 2\sqrt{2\max_j V_j},\qquad J\sim P .
\]
Here the cuts at $m$ and $m+1$ have variances at least half of the respective tail probabilities. Hence by H\"older's inequality on $[a_0,b_0]$ there is a constant $c_\sigma>0$, independent of the profile, such that
\[
 \int_0^\infty\sum_j V_j^2\dd x
 \ge\frac1{64}\int_{a_0}^{b_0}\GG(P_x)^4\dd x
 \ge c_\sigma .
\]
Choose $\eta_j=\varepsilon V_j$ everywhere with $0<\varepsilon<1$. Then $\rho(\eta_j)\ge\eta_j$ and $\eta_j^2/V_j\le\varepsilon^2/4$ for every active cut. Passing to the limit along the profiles gives
\[
 \mathcal D_\sigma^+\ge
 \frac{e^{-\varepsilon^2/4}}{(1-c_\sigma\varepsilon)^{1-\sigma}}
 \CD>\CD
\]
for all sufficiently small positive $\varepsilon$, as claimed.

\section{Frequency of small values in the open strip}\label{sec:counts}
The same moment bound applies in the strip and on the 1-line. We use it again in Section~\ref{sec:upper}.

\begin{lem}\label{lem:tail}
Let $1/2<\sigma\le1$, $z=L^A$ with $A>2$ fixed, and take $U=L$ for $f(n)=n^{-it}$ on any interval of length $Y$ or for $f=\chi$ of prescribed parity modulo a prime $Y=q$. Take $U=Lh$ for $f=\chi_D$ with $Y=X$ and $X<\nu D\le2X$. If $w\asymp U$ and $v\asymp U^{1-\sigma}/\ell$, then the measure or number of points satisfying
\begin{equation}\label{largeblock}
 \left|\sum_{w<p\le z}\frac{f(p)}{p^\sigma}\right|\ge v/2
\end{equation}
is $\ll Y\exp(-c_0 U/\ell)$ for some $c_0>0$.
\end{lem}

\begin{proof}
Take $k=\lfloor c_2 U/\ell\rfloor$ with $c_2>0$ sufficiently small depending on the fixed constants.

For $U=L$ choose $c_2$ so that $z^k\le\sqrt{Y}$. The normalized $2k$th moment is
\[
 \ll k!\left(\sum_{p>w}p^{-2\sigma}\right)^k
\]
by \eqref{dpmean} on the given interval or by \eqref{parity} for characters. In the latter case two products at most $\sqrt q$ cannot sum to $q$, and equality modulo $q$ is ordinary equality. Hence the proportion in \eqref{largeblock} is bounded by
\[
 \ll\left(\frac{4k}{v^2}\sum_{p>w}p^{-2\sigma}\right)^k
 \le\left(\frac{C_\sigma k w^{1-2\sigma}}{v^2\log w}\right)^k
 \le 2^{-k}
\]
after reducing $c_2$.

For $U=Lh$ it is important to use different moments in two ranges. Put $w_1=w\ell^2$. At least one of the sums over $w<p\le w_1$ and $w_1<p\le z$ has modulus at least $v/4$. For the first range extend the sum of the nonnegative even powers to all integers $D$ with $X<\nu D\le2X$, using $(D/p)$ for the odd primes in \eqref{largeblock}. The square products contribute at most
\[
 (1+O(1/X))\frac{(2k)!}{2^kk!}\left(\sum_{w<p\le w_1}p^{-2\sigma}\right)^k
\]
to the moment divided by $X$, by pairing positions. After multiplying by $(4/v)^{2k}$ this is $O(2^{-k})$ for $c_2$ sufficiently small, since $k w^{1-2\sigma}/(v^2\log w)\ll c_2$.

For a nonsquare product $m a^2$ with $m>1$ squarefree use
$(D/m)\1_{(D,a)=1}$ and expand the coprimality condition over $b\mid a$. Choose $2Ac_2<\alpha_0<1/\log2$. Then $\log m\le2k\log z\le\alpha_0 Lh$. For $b>X^{\xi/2}$ use the trivial bound $2X/b$ for the number of multiples. For smaller $b$ coprime to $m$ use Lemma \ref{lem:smooth} with its $\xi,\rho$ on $D=\nu bn$. If $(b,m)>1$ the summand vanishes. There are at most $2^{2k}$ divisors. The resulting contribution to the proportion is
\[
 \ll \left(\frac8v\sum_{w<p\le w_1}p^{-\sigma}\right)^{2k}
      \big(e^{-L/\ell^\rho}+X^{-\xi/2}\big)=o(2^{-k}).
\]
Indeed $\sum_{w<p\le w_1}p^{-\sigma}/v\ll\ell^{2(1-\sigma)}$ for $\sigma<1$ by partial summation and is $O(\ell)$ for $\sigma=1$ by Mertens's estimate on $(w,z]$. The prefactor is $\exp(O(kh))$, absorbed since $h^2=o(\ell^{1-\rho})$.

For the second range choose $k'=\lfloor L/(16 A\ell)\rfloor$. All products of $2k'$ primes are at most $z^{2k'}\le X^{1/8}$. For a nonsquare product $n$ the Jacobi symbol $(D/n)$ is a nonprincipal character of $D$ modulo $n$ and has average $O(n/X)$ over the integer interval by summing complete periods. The total nonsquare contribution to the proportion is
\[
 \ll X^{-7/8}\left(\frac4v\sum_{p\le z}p^{-\sigma}\right)^{2k'}
 \le X^{-3/4+o(1)} .
\]
For the square products the pairing argument gives a bound
\[
 \ll\left(\frac{C k'w_1^{1-2\sigma}}{v^2\log w_1}\right)^{k'}
 \le \left(\frac{C'}{h\ell^{2d}}\right)^{k'}
 \le \exp(-c_3Lh/\ell)
\]
for some $c_3>0$, since $d=2\sigma-1>0$.
\end{proof}

For Theorems~\ref{th:every} and~\ref{th:uncond}, take $U=L$ and $U=Lh$, respectively. The target $v$ for $-\log|F|$ satisfies $v\sim cU^{1-\sigma}/\log U$. Fix $c_1>0$ small enough that
$\sum_{p\le w}p^{-\sigma}\sim w^{1-\sigma}/((1-\sigma)\log w)\le v/3$
for $w=c_1U$. By Lemma~\ref{lem:approx} every point counted satisfies \eqref{largeblock} apart from a power-saving exceptional set. Lemma~\ref{lem:tail} gives both upper bounds, including the varying coefficient in Theorem~\ref{th:uncond}.

\begin{proof}[Proof of Theorem \ref{th:short}]
Write $L_H=\log H$ and $\ell_H=\log_2 H$. We first justify an approximation on $[T,T+H]$ by a prime sum of length $L_H^{A'}$ with $A'$ fixed, outside a set of measure $O(H^{1-\delta})$ for some fixed $\delta>0$. An error $o(L_H^{1-\sigma}/\ell_H)$ suffices throughout, with a possible reduction of the fixed margin between the target and the mean.

\medskip\noindent\emph{Unconditional local approximation.}
Let $\vartheta=1273/4053$. Choose fixed $1/2<\alpha_0<\alpha<\sigma$ sufficiently close to $\sigma$ and then $\xi>0$ sufficiently small that
\[
 H\ge T^{2(\vartheta+2\xi)(1-\alpha_0)+\epsilon/2}.
\]
Put $U=T^{\vartheta+\xi}$ and $I=[T-H/4,T+5H/4]$. The short-interval mean square of Bourgain and Watt \cite[Theorem~3 in the arXiv version]{BW}, by a covering with intervals of length comparable to $U$, gives
\begin{equation}\label{bwlocal}
 \int_I|\zeta(1/2+i(t+v))|^2\dd t\ll (H+U)\log T
 \qquad (|v|\le\log T).
\end{equation}
In particular this estimate also applies when $H<U$.

Let $s=a+it$ with $\alpha_0\le a\le2$, and define
\[
 V(x)=\frac1{2\pi i}\int_{(2)}e^{w^2}x^{-w}\frac{\dd w}{w}.
\]
This is $1+O(x^2)$ at zero and decays faster than any power at infinity by shifting the line of integration. Insert $\zeta(s+w)$ in the integral defining $V(1/U)$ and move the line to $\RE w=1/2-a$. The pole at $1-s$ contributes $O(T^{-100})$ for $t\in I$. The residue at zero is $\zeta(s)$. Cauchy--Schwarz with the Gaussian weight and \eqref{bwlocal} give
\[
 \frac1H\int_I\left|\zeta(s)-\sum_{n\ge1}n^{-s}V(n/U)\right|^2\dd t
 \ll U^{1-2\alpha_0}(1+U/H)\log T+T^{-100}\ll T^{-\delta_2}
\]
for some $\delta_2>0$. The tail $|\Im w|>\log T$ is negligible by polynomial growth. The saving follows from $U^{2-2\alpha_0}/H\le T^{-\epsilon/2}$.

Choose $b>0$ small with $b<\vartheta/3$ and $T^{3b}\le H$. Write $N=T^b$. For $n\le N$ we may replace $V(n/U)$ by one at a pointwise cost $O(N^3/U^2)$. Above $UT^\xi$ the tail is negligible. For a dyadic block $n\asymp M$ between $N$ and $UT^\xi$, \eqref{dpmean} bounds the normalized mean square by
\[
 \ll M^{1-2\alpha_0}(1+M\log T/H)
 \ll T^{-b(2\alpha_0-1)}+T^{-\epsilon/2}\log T.
\]
Summing the blocks gives, uniformly in $a$, for some $\gamma>0$,
\[
 \frac1H\int_I\left|\zeta(s)-\sum_{n\le N}n^{-s}\right|^2\dd t
 \ll T^{-\gamma}.
\]

Take $0<b'<\min(b,\gamma/4)$ and $B(s)=\sum_{n\le T^{b'}}\mu(n)n^{-s}$. The trivial bound $|B(s)|\ll T^{b'}$ preserves a power saving on multiplying the last difference by $B(s)$. In $B(s)\sum_{n\le N}n^{-s}-1$ the coefficients vanish up to $T^{b'}$ by M\"obius inversion and are bounded by the divisor function beyond. Its length is at most $T^{2b}$, so \eqref{dpmean} and $d_2(n)\ll_\delta n^\delta$ show that for some $\gamma'>0$,
\[
 \int_I|\zeta(a+it)B(a+it)-1|^2\dd t\ll H T^{-\gamma'}
 \qquad(\alpha_0\le a\le2).
\]
If a zero with real part at least $\alpha$ occurs within ordinate distance $Z+2$ of $t\in[T,T+H]$, the submean inequality on a disk of radius $(\alpha-\alpha_0)/2$ about that zero gives
\[
 \int_{\alpha_0}^2\int_{|u-t|\le Z+3}
 |\zeta(a+iu)B(a+iu)-1|^2\dd u\dd a\gg_{\alpha,\alpha_0}1 .
\]
The integrand takes value one at the center. Take $Z=L_H^{A'}$ with $A'$ sufficiently large. Integrating over $t$ and using Fubini gives exceptional measure $O((Z+3)HT^{-\gamma'})$. The rectangle argument of Lemma \ref{lem:approx} now gives the required approximation, since $L_H\asymp\log T$.

\medskip\noindent\emph{The shorter range under RH.}
Under RH choose a fixed $B>1/(\sigma-1/2)$ so close to this lower endpoint that $2(1-\sigma)B<2(1-\sigma)/(\sigma-1/2)+\epsilon$. Then choose $1/2<\alpha<\sigma$ with $B(\sigma-\alpha)>1$. The rectangle estimate in Lemma \ref{lem:approx} at $z_0=(\log T)^B$ has error $o(1)$ everywhere in the interval. In particular $z_0^{1-d}\le H^{1-\delta_0}$ for some fixed $\delta_0>0$. We may also take $z_0$ to be the larger of this cutoff and $L_H^{A'}$, decreasing $\delta_0$ if necessary. It remains to remove $L_H^{A'}<p\le z_0$.

Take $A'>8/d$. Split the range into dyadic blocks with left endpoint $U$, truncating the last block. There are $O(L_H)$ blocks. For $U\le H^{1/2}$ take $k=\lfloor L_H/\log(2U)\rfloor$. Applying \eqref{dpmean} with length $H$ to the $k$th power, the proportion on which the block exceeds $L_H^{-2}$ in modulus is
\[
 \ll L_H\big(C_\sigma k L_H^4 U^{-d}\big)^k
 \ll H^{-\delta_1}
\]
for some $\delta_1>0$. Indeed $k\le L_H$, the parentheses are $\le U^{-d/4}$ for large $H$, and $k\log U\gg L_H$. For $U>H^{1/2}$ use \eqref{dpmean} with $k=1$ even if $2U>H$. The corresponding proportion is
\[
 \ll L_H^4 U^{-d}\left(1+\frac{U\log(2U)}H\right)
 \ll L_H^5\left(H^{-d/2}+H^{-\delta_0}\right).
\]
The union bound and the bounded contribution of the higher powers finish the approximation. The sharper bound $O_\sigma(1)$ for its error holds in both cases.

\medskip\noindent\emph{Completion of the proof.} Repeat Proposition \ref{prop:transfer} on $[T,T+H]$ with $L_H,\ell_H$ in place of $L,\ell$ and the Gaussian centered at $T+H/2$. The center affects only the phase of the Fourier transform, and the separation estimate uses only the length $H$. The spherical construction with $y=L_H$ thus gives the same mean at scale $L_H^{1-\sigma}/\ell_H$. The normalized Gaussian costs a factor $O(L_H)$ in the exceptional probability. Lemma \ref{lem:extraction} gives the required measure lower bound. The matching upper bound follows from Lemma~\ref{lem:tail} with $Y=H$ and $z=L_H^{A'}$, since \eqref{dpmean} is independent of the location of the interval.
\end{proof}

\section{Dependence on the real part}\label{sec:endpoints}
We first take the size parameter to infinity for each fixed $\sigma$. We study the limiting constants here and optimize finite profiles in Appendix~\ref{app:finite}.

\begin{prop}\label{prop:end}
With $d=2\sigma-1$ and $D_0=\log(1/d)$, as $\sigma\downarrow1/2$,
\[
 \CE\sim\sqrt{2D_0},\qquad \CD\sim\sqrt{2/d},\qquad
 2^{\sigma-1}\CB\sim\sqrt{2D_0},\qquad
 \CU\sim\sqrt{2/(d\log 2)} .
\]
As $\sigma\uparrow1$, all four displayed quantities are asymptotic to $(1-\sigma)^{-1}$. More precisely,
\begin{align}
 2^{\sigma-1}\CB&=\frac1{1-\sigma}
 +\gamma+2\log\frac{2\Gamma(3/4)}{\Gamma(1/4)}+o(1),\notag\\
 \CU&=\frac1{1-\sigma}+\log\frac2{\log2}+o(1).
 \label{edge}
\end{align}
\end{prop}

\begin{proof}
For a probability vector $P$ let $s=1-\max_j P_j$. Separating the two edges incident to a largest atom and using the arithmetic-geometric mean inequality for the rest gives
\[
 \GG(P)\le\sqrt{2s}+s,\qquad
 \Hent(P)\ge-\log(1-s)\ge s,\qquad
 \dist(P)\ge\tfrac12(1-\textstyle\sum_j P_j^2)\ge s/2 .
\]
Also $\dist(P)\ge s(1-s)$ from the pairs involving a largest atom. Thus $\GG^2\ll\Hent$ and $\GG^2\ll\dist$, and $\GG^2\le(2+o(1))\dist$ as $\dist\to0$. Since $\Hent\ge s\log(1/s)$, we have $\GG^2\le(2+o(1))\Hent/\log(1/\Hent)$ when $\Hent\to0$. Normalize either cost integral to one. On $x\le1$ use $\GG\le1$ and on $x>1$ use Cauchy--Schwarz with $\int_1^\infty x^{-2\sigma}\dd x=1/d$. This proves finiteness. Positivity follows from any nonconstant local law with adjacent atoms on an interval.

For the distance upper bound separate a fixed small-cost range, where $\GG^2\le(2+\eps)\dist$, from its complement on $x>1$, where $\GG\ll_\eps\dist$. For the entropy bound fix $0<\eps<1/2$ and take $R$ sufficiently large. On $x\ge R$ with $\Hent>x^{-1+\eps}$, $x^{-\sigma}\GG\ll\Hent x^{-\eps/2}$. On the remaining range above $R$, Cauchy--Schwarz bounds the integral by
\[
 \left(\frac{2+\eps}{1-\eps}\int_R^\infty\frac{x^{-1-d}}{\log x}\dd x\right)^{1/2}
 =\left(\frac{2+\eps}{1-\eps}(D_0+O_R(1))\right)^{1/2}.
\]
The integral below $R$ is $O_R(1)$ near $1/2$. Letting $\eps\downarrow0$ gives the two upper limits.

For the lower bounds take $P(\pm1)=s/2$, $P(0)=1-s$, so $\GG=\sqrt{2s(1-s)}$ and $\dist=s-s^2/2$. For distance take $s=x^{-2\sigma}$ on $x\ge1$ and zero below. The numerator is $\sqrt2/d+O(1)$ and the denominator before exponentiation is $1/d+O(1)$. For entropy take $x=e^u$, $D_0\le u\le1/(dD_0)$ and $s=e^{-u}/u^2$ there, zero elsewhere. On this range
\[
 \Hent(P_x)=\frac{e^{-u}}u\left(1+O((\log u)/u)\right).
\]
The entropy integral is asymptotic to $D_0$, and the numerator is asymptotic to $\sqrt2 D_0$ by integrating $e^{-du/2}/u$ over this range. In both constructions one may truncate the tails and approximate on compact intervals by step functions for each fixed $\sigma$. This proves the first two equivalences since $d^{-d/2}\to1$ and $D_0^{d/2}\to1$.

For the binary law, the integrand of \eqref{binaryconstant} for $u\ge1$ is
\[
 2^{2-1/\sigma}u^{1-1/\sigma}e^{-(2-1/\sigma)u}(1+O(e^{-2u})).
\]
Putting $a=2-1/\sigma\downarrow0$, the integral of $u^{-1+a}e^{-au}$ on $[1,1/a]$ is asymptotic to $\log(1/a)$ and the remaining tail is bounded. Thus $\Is\sim D_0$. The beta integral gives $\Iu\sim 1/(2d)$, which proves the other two equivalences near $1/2$.

As $\sigma\uparrow1$, the initial upper bound on $x\le1$ and the bounded tail give the upper limit for $\CE,\CD$. Use the uniform law on $\{-n,\ldots,n\}$ on $0<x\le1$ and $\delta_0$ elsewhere. One may first cut off near zero for fixed $\sigma$. For fixed $n$ each cost to the power $1-\sigma$ tends to one, and the gain is $2n/(2n+1)$. Then let $n\to\infty$.

For the constant terms in \eqref{edge}, write $t=1-\sigma$. By \eqref{binaryintegrals} and the corresponding substitution for $C(v)=1-\sqrt{1-v^2}$,
\[
 \Is=\int_0^1\HHb'(v)^{-t/(1-t)}\dd v,\qquad
 \Iu=\int_0^1 C'(v)^{-t/(1-t)}\dd v.
\]
Differentiation at $t=0$ is justified by integrability of small positive and negative powers of both derivatives, from their explicit formulas. Both integrals have value one at zero. Their derivatives there are
\[
 -\int_0^1\log\HHb'(v)\dd v
 =\int_0^\infty\left(\frac1{\sinh u}-\frac1{u\cosh u}\right)\dd u,
 \qquad -\int_0^1\log C'(v)\dd v=\log2.
\]
The first identity follows by $v=\sech u$ and integration by parts. To evaluate the integral insert $u^s$, $s>0$. Expanding the hyperbolic functions gives
\[
 2\Gamma(1+s)(1-2^{-1-s})\zeta(1+s)-2\Gamma(s)\beta(s),
 \qquad \beta(s)=4^{-s}(\zeta(s,1/4)-\zeta(s,3/4)).
\]
For the second term start with $s>1$ and continue to $\RE s>0$. The difference of integrands is $O(u)$ at zero and decays exponentially at infinity. Let $s\downarrow0$ and use $\beta(0)=1/2$ and $\beta'(0)=\log(\Gamma(1/4)/\Gamma(3/4))-\log2$ from the Hurwitz zeta formulas \cite[\S25.11]{DLMF}. This gives $\log2+\gamma-2\beta'(0)$. Including the factors $2^{\sigma-1}$ and $(\log2)^{\sigma-1}$ in the respective constants proves \eqref{edge}.
\end{proof}

In particular, fixing $\beta$ and taking $\kappa=d/2$ in Theorem \ref{th:zeta} when $d$ is sufficiently small yields an admissible coefficient asymptotic to $\sqrt{d\log(1/d)}$ as $\sigma\downarrow1/2$. The limits in \eqref{edge} explain the two quadratic constants at the edge at the level of the variational formulas. They do not justify exchanging the limits in $X$ and $\sigma$.

\section{Short Euler products on the 1-line}\label{sec:reduction}

From now on $\sigma=1$. Write $Y=H,q,Q$ or $X$ as appropriate and put $L=\log Y$, $\ell=\log L$, $h=\log\ell$, $z=L^B$ with $B$ sufficiently large. We use $(F,f(n))=(\zeta(1+it),n^{-it})$ or $(L(1,\chi),\chi(n))$ and $K_0=e^\gamma/\zeta(2)$. For $\tau\sim\ell$ an additive constant in the denominator $\tau$ of $1/(K_0\tau)$ changes the threshold for $-\log|F|$ by order $1/\ell$. We therefore keep the prime powers in
\[
 P_z(f)=-\RE\sum_{p^k\le z}\frac{f(p)^k}{k p^k}
       =\sum_{p\le z}\log|1-f(p)/p|+O(z^{-1/2}).
\]
The tail for $p\le\sqrt z$ is $O(1/z)$ per prime and the remaining higher powers cost $O(\sum_{p>\sqrt z}p^{-2})$. In particular $|P_z|\ll_B\log\ell$.

\begin{lem}\label{one:approx}
Given $0<\delta<1$, take $B> \max(20,40/\delta)$. In either of the following two settings we have, outside the specified exceptional set,
\begin{equation}\label{eq:approx}
 -\log|F|=P_z(f)+O_B(L^{-2}).
\end{equation}
\begin{enumerate}
\item For nonprincipal primitive characters of conductor at most $2Y$, there are $O(Y^\delta)$ exceptions in total.
\item For $Y=H$, $T\ge H\to\infty$ and $t\in[T,T+H]$, the exceptional set has measure $O_{B,\delta}(H^\delta)$, uniformly in $T$.
\end{enumerate}
\end{lem}

\begin{proof}
The first assertion follows from \cite[Proposition 2.2, Eq.~(2.1)]{GSq} with conductor bound $2Y$ and parameter $A=2/\delta$. The relative error is $O_A((\log(2Y))z^{-1/(4A)})$.

For the second assertion we first work with $\zeta(b+it)$, $b>1$. The bounds below are uniform in $b$. Write $I=[T,T+H]$ and apply \eqref{dpmean} with length $H$.

Split $z<p\le H$ into dyadic intervals with left endpoints $U=2^jz$. In each let
\[
 Q_U(t)=\sum_{U<p\le\min(2U,H)} p^{-b-it},\qquad
 k=\lceil L/\log U\rceil,\qquad M=(2U)^k .
\]
Unique factorization bounds the squared coefficient norm of $Q_U^k$ by $k!(C/U)^k$, since each product has at most $k!$ ordered representations. As $U^k\ge H$ and $\log M=O(L)$, \eqref{dpmean} gives
\[
 \frac1H\int_I |Q_U|^{2k}\dd t\ll L(C'k)^k/H .
\]
The set where $|Q_U|>L^{-3}$ has measure $\ll L(C' kL^6)^k$. Summing over the $O(L)$ intervals and using $k\le L/(B\ell)+1$ gives a total of $H^{7/B+o(1)}$. Off this set the sum over the intervening primes is $O(L^{-2})$.

For $R_b(t)=\sum_{p>H}p^{-b-it}$ group the frequencies into intervals of width $1/H$ and put
\[
 b_m=\sum_{\substack{p>H\\ m/H\le\log p<(m+1)/H}}p^{-1}\qquad (m\ge0).
\]
Majorize $\1_I$ by $e^{1/4}\exp(-(t-T-H/2)^2/H^2)$. Taking absolute values after the Gaussian transform and writing $v_+=\max(v,0)$ gives
\[
 H^{-1}\int_I|R_b(t)|^2\dd t
 \ll \sum_{m,n\ge0} b_mb_n e^{-((|m-n|-1)_+)^2/4}
 \ll\sum_m b_m^2 .
\]
Counting integers in each interval gives $b_m\ll H^{-1}$, since a nonempty interval has $e^{m/H}>He^{-1/H}$. In the group $j\le m/H<j+1$, Chebyshev's bound for primes gives $\sum b_m\ll 1/(j+1)$. Consequently
\[
 \sum_m b_m^2\ll\sum_{j\ge0}\min\left(\frac1{H(j+1)},\frac1{(j+1)^2}\right)
 \ll L/H .
\]
The set where $|R_b|>L^{-2}$ has measure $O(L^5)$. Higher powers cost $O(z^{-1/2})$ as above. Let $b\downarrow1$ along a sequence. The logarithm of the modulus converges pointwise because $\zeta$ has no zero on the segment. Fatou's lemma applied to the indicators of errors exceeding twice the preceding bound completes the proof.
\end{proof}

In the even parity class we include the principal character in the average and put it in the exceptional set $\cB$. We use the following consequence of Lemma~\ref{lem:extraction}.
\begin{lem}\label{one:extract}
Suppose that $0\le W\le N$, $\E_\mu W=1+o(\ell^{-2})$ and
$N\mu(\cB)\log\ell=o(1/\ell)$, with \eqref{eq:approx} valid outside $\cB$.
If $\tau\sim\ell$ and for some fixed $\kappa>0$ we have
\[
 \E_\mu(P_zW)\ge\log(K_0\tau)+\kappa/\ell,
\]
then
\[
 \mu\left\{0<|F|\le\frac{\zeta(2)e^{-\gamma}}{\tau}\right\}
 \gg_\kappa \frac{1}{N\ell\log\ell}.
\]
\end{lem}
\begin{proof}
Take $P=P_z$, $v=\log(K_0\tau)$, $M\asymp_B\log\ell$ sufficiently large and $\Delta=\kappa/(2\ell)$ in Lemma~\ref{lem:extraction}. Indeed $v(\E_\mu W-1)=o(1/\ell)$ and the error in \eqref{eq:approx} is $O_B(L^{-2})$.
\end{proof}

Suppose $R>1$ is fixed, $\log y=\ell+O(h)$, and $g$ on $(0,R]$ is bounded and Riemann integrable on every compact subinterval, with $1-g(x)=O(x^\alpha)$ at zero for some $\alpha>0$. Put
\[
 A_R(g)=\int_0^R\big(g(x)-\1_{x\le1}\big)\frac{\dd x}{x}.
\]
The prime number theorem gives
\begin{align}
 &\sum_{p\le y}\log(1+1/p)+\sum_{p\le Ry}\frac{g(p/y)-\1_{p\le y}}p
 \notag\\[-2pt]
 &\hspace{35mm}=\log(K_0\log y)+\frac{A_R(g)+o(1)}{\log y}.
 \label{eq:profile}
\end{align}
Use Mertens' product formula with the classical prime number theorem error for the first sum. In the second, $p\le\sqrt y$ contributes $O(y^{-\alpha/2}\log\ell)$ and $\sqrt y<p<\delta y$ contributes $O_\alpha(\delta^\alpha/\log y)$ by partial summation. On $[\delta,R]$ apply the prime number theorem by upper and lower step approximations to $(g(x)-\1_{x\le1})/x$, then let $\delta\downarrow0$.
Thus if $\E_\mu(P_zW)$ equals the left side of \eqref{eq:profile} up to $o(1/\ell)$, Lemma \ref{one:extract} applies with $\tau=\log y+A_R(g)-\eps$.
\section{Endpoint profiles for characters}\label{one:profiles}
\subsection{The quadratic constants}
For a function $g$ for which the integral exists, write
\[
 A_\infty(g)=\int_0^\infty\big(g(x)-\1_{x\le1}\big)\frac{\dd x}{x}.
\]
Write $\Phi_{\rm b}(z)=\max_{0\le v\le1}\{zv-\HHb(v)\}$. Let $g_{\rm b}(x)$ and $g_{\rm e}(x)$ be the largest maximizers in $\Phi_{\rm b}(1/x)$ and $\Phi(1/x)$, respectively. The binary curve is one on $(0,1]$. For $x>1$ it satisfies
\[
 x=x_{\rm b}(u)=\frac{\sinh u}{u},\qquad g_{\rm b}(x)=\sech u,
\]
by the derivative calculation in Section~\ref{sec:grh}. For either pair $(\Psi,C)=(\Phi_{\rm b},\HHb)$ or $(\Phi,C_*)$, let $g$ be the corresponding maximizer. It is nonincreasing and hence Riemann integrable on every compact subinterval of $(0,\infty)$. Comparison with $v=1$ gives $1-g(x)\le x\log 2$. As $x\to\infty$, comparison with $v=0$ and $C(v)\gg v^2$ give $g(x)\ll 1/x$. In particular $A_\infty(g)$ converges absolutely. Since $\Psi'(z)$ equals the maximizing gain wherever the derivative exists,
\[
 \frac{\dd}{\dd x}\big(x\Psi(1/x)\big)=-C(g(x))
 \quad\text{almost everywhere}.
\]
The function on the left before differentiation is locally absolutely continuous and has limits one at zero and zero at infinity. Thus both cost integrals equal one. Subtracting the two pointwise identities for the maxima gives
\[
 A_\infty(g_{\rm e})-A_\infty(g_{\rm b})=\Delta_{\rm b}.
\]
For $x>1$ the binary maximizer lies in $(0,1)$, where $C_*<\HHb$ by Section~\ref{sec:costs}. This proves strict positivity. The integrand of \eqref{one:gap} is bounded by $\log 2$ near zero and is $O(x^{-2})$ at infinity.

For either increasing curve $x(u)$ with $g(x(u))=\sech u$ used here and below, extend $g$ by one below $x(0+)$ when this endpoint is positive. Integration by parts gives
\begin{equation}\label{eq:hyper}
 A_\infty(g)=\int_0^\infty\log x(u)\,\sech u\tanh u\dd u .
\end{equation}
The jump in the subtracted indicator occurs at $x=1$, where $\log x=0$. For $x_{\rm b}$, the integral is $-\int_0^1\log\HHb'(v)\dd v$, evaluated in the proof of Proposition~\ref{prop:end}. Hence
\begin{equation}\label{one:Ab}
 A_{\rm b}:=A_\infty(g_{\rm b})=\log2+\Cb,\qquad
 A_\infty(g_{\rm e})=\log2+\Cb+\Delta_{\rm b}.
\end{equation}

The gain $\Delta_{\rm b}$ also describes the difference of the two constants in the strip. Indeed
\[
 \frac{\sigma}{1-\sigma}(I_\sigma^+-\Is)
   =\int_0^\infty\big(\Phi(x^{-\sigma})-\Phi_{\rm b}(x^{-\sigma})\big)\dd x
   \longrightarrow\Delta_{\rm b}\qquad(\sigma\uparrow1).
\]
For $\sigma_0\le\sigma<1$ with $\sigma_0>1/2$, the integrand is bounded by $\log2$ on $(0,1]$ and by $O(x^{-2\sigma_0})$ on $[1,\infty)$. Since $\Is\to1$, also $I_\sigma^+\to1$. The mean value theorem applied to the power $\sigma$ and \eqref{edge} give
\[
 2^{\sigma-1}\mathcal B_\sigma^+
 =\frac1{1-\sigma}+\Cb+\Delta_{\rm b}+o(1).
\]

\subsection{Quadratic characters}
Take $Y=X$, $\log y=\ell+O(h)$ and $R>1$ fixed. In both families $D\equiv5\pmod8$ and $\chi_D(p)\ne0$ for $p\le Ry$. Suppose that $W\ge0$, $\E_\mu W=1+O(\ell^{-3})$ and
\[
 -\E_\mu(\chi_D(p)W)=g(p/y)\1_{p\le Ry}+O(\ell^{-3})\qquad(2<p\le z)
\]
with $g$ as in \eqref{eq:profile}. The formula also holds at $2$, since $1-g(2/y)\ll y^{-\alpha}$. In the terms of degree at least two, replacing $\chi_D(p)$ by $-1$ up to $y$ and omitting $p>y$ costs
\[
 \ll \sum_{p\le\sqrt y}\frac{y^{-\alpha/2}+\ell^{-3}}{p^2}
       +\sum_{p>\sqrt y}p^{-2}=o(1/\ell).
\]
Indeed at small primes even powers equal one and odd powers equal $\chi_D(p)$. The linear errors total $O_B(\ell^{-3}\log\ell)$. Completing the prime powers up to $y$ costs $O(z^{-1/2})$, so \eqref{eq:profile} gives
\begin{equation}\label{eq:mainmean}
 \E_\mu(P_z W)=\log(K_0\log y)+\frac{A_R(g)+o(1)}{\log y}.
\end{equation}

\begin{proof}[Proof of Theorem~\ref{one:grh}]
Take $0<\lambda'<\lambda$, $y=\lambda'L\ell$ and the prime average of Section~\ref{sec:grh} with $\epsilon=-1$. Apply Lemma~\ref{lem:hyb} to $x_p=-\chi_D(p)$ for $2<p\le Ry$ with gains $g_{\rm e}(p/y)$. The unit cost integral gives total cost at most $(\lambda'+o(1))L$, so $W\le\|\widehat W\|_1\le X^{\lambda'+o(1)}$. As in Section~\ref{sec:grh}, GRH bounds the discrepancy in the mean and after each insertion by $X^{\lambda'-1/2+o(1)}$. For $p>Ry$ every product after insertion is nontrivial. Hence \eqref{eq:mainmean} holds.

Since $\log y=\ell+h+\log\lambda'$, \eqref{one:Ab} gives the required margin of $\eps/2$ in the denominator for $\lambda'$ sufficiently close to $\lambda$ and then $R$ sufficiently large. Lemmas~\ref{one:approx} and~\ref{one:extract} with $\delta<1-\lambda'$ give at least $X^{1-\lambda'+o(1)}$ primes, each of mass $O(L/X)$. Taking the binary cost and $g_{\rm b}$ gives the reference bound.
\end{proof}

\begin{proof}[Lower bound in Theorem~\ref{one:quad}]
Take $y=cLh$, $0<c<1/\log2$, and the uniform measure on $\D_\nu$ in Section~\ref{sec:sieving}. Use \eqref{weight} with $\epsilon=-1$ and $\PO=\{p:2<p\le Ry\}$.
Choose the probabilities $t_p=t(p/y)$ with
\[
 t(x)=\frac12\left(1-\frac{x}{\sqrt{1+x^2}}\right),\qquad
 g(x)=\frac1{\sqrt{1+x^2}}.
\]
This maximizes $2\sqrt{t(1-t)}-2xt$ on $[0,1/2]$. Direct integration gives
\[
 \int_0^\infty t(x)\dd x=\tfrac12,\qquad
 A_\infty(g)=\lim_{a\downarrow0}
 \left(\int_a^\infty\frac{\dd x}{x\sqrt{1+x^2}}+\log a\right)=\log 2.
\]
Choose $\beta>0$ with $c(1+2\beta)<1/\log2$. By the prime number theorem and independence, $\E\log n_S\le(1/2+o(1))y$ and $\Var\log n_S\ll_R y\log y$. Retaining $\log n_S\le(1/2+\beta)y$ gives $\|u-a\|_2\ll_{R,\beta}\sqrt{(\log y)/y}$ and $N\le2^{\pi(Ry)}=\exp(O_R(Lh/\ell))$. Each modulus in \eqref{binarymean} has $P^+(m)\le L^B$ and $\log m\le(1+2\beta)y+B\ell$. Thus \eqref{eq:sieved} with $A=B$ and $c(1+2\beta)<\alpha<1/\log2$ absorbs $N$, since $h=o(\ell^{1-\rho})$. This proves the hypotheses of \eqref{eq:mainmean}.

The shift beyond $\ell+\log h$ is $\log c+A_R(g)$. Take $c$ close enough to $1/\log2$ and then $R$ large enough that the shift exceeds $\log(2/\log2)-\eps/2$. Lemmas~\ref{one:approx} and~\ref{one:extract} with $\delta=1/4$ give $X\exp(-O_\eps(Lh/\ell))$ discriminants. Section~\ref{sec:upper} gives the upper bound.
\end{proof}

\subsection{Almost all prime moduli}\label{sub:diagonal}
We use the notation of Section~\ref{sec:entropy}. The local laws now have infinite support, so we must bound the heights of the retained rationals.

Take $Y=Q$, $0<\lambda'<\lambda<1$, $y=\lambda'L\ell$ and $\cP=\{p:p\le Ry\}$. For $x>0$ define a symmetric unit vector on $\Z$ by
\begin{equation}\label{eq:intlaw}
 x=x_{\Z}(u)=\frac{\sinh^3u}{u\cosh(2u)},\qquad
 v_j(x)=\sqrt{\tanh u}\,e^{-u|j|},\qquad u>0.
\end{equation}
The logarithmic derivative $3\coth u-1/u-2\tanh(2u)$ is positive, since $\coth u>1/u$ and $\coth u>\tanh(2u)$. Thus $x_{\Z}$ increases from zero to infinity. Geometric series give
\[
 g(x)=\sum_j v_jv_{j+1}=\sech u,\qquad
 \Hent_{\Z}(x)=-\sum_j v_j^2\log v_j^2
 =\log\coth u+\frac{2u}{\sinh(2u)}.
\]
Differentiating gives $\dd g/\dd u=x_{\Z}(u)\dd\Hent_{\Z}/\dd u$. Since $x\Hent_{\Z}(x)$ vanishes at both endpoints, integration by parts yields
$\int_0^\infty\Hent_{\Z}(x)\dd x=1$. This identity is the analogue of the binary entropy normalization above. We make no optimality claim for the law on $\Z$.

Let $a_\J=\prod_{p\le Ry}v_{j_p}(p/y)$. As before, retain the set $F$ where $I(\J)=-\log a_\J^2\le\E I+L^{3/4}$ under the law $a_\J^2$, and normalize to a vector $u_\J$. At zero, $x_{\Z}(u)\sim u^2$, $1-g(x)=O(x)$ and $\Hent_{\Z}(x)\ll 1+|\log x|$. Thus
\[
 \E I=\frac{y}{\log y}\left(\int_0^R\Hent_{\Z}(x)\dd x+o(1)\right)
 \le(\lambda'+o(1))L.
\]
Indeed the primes up to $\sqrt y$ contribute $O(\sqrt y\log y)$, and partial summation bounds the range $\sqrt y<p<\delta y$ by $O(\delta(1+|\log\delta|)y/\log y)$. Each coordinate has bounded information variance, since the only random term is $2u|j|$ and $\E j^2=2e^{-2u}/(1-e^{-2u})^2$. Chebyshev's inequality and the mass of each retained point give
\[
 \|u-a\|_2\ll_R L^{-1/4},\qquad N=|F|\le\exp(\E I+L^{3/4})\le Q^{\lambda'+o(1)}.
\] Moreover, on $F$,
\[
 \sum_p 2u(p/y)|j_p|\ll L,\qquad
 \sum_p |j_p|\log p\ll_R L\sqrt y\log y<L^5 ,
\]
where $u(x)$ is the inverse in \eqref{eq:intlaw}. The first bound uses $-\log\tanh u\ge0$, and the second uses $u(p/y)\gg_R y^{-1/2}$.

Define
\[
 W(\chi)=\left|\sum_{\J\in F}\epsilon_\J u_\J \chi(r_\J)\right|^2\le N .
\]
Apply the congruence argument of Section~\ref{sec:matrixweight} to $1\le n\le z$. The logarithmic height bound is now $O(L^5)$, so each unequal pair contributes for at most $O(L^4)$ primes $q$. The total absolute error in retaining only exact equalities, summed over $n$ and $q$, is $\ll z L^4(\sum_\J u_\J)^2\le Q^{\lambda'+o(1)}$. Thus it is $O(L^{-3})$ per modulus outside $O(Q^\lambda)$ primes for both parities.

For these good primes, \eqref{parity} gives $\E_{\nu,q}W=1+O(L^{-3})$. The equality $p^k r_\J=r_\K$ forces $p\in\cP$ and $\K=\J+k\ep$, where $\ep$ is a coordinate unit vector. In particular $\epsilon_\J\epsilon_\K=(-1)^k$, so that
\begin{equation}\label{eq:diag}
 \E_{\nu,q}(P_zW)=
 \sum_{\substack{p^k\le z\\p\le Ry}}
 \frac{(-1)^{k+1}}{k p^k}
 \sum_{\J} u_\J u_{\J+k\ep}+O(L^{-3}).
\end{equation}
Using the product vector $a$ in place of $u$ costs $O(\|u-a\|_2\log\ell)=o(1/\ell)$ by Cauchy--Schwarz. The first powers in \eqref{eq:diag} give $g(p/y)$. For all higher powers, the triangle inequality for translations gives
\begin{equation}\label{eq:shift}
 1-\sum_jv_jv_{j+k}=\tfrac12\sum_j(v_j-v_{j+k})^2
 \le k^2\left(1-\sum_jv_jv_{j+1}\right).
\end{equation}
Using $1-g(x)\ll x$ for $p\le\sqrt y$ and the trivial bound for larger $p$, the cost of replacing these correlations by one is $o(1/\ell)$. Restoring all higher powers for $p\le y$ costs $O(y^{-1}+z^{-1/2})$. This proves \eqref{eq:mainmean} by \eqref{eq:profile}.

\begin{proof}[Proof of Theorem \ref{one:almost}]
Since $x_{\Z}(u)/x_{\rm b}(u)=\sinh^2u/\cosh(2u)$, substituting $t=\sech u$ in \eqref{eq:hyper} gives
\begin{align*}
 A_\infty(g)&=A_{\rm b}+\int_0^1\log\frac{1-t^2}{2-t^2}\dd t\\
 &=A_{\rm b}+2\log2-2\sqrt2\log(1+\sqrt2)=\Cz .
\end{align*}
Choose $\lambda'$ sufficiently close to $\lambda$ and then $R$ sufficiently large. The difference between $\log_j Q$ and $\log_j q$ is $o(1)$ for $j=2,3$. Thus \eqref{eq:mainmean} gives the required margin. Taking $\delta<1-\lambda'$ in Lemma \ref{one:approx} absorbs all exceptional primitive characters as well as the single principal character. Lemma \ref{one:extract} gives at least $Q^{1-\lambda'+o(1)}\ge Q^{1-\lambda}$ characters in each parity.
\end{proof}

\begin{rem}
The geometric law gives a closed form for $\Cz$. To see that its shift can be increased, modify $P_j(x)=v_j(x)^2$ on $1\le x\le2$ by transferring mass $\delta/2$ from each of $2,-2$ to $1,-1$, respectively, for fixed sufficiently small $\delta>0$. On this compact interval the modified probabilities stay positive. The derivative of $\GG$ in coordinate $P_j$ is $(v_{j-1}+v_{j+1})/(2v_j)=\cosh u$ for $|j|\ge1$. Thus the gain changes by $O(\delta^2)$ uniformly, whereas the entropy changes by $\delta\log(P_2/P_1)+O(\delta^2)=-2u\delta+O(\delta^2)$. If $B_\delta$ is the new entropy integral, then $B_\delta=1-2\delta\int_1^2u(x)\dd x+O(\delta^2)$. Replacing the modified law at $x$ by its value at $B_\delta x$ restores cost one and gives shift $\Cz-\log B_\delta+O(\delta^2)>\Cz$. The information variance stays bounded. The bound on the height follows from the same estimate on $2u|j|$ up to an additive $O(1)$ per modified coordinate, with $u$ evaluated at the dilated argument. Thus the proof applies with this strictly larger shift.
\end{rem}

\section{Signed subsets and the endpoint correlation}\label{one:kernels}
For $Y=H$ or $q$ we use the probability measures and the weight of Proposition~\ref{prop:transfer} with $z=L^B$. Its uniform identity \eqref{eq:transfer} applies to every prime power up to $z$.
In particular $\E_\mu W=1+O(e^{-\ell^2})$. On the exact equalities for $n=p^k$, the exponential factor differs from one by at most $\ell^2\log z/L$. Extending $u$ by zero and interpreting all terms with an endpoint outside $F$ as zero, we obtain
\begin{equation}\label{eq:matrixmean}
 \E_\mu(P_zW)=
 \sum_{\substack{p^k\le z\\p\in\cP}}
 \frac{(-1)^{k+1}}{k p^k}
 \sum_\J u_\J u_{\J+k\ep} K_{\J,\J+k\ep}+o(1/\ell).
\end{equation}
Indeed, the sum of the absolute scalar weights is $O_B(\log\ell)$.

The spherical factor of our weight will be supplied by Lemma~\ref{lem:sphere}. For other groups of coordinates we need a kernel on vectors with entries $0,1,-1$ that couples neighboring support sizes. We derive it next.

\subsection{Subset spaces and adjacent layers}
We record the normalization of the subset polynomials, since their values between different layers will be essential. Let $\mathcal V_s$ be the real functions on the $s$-subsets of $[N]=\{1,\ldots,N\}$, with counting inner product. Put
\[
 (U_sf)(T)=\sum_{\substack{S\subset T\\|S|=s}}f(S)
 \quad(|T|=s+1),\qquad D_{s+1}=U_s^*,\qquad D_0=0.
\]
Counting extensions and deletions gives
$D_{s+1}U_s-U_{s-1}D_s=(N-2s)I$, with the second term zero at $s=0$. In particular $U_s$ is injective for $s<N/2$. For $0\le k\le N/2$ put
\[
 \HH_k=\ker D_k,\qquad h(N,k)=\dim\HH_k=\binom Nk-\binom N{k-1},
\]
using zero for a binomial coefficient with a negative lower index. For $k\le s\le N-k$ let
\[
 (L_{k,s}f)(S)=\sum_{\substack{A\subseteq S\\|A|=k}}f(A)
 =\frac{(U_{s-1}\cdots U_k f)(S)}{(s-k)!},
\]
where an empty operator product is the identity. On $\HH_k$, the commutator yields
\[
 D_s L_{k,s}f=(N-s-k+1)L_{k,s-1}f\quad(s>k),\qquad
 \|L_{k,s}f\|^2=\binom{N-2k}{s-k}\|f\|^2 .
\]
For the norm identity use $U_{s-1}L_{k,s-1}=(s-k)L_{k,s}$ and induction. The images for distinct degrees are orthogonal by lowering the higher degree once past its initial layer. Their dimensions sum to $\binom Ns$.

Choose one orthonormal basis $(f_a)_a$ of $\HH_k$ for all $s$ and define
\[
 c(N,s,k)=\frac{h(N,k)\binom{N-2k}{s-k}}{\binom Ns},\qquad
 e_k(S)=\frac{(L_{k,s}f_a(S))_a}{\sqrt{c(N,s,k)}} .
\]
Permutation invariance and the norm identity make $e_k(S)$ a unit vector. When $S\subset T$ and $|T|=s+1$, average over the $s$-subsets of $T$. The inner product is constant over them, so
\begin{align}
 \ip{e_k(S)}{e_k(T)}
 &=\frac{s+1-k}{s+1}\sqrt{\frac{c(N,s+1,k)}{c(N,s,k)}}\notag\\
 &=\sqrt{\left(1-\frac{k}{s+1}\right)\left(1-\frac{k}{N-s}\right)} .
 \label{eq:adjacent}
\end{align}

On a single layer set $v=|S\cap T|$ and $Q_k^{N,s}(v)=\ip{e_k(S)}{e_k(T)}$. Suppress the superscripts temporarily. The matrix $Q_k$ is the orthogonal projection onto $L_{k,s}\HH_k$ multiplied by $\binom Ns/h(N,k)$. Thus for independent uniform $S,T$,
$\E Q_kQ_j=\1_{k=j}/h(N,k)$ and $Q_k(s)=1$. The polynomial $Q_k$ has degree $k$ and leading coefficient $1/(k!\,c(N,s,k))$. Indeed the matrix with entries $\binom vk$ equals $L_{k,s}L_{k,s}^*$. Decomposing $\mathcal V_k$ as above and using
$L_{k,s}L_{j,k}=\binom{s-j}{k-j} L_{j,s}$ shows that the degree $k$ part is $c(N,s,k)Q_k$, with lower degrees handled by induction.

Write $h_k=h(N,k)$ and $c_k=c(N,s,k)$. Leading coefficients, orthogonality and evaluation at $s$ now give
\begin{align*}
 vQ_k&=A_k Q_{k+1}+(s-A_k-C_k)Q_k+C_k Q_{k-1},\\
 A_k&=(k+1)c_{k+1}/c_k,\qquad C_k=A_{k-1}h_{k-1}/h_k,
\end{align*}
with missing boundary terms set to zero. All coefficients are nonnegative, because the left side is a Schur product of positive semidefinite matrices and the right side is its expansion in orthogonal projections with positive normalizations.

If both sets contain a specified point, delete it. At interior degrees,
\begin{equation}\label{eq:branch}
 Q_k^{N,s}(v)=p_k Q_k^{N-1,s-1}(v-1)
 +(1-p_k)Q_{k-1}^{N-1,s-1}(v-1),
\end{equation}
where
\[
 p_k=\frac{c(N-1,s-1,k)}{c(N,s,k)}
 =\frac{h(N-1,k)}{h(N,k)}\frac{N(s-k)}{s(N-2k)} .
\]
Under the conditioning, the mass at $v$ is proportional to $v$ times its former mass. Orthogonality therefore removes all degrees at most $k-2$. Comparing leading coefficients and evaluating at $v=s$ proves \eqref{eq:branch}. Positivity under restriction gives $0\le p_k\le1$.

\subsection{Signed subsets}
For $\xi,\xi'\in\{0,\pm1\}^n$ with supports $S,T$ of size $s$, put
\[
 u=\sum_i\xi_i\xi'_i,\qquad v=|S\cap T|,\qquad
 \sum_i|\xi_i-\xi'_i|=2s-u-v.
\]
For $0\le r\le s$ and $0\le k\le\min(s-r,n-s)$ define a unit vector $b_{r,k}(\xi)$ in a direct sum indexed by $r$-subsets $R$ of $[n]$. Its component at $R\subseteq S$ is
$\binom sr^{-1/2}\xi_R e_k(S\setminus R)$, where $\xi_R=\prod_{i\in R}\xi_i$, and the other components vanish. Use the same basis on $[n]\setminus R$ for all allowed $s$. On one layer the Gram kernel is
\[
 P_{r,k}(\xi,\xi')=\binom sr^{-1}
 \sum_{\substack{R\subseteq S\cap T\\|R|=r}}
 \xi_R\xi'_R Q_k^{n-r,s-r}(v-r).
\]
This matrix is the orthogonal projection of rank $m_{r,k}=\binom nr h(n-r,k)$ onto the corresponding space of functions, multiplied by $2^s\binom ns/m_{r,k}$. To see this, summing over signs kills cross terms between distinct $R$. For fixed $R$ the remaining columns are orthogonal of the same length by the lift norm formula on the remaining $n-r$ coordinates. The diagonal entries of the Gram matrix are one, fixing the multiplier. The ranks sum to $2^s\binom ns$ by the subset decomposition and the binomial theorem. The projection spaces for distinct indices are mutually orthogonal. For different sign sets this follows by summing over signs, and for a common sign set it follows from orthogonality of the lifted spaces of distinct degrees. Thus for $i=(r,k)$ and $j=(r',k')$, on two independent uniform signed subsets of size $s$ we have
\[
 \E(P_i P_j)=\frac{\1_{i=j}}{m_i}.
\]

Multiplication by $v$ preserves $r$ and has the preceding tridiagonal recurrence with $(N,s)$ replaced by $(n-r,s-r)$ and $rI$ added. For multiplication by $u$, first take an extra index outside $R$. Applying \eqref{eq:branch} on the residual coordinates, the coefficients pointing to $(r+1,k)$ and $(r+1,k-1)$ are
\begin{equation}\label{eq:up}
 (s-r)p_k,\qquad (s-r)(1-p_k),
\end{equation}
with $p_k$ for $(n-r,s-r)$. Each enlarged set has $r+1$ possible preimages, and the normalization changes the total to $s-r$. An extra index inside $R$ removes it from the sign monomial. For a fixed remaining sign set the sum depends only on the residual intersection size, so it expands in the residual subset polynomials. These transitions are determined by self-adjointness. If $M_{ji}$ is the coefficient of $P_j$ in $uP_i$, then $\E(uP_iP_j)=M_{ji}/m_j=M_{ij}/m_i$, so
\[
 M_{ij}=M_{ji}m_i/m_j .
\]
This describes all transitions at interior indices. The coefficients are nonnegative, either by these formulas or by the Schur product theorem applied to the Gram kernels $u$ and $v$.

\begin{lem}\label{lem:signed}
Let $0<b<1$, $a>0$ and $0<d<\min(b-a,1-b)$. Put
\[
 A_0=\sqrt{1-a-d},\quad B_0=\sqrt d,\quad C_0=\sqrt a,\quad
 m=b-a-d,\quad l=1-b-d
\]
and define
\begin{equation}\label{eq:triple}
 U=2C_0\frac{mA_0+lB_0}{1-a-2d},\qquad
 V=b-\frac{ml}{(A_0+B_0)^2},\qquad G=\frac{ml}{b(1-b)}.
\end{equation}
On the union of all layers $|s/n-b|\le n^{-1/5}$, for all sufficiently large $n$, there is a positive semidefinite kernel $K$ with entries in $[0,1]$ and diagonal one. There are numbers $\lambda_n\to U+V$, independent of $s$, such that on each single layer
\begin{equation}\label{eq:signedpsd}
 \big((u+v-n\lambda_n)K(\xi,\xi')\big)_{\xi,\xi'}\succeq0 .
\end{equation}
If $\xi$ and $\xi'$ differ by a single change $0\leftrightarrow\pm1$, then $K(\xi,\xi')=G+o(1)$ uniformly.
\end{lem}

\begin{proof}
Use the common rectangle of degrees $|r-an|,|k-dn|\le n^{1/3}$. All its indices and their neighbors are interior for large $n$. Compress multiplication by $(u+v)/n$ to this rectangle, with matrix $M_s$. Conjugate by $D_0=\diag(m_i^{-1/2})$ to get $D_0M_sD_0^{-1}$. This matrix is symmetric, with each off-diagonal entry the geometric mean of the two transition coefficients.

We compute the limiting row sums. For $v/n$ the upward and downward coefficients before symmetrization tend to
\[
 \frac{A_0^2ml}{(1-a-2d)^2},\qquad
 \frac{B_0^2ml}{(1-a-2d)^2}.
\]
Indeed in the residual space, with $N=n-r$ and $s'=s-r$, the upward coefficient before division by $n$ is
\[
 (k+1)\frac{h(N,k+1)}{h(N,k)}
 \frac{(s'-k)(N-s'-k)}{(N-2k)(N-2k-1)} .
\]
The downward coefficient follows by reversal. The diagonal tends to $b$ minus the two limits. Adding the two geometric means therefore gives row sum $V+o(1)$ at interior points, using $A_0^2-B_0^2=1-a-2d$.

For $u/n$, the forward coefficients in \eqref{eq:up} divided by $n$ tend to
$mA_0^2/(1-a-2d)$ and $lB_0^2/(1-a-2d)$. The dimension ratios $m_{r,k}/m_{r+1,k}$ and $m_{r,k}/m_{r+1,k-1}$ tend to $a/A_0^2$ and $a/B_0^2$, respectively. The four symmetrized transitions therefore give row sum $U+o(1)$. All these limits are uniform over the permitted layers and rectangle wherever the indicated transitions are present.

Take the entrywise minimum of the symmetric matrices over all permitted $s$. The resulting nonnegative symmetric matrix $M_0$ has largest eigenvalue $\lambda_n=U+V+o(1)$. The upper bound follows from row sums, and the constant vector gives the lower bound since the relative size of the boundary is $O(n^{-1/3})$. Take a nonnegative eigenvector, apply $D_0^{-1}$, and normalize its entries $c_i$ to sum to one. The dimensions $m_i$ are independent of the layer. Thus $M_sc\ge\lambda_n c$ entrywise on every layer.

Define $g=\sum_i c_iP_i$, using the inner products of the vectors $b_{r,k}$ also between layers. For each fixed layer the expansion of $((u+v)/n-\lambda_n)g$ has nonnegative coefficients inside the rectangle by the preceding inequality and outside it by nonnegativity of the transitions. It is therefore positive semidefinite there. Set $K=g^2$ entrywise. The Schur product theorem proves \eqref{eq:signedpsd}. On the entire union $g$ is a convex combination of Gram kernels of unit vectors, so $K$ has all the other asserted positivity properties.

Finally let $S\subset T$ with sizes $s,s+1$ and agreement of signs on $S$. Applying \eqref{eq:adjacent} after deleting $R$ gives
\[
 P_{r,k}(\xi,\xi')=
 \sqrt{\frac{s+1-r}{s+1}}
 \sqrt{\left(1-\frac{k}{s-r+1}\right)\left(1-\frac{k}{n-s}\right)}
 =\sqrt G+o(1)
\]
uniformly in the rectangle. Squaring the convex combination proves the last assertion.
\end{proof}

\section{The common weight on the 1-line}\label{sec:assembly}

For $x>0$ let $v(x)=(v_j(x))_{j\in\Z}$ be a symmetric nonnegative unit vector of finite support. Suppose that it is piecewise constant with finitely many pieces on each compact subinterval of $(0,\infty)$, that $v=\delta_0$ for $x>R$ with fixed $R>1$, and that
\begin{equation}\label{eq:assume}
 v_j(x)=0\ \ (|j|>Cx^{-1/3}),\qquad
 1-G(x)\ll x^{2/3},\qquad G(x)=\sum_j v_j(x)v_{j+1}(x)
\end{equation}
for $0<x\le R$. Give $J$ the law $\PP_x(J=j)=v_j(x)^2$ and write $J'$ for an independent copy. Define $X(j)$ to have pairs of coordinates $(\1_{j\ge k},\1_{j\le-k})$ for $k\ge1$, and put $Z_x(j)=X(j)-\E_x X(J)$. Then
\[
 \|Z_x(j)-Z_x(i)\|^2=|j-i|,\qquad
 d(x)=\E_x\|Z_x(J)\|^2=\tfrac12\E_x|J-J'|.
\]
For $Y_k(j)=\1_{j\ge k}-\1_{j\le-k}$ put $b_k=\PP_x(|J|\ge k)$. The same distance is $\sum_{k\ge1}|Y_k(j)-Y_k(i)|$, and $d(x)=\sum_{k\ge1}(b_k-b_k^2/2)$.

Choose finitely many disjoint half-open intervals in $(0,R]$, bounded away from zero, on each of which $v$ is constant. Write $\cI$ for their union. Outside $\cI$ put $d_*=d$ and $G_*=G$. Each chosen interval is of one of the following two types.

\medskip\noindent\emph{Spherical projections.}
Choose finitely many orthonormal directions $e_i$ in the coordinate space of $Z_x$, set $f_i(j)=\ip{Z_x(j)}{e_i}$ and require $V_i=\E_x f_i(J)^2>0$. With fixed $\eta_i>0$ put
\begin{align}
 d_*&=d-\sum_i\rho(\eta_i)V_i,\notag\\
 G_*&=\sum_j v_jv_{j+1}
 \exp\left(-\sum_i\frac{\eta_i^2(f_i(j+1)-f_i(j))^2}{V_i}\right).
 \label{eq:sphprofile}
\end{align}
Here $\sum_iV_i\le d$ by orthogonality.

\medskip\noindent\emph{Signed subsets.}
Select finitely many thresholds $k$ with $0<b_k<1$. For each, choose the parameters of Lemma \ref{lem:signed} with $b=b_k$ and denote its three numbers by $U_k,V_k,G_k$. Put $G_k=1$ at unselected thresholds and define
\begin{align}
 d_*&=d+\sum_{k\ {\rm selected}}
 \left(b_k-\frac{U_k+V_k}{2}-(b_k-b_k^2/2)\right),\notag\\
 G_*&=2\sum_{k\ge1}v_{k-1}v_kG_k .
 \label{eq:sigprofile}
\end{align}
The diagonal in \eqref{eq:signedpsd} shows $b_k-(U_k+V_k)/2\ge0$.

Define the quantities
\begin{equation}\label{eq:cost}
 A_*=A_R(G_*),\qquad B_*=\int_0^R d_*(x)\dd x,\qquad
 C_{\rm edge}=A_*-\log B_* .
\end{equation}
The bounds \eqref{eq:assume} show absolute convergence at zero, since $d(x)\ll x^{-1/3}$. Near zero $G(x)\to1$, so the support is nontrivial there and $B_*>0$.

\begin{prop}\label{prop:weight}
For every choice above and $0<\theta<1$ fixed, both probability spaces of Section \ref{sec:transfer} admit a weight $0\le W\le\exp(O(L/\ell))$ satisfying
\[
 \E_\mu W=1+O(e^{-\ell^2}),\qquad
 \E_\mu(P_zW)=\log(K_0\ell)+\frac{C_{\rm edge}+\log\theta+o(1)}{\ell}.
\]
\end{prop}

\begin{proof}
Set $y=\theta L/B_*$, $\cP=\{p:p\le Ry\}$, and $a_\J=\prod_p v_{j_p}(p/y)$. Under the product law $a_\J^2$ form
\[
 Z(\J)=\bigoplus_{p\in\cP}\sqrt{\log p}\,Z_{p/y}(j_p).
\]
Its squared distance is $D(\J,\K)$. A spherical direction on one interval gives a projection $Z_i$ with coordinates $\sqrt{\log p}\,f_i(j_p)$ over the primes of that interval. Each selected threshold in a signed interval gives a projection $Z_i$ onto the corresponding coordinate pairs, together with the signed vector $\xi^{(i)}=(Y_k(j_p))_p$. These projections are mutually orthogonal. Write $Z_0$ for the orthogonal complement and $R_i=\|Z_i\|$. If the associated interval is $I_i$, its prime count is $n_i\sim y|I_i|/\log y$.

\medskip\noindent\emph{Truncation.}
Keep the points in the support at which $\|Z\|^2$ and all $\|Z_i\|^2$ differ from their means by at most $y^{3/4}$, and at which each signed support size $s_i$ satisfies $|s_i/n_i-b_k|\le n_i^{-1/5}$. Impose \eqref{eq:cut} in both settings. All the squared norms have variance bounded by
\[
 \ll\sum_{p\le Ry}(y/p)^{2/3}\log^2p\ll y\log y,
\]
by independence and \eqref{eq:assume}. The same bound holds for $\xi_\J$, which has mean zero by symmetry. The signed support counts are binomial with means $n_i b_k$. The omitted mass is thus
$O(y^{-1/2}\log y+\sum_i n_i^{-3/5}+L^{-3/5}\ell)$.
Restrict to the retained set $F$ and normalize to $u$. It follows that
\[
 \|u-a\|_2\ll y^{-1/4}\sqrt{\log y},\qquad
 \log |F|\le\sum_{p\le Ry}\log(1+2C(y/p)^{1/3})\ll y/\log y.
\]
The last estimate follows by splitting at $\sqrt y$ and using partial summation. All constants here may depend on the fixed choice of intervals and projections.

\medskip\noindent\emph{Positivity and distance.}
For a spherical projection put $t_i=\ip{Z_i(\J)}{Z_i(\K)}/(R_i(\J)R_i(\K))$ and use the factor $g_{n_i}(t_i)^2$ of Lemma \ref{lem:sphere}. The norms are nonzero since $\E R_i^2\sim y|I_i|V_i$. For each signed projection use the kernel from Lemma \ref{lem:signed}. The entrywise product of all factors is $K$. It is positive semidefinite on $F$, has diagonal one and is entrywise nonnegative.

Group points into layers according to all the signed support sizes. There are at most $\prod_i(n_i+1)=L^{O(1)}$ layers. On one layer define a matrix $U$ by
\begin{align*}
 U_{\J\K}={}&\ip{Z_0(\J)}{Z_0(\K)}
 +\sum_{i\ {\rm spherical}}\big(\ip{Z_i(\J)}{Z_i(\K)}
       -\lambda_i R_i(\J)R_i(\K)\big)\\
 &+\frac{\log y}{2}\sum_{i\ {\rm signed}}(u_i+v_i-n_i\lambda_i).
\end{align*}
Here $u_i,v_i$ are the signed inner product and the intersection size in Lemma \ref{lem:signed}, and each $\lambda_i$ is the corresponding finite-dimensional eigenvalue. The complement is a Gram term. The spherical term after multiplication by its kernel is positive semidefinite by Lemma \ref{lem:sphere}, the Schur product theorem and diagonal scaling by $R_i$. The signed term uses \eqref{eq:signedpsd}. Multiplying by the other factors and summing gives $U\circ K\succeq0$ on this layer.

The prime number theorem gives $\E\|Z\|^2=y\int_0^R d(x)\dd x+o(y)$, with $p\le\delta y$ contributing $O(\delta^{2/3}y)$ by partial summation. A signed projection has mean squared norm $(b_k-b_k^2/2)y|I_i|+o(y)$. For the complement and spherical terms use polarization and concentration of the squared norms. Each spherical correction subtracts $(\rho(\eta_i)V_i+o(1))y|I_i|$. For a signed projection,
\[
 \frac{u_i+v_i-n_i\lambda_i}{2}
 =s_i-\frac{n_i\lambda_i}{2}
   -\frac12\sum_{p/y\in I_i}|Y_k(j_p)-Y_k(k_p)|.
\]
Replacing $\log y$ by $\log p$ in the distance costs $O(n_i)=o(y)$. The first two terms multiplied by $\log y$ equal
$(b_k-(U_k+V_k)/2)y|I_i|+o(y)$. Consequently
\[
 U_{\J\K}=yB_*-\tfrac12D(\J,\K)+o(y)
          =\theta L-\tfrac12D(\J,\K)+o(L)
\]
uniformly on every layer. We may apply Proposition \ref{prop:transfer}.

\medskip\noindent\emph{Adjacent correlations.}
Consider $\K=\J+\ep$ with both endpoints in $F$. For a spherical direction over the interval containing $p/y$ let $\Delta f=f_i(j_p+1)-f_i(j_p)$. Then
\[
 1-t_i=\frac{(\Delta f)^2\log p-(R_i(\J)-R_i(\K))^2}
                 {2R_i(\J)R_i(\K)} .
\]
The difference of the norms is $O(\log y/\sqrt y)$ since only one coordinate changed. Thus $n_i(1-t_i)=(\Delta f)^2/(2V_i)+o(1)$. Squaring the polynomial of Lemma \ref{lem:sphere} gives exactly the limiting factor of \eqref{eq:sphprofile}. For signed subsets one threshold changes by $0\leftrightarrow\pm1$. If the threshold is selected, its kernel is $G_k+o(1)$ by Lemma \ref{lem:signed}. This gives the factors in \eqref{eq:sigprofile}. All unchanged factors equal one. Uniformity on the retained endpoints and Cauchy--Schwarz now yield
\[
 \sum_{\J}u_\J u_{\J+\ep}K_{\J,\J+\ep}
 =G_*(p/y)+O(\|u-a\|_2)+\1_{p/y\in\cI}\,o(1).
\]
Indeed we first insert the limiting local factor, then replace $u$ by $a$ at cost at most $2\|u-a\|_2$, and sum using independence. Since $\sum_{p/y\in\cI}1/p=O(1/\log y)$, the accumulated error in the first powers is $o(1/\ell)$.

For higher powers over $\cI$ the total scalar weight is $O(1/y)$. Elsewhere the kernel equals one on the relevant pairs. Apply \eqref{eq:shift} and \eqref{eq:assume} to replace their correlations by one at cost
\[
 \ll\|u-a\|_2+y^{-2/3}\sum_p p^{2/3}\sum_{\nu\ge2}\nu p^{-\nu}=o(1/\ell).
\]
The remaining summation is as in Section \ref{sub:diagonal}. Equations \eqref{eq:matrixmean} and \eqref{eq:profile} give $\log(K_0\log y)+(A_*+o(1))/\log y$. Substituting $\log y=\ell+\log\theta-\log B_*$ proves the proposition.
\end{proof}

\begin{proof}[Lower bounds in Theorems~\ref{one:zeta} and~\ref{one:fixed}]
Choose the profile of Appendix~\ref{app:cert} and then $\theta<1$ with $C_{\rm edge}+\log\theta>0.62727$. By Lemma~\ref{one:approx} with $\delta=1/2$, the exceptional probability is $O(q^{-1/2})$ for characters, including the principal character, and $O(LH^{-1/2})$ for the Gaussian. Proposition~\ref{prop:weight} and Lemma~\ref{one:extract} with $\tau=\ell+c$, $c\le0.62727$, give probability at least $\exp(-O_c(L/\ell))$ in either case. Returning to ordinary length costs at most a factor $O(L)$.
\end{proof}

\section{Frequency and simultaneous small values on the 1-line}\label{sec:upper}
We complete the proofs of Theorems \ref{one:zeta}, \ref{one:fixed} and \ref{one:quad}. Write $\tau=\ell+c$ in the first two cases and $\tau=\ell+\log h+c$ in the third, with $c$ fixed. Let $w=e^{\tau-1}$. Outside the exceptional set in Lemma \ref{one:approx}, $|F|\le\zeta(2)e^{-\gamma}/\tau$ implies
\[
 \left|\sum_{w<p\le z}\frac{f(p)}p\right|\ge\frac1{2\ell}.
\]
Indeed the primes up to $w$ contribute at most
$\sum_{p\le w}\log(1+1/p)=\log(K_0(\tau-1))+o(1/\ell)$ to $P_z$, and the remaining higher powers cost $O(1/w)$. The difference of the two logarithmic thresholds is $(1+o(1))/\ell$.

Here $w\asymp L$ for an interval or a fixed modulus, and $w\asymp Lh$ for fundamental discriminants. Apply Lemma~\ref{lem:tail} with $\sigma=1$, $A=B$ and $v=1/\ell$. With $U=L$ or $Lh$ respectively, the bound is $\ll Y\exp(-c_0U/\ell)$. The exceptional measure or count from Lemma~\ref{one:approx} with $\delta=1/2$ is negligible. Together with Sections~\ref{one:profiles} and~\ref{sec:assembly} this proves the three theorems.
\begin{proof}[Proof of Corollary \ref{one:interval}]
Take $Y=H$, $I=[T,T+H]$ and write $F(t)=-\log|\zeta(1+it)|$ and $P_v(t)=P_v(n\mapsto n^{-it})$. Let $E_{c,a}$ denote the set of centers in the corollary. We have
\[
 |F'(t)|\le\left|\frac{\zeta'}{\zeta}(1+it)\right|
 \ll \begin{cases}
   (\log T)^2\le H^{2/(2+\eta)}&\text{unconditionally},\\
   \log_2 T\le H^{1/(1+\eta)}&\text{under RH}.
 \end{cases}
\]
The first estimate follows from the zero-free region and the local partial fraction formula \cite[Theorems 3.8 and 9.6(A)]{Tit}. The second follows from Theorem~\ref{one:rh}, proved independently in Section~\ref{one:pointwise}. Denote the respective exponents of $H$ by $\theta<1$.

Choose $a'>a$ and $\delta>0$ so that
$(1+\delta)^2(a')^2/4<0.62727-c$. Take $0<\delta_1<1-\theta$ and $B>\max(40/\delta_1,1+\delta)$. Put $y=L^{1+\delta}$ and $z=L^B$. We first show that for some $\xi>0$ and all $t\in[T+1,T+H-1]$ outside a set of measure $O(H^{1-\xi})$,
\begin{equation}\label{eq:mesh}
 \max_{|v|\le1}|F(t+v)-P_y(t+v)|\ll\ell^{-2}.
\end{equation}
Since $|P_z'|\le\sum_{n\le z}\Lambda(n)/n\ll_B\ell$, a grid in $[-1,1]$ of spacing at most $H^{-\theta}\ell^{-2}$ suffices to pass from \eqref{eq:approx} to a uniform bound $O(\ell^{-2})$ for $F-P_z$. The union of the $O(H^\theta\ell^2)$ translates of the exceptional set from Lemma~\ref{one:approx} costs $O(H^{\theta+\delta_1}\ell^2)$ in measure.

To shorten the polynomial, the higher powers in $P_z-P_y$ cost $O(y^{-1/2})$. With $k=\lfloor L/(2\log z)\rfloor$, \eqref{dpmean} gives
\[
 H^{-1}\int_I\left|\sum_{y<p\le z}p^{-1-it}\right|^{2k}\dd t
 \ll k!(C/y)^k .
\]
Thus the set where the modulus exceeds $\ell^{-2}$ has measure
$\ll H(Ck\ell^4/y)^k\le H^{1-\delta/(2B)+o(1)}$. Now $|(P_z-P_y)'|\ll_B\ell$, so a grid of spacing at most $\ell^{-3}$ with $O(\ell^3)$ points suffices. Combining both estimates gives \eqref{eq:mesh} for any $0<\xi<\min(1-\theta-\delta_1,\delta/(2B))$.

By Theorem \ref{one:zeta} the set $S$ of interior points with $F(t)\ge \log(K_0(\ell+0.62727))$ and \eqref{eq:mesh} has measure at least $H\exp(-O(L/\ell))$. By the prime number theorem,
\[
 |P_y''(u)|\le\sum_{n\le y}\frac{\Lambda(n)\log n}{n}
 =(\tfrac12+o(1))(1+\delta)^2\ell^2=:2D_0 .
\]
For $t\in S$ let $r'=a'/\ell^{3/2}$ and let $v_0$ be the nearest point in $[-r',r']$ to $P_y'(t)/(2D_0)$. Taylor's formula gives
\[
 P_y(t+v)\ge P_y(t)+P_y'(t)v-D_0v^2\ge P_y(t)-D_0(r')^2
 \quad (|v-v_0|\le r').
\]
For an interior vertex this follows by completing the square. For a vertex to the right we have $0\le v\le2r'$ and $P_y'(t)\ge2D_0r'$, and the other case follows by reflection. As $2r'<1$, \eqref{eq:mesh} gives throughout this interval
\[
 F(t+v)\ge \log(K_0(\ell+0.62727))-\frac{(1+\delta)^2(a')^2+o(1)}{4\ell}>\log(K_0(\ell+c)).
\]
Every center within $r'-r$ of $t+v_0$ belongs to $E_{c,a}$. Integrating first over centers and then reversing the order gives
\[
 2(r'-r)\meas S
 \le\int_S\int_{|u-t|\le2r'}\1_{E_{c,a}}(u)\dd u\dd t
 \le4r'\meas E_{c,a}.
\]
This proves the lower bound for the measure. Taking $w=0$ in the maximum and applying Theorem~\ref{one:zeta} gives the upper bound.
\end{proof}

\section{A limitation of the distance argument}\label{sec:limit}
The constant for Theorems \ref{one:zeta} and \ref{one:fixed} can depend on the choice of the matrix. We give an upper bound for the weighted diagonal expression in a class containing the constructions above. This restriction concerns the method alone.

\begin{prop}\label{prop:limit}
In the notation of Section \ref{sec:transfer}, allow arbitrary finite prime and exponent sets, and let $K$ include any damping. Assume $K\succeq0$ with nonnegative entries and diagonal one. Suppose there are $M$ layers with $\log M=o(L/\ell)$, and on every layer a real symmetric matrix $U$ satisfying uniformly
\[
 U\circ K\succeq0,\qquad U_{\J\K}\le(1+o(1))L-\tfrac12D(\J,\K).
\]
For a nonnegative unit vector $u$ set $g_p=\sum_\J u_\J u_{\J+\ep}K_{\J,\J+\ep}$, taking $g_p=0$ for $p\notin\cP$. With $w=L/\ell$ we have
\[
 S=\sum_{p>w}g_p^2\le(4+o(1))L/\ell.
\]
If $\E_\mu(P_z W)$ is given up to $o(1/\ell)$ by the diagonal sum in \eqref{eq:matrixmean} for this $K$, then
\[
 \E_\mu(P_z W)\le\log(K_0\ell)+\frac{1+\log 2+o(1)}{\ell}.
\]
\end{prop}

\begin{proof}
Let $B_{\J\K}=u_\J u_\K K_{\J\K}$ and $t_p=g_p\1_{p>w}$. The matrix $B$ is positive semidefinite of trace one. For $r\ge0$ define
\[
 I_m(x)=\sum_{\nu\ge0}\frac{(x/2)^{2\nu+m}}{\nu!(\nu+m)!},\quad
 C_r(\J,\K)=\prod_{p\in\cP}I_{|j_p-k_p|}(rt_p).
\]
The expansion of $e^{x\cos\phi}$ into Fourier coefficients $I_{|m|}(x)$ shows that $C_r\succeq0$. Let $Z(r)$ be the sum of the entries of $B\circ C_r$ and $Z_0(r)$ the corresponding sum over pairs in the same layer. On the product of circles with normalized Haar measure,
$\sum_{\J,\K}B_{\J\K}e^{\iu(\J-\K)\cdot\phi}$ is a probability density. Under this law $Z(r)$ is the moment generating function of $\sum_pt_p\cos\phi_p$. Thus $\log Z$ is convex and $(\log Z)'(0)=S$. Entrywise nonnegativity and Cauchy--Schwarz on the layer sums of Gram vectors give
$0<Z_0(r)\le Z(r)\le M Z_0(r)$.

Multiply each layer inequality by $C_r$ entrywise, take the quadratic form with $u$ and sum. It follows that
\[
 \frac1{Z_0(r)}
 \sum_{\J,\K\ {\rm in\ the\ same\ layer}}
 B_{\J\K}C_r(\J,\K)D(\J,\K)\le(2+o(1))L.
\]
Positive terms have equal coordinates at every $p\le w$. From the series, for $x>0$ we have
\[
 \frac{I_m'(x)}{I_m(x)}
 =\frac m x+\frac{I_{m+1}(x)}{I_m(x)}
 \le\frac m x+\frac{x}{2(m+1)}.
\]
Ignoring identically vanishing terms gives
$(\log Z_0)'(r)\le(2+o(1))L/(r\log w)+rS/2$ for $0<r\le1$. For fixed $0<\delta<1$ it follows that
\begin{align*}
 \delta S&\le \log Z(1)-\log Z(1-\delta)\\
 &\le\log M+\frac{(2+o(1))L}{\log w}\log\frac1{1-\delta}
     +\frac{\delta S}{2}.
\end{align*}
Let $Y\to\infty$ and then $\delta\downarrow0$ to obtain the first assertion.

For $p\le w$ include all higher powers, with total error $O(z^{-1/2})$. The diagonal contribution at $p$ is $\E\log|1+e^{\iu\phi_p}/p|\le\log(1+1/p)$ under the preceding law, using an independent uniform angle for a missing prime. For $p>w$ keep the linear term at cost $O(1/w)$. Set $V=2L$. Since $0\le g_p\le1$, maximizing $g/p-g^2/(2V)$ on $[0,1]$ yields
\[
 \sum_{p>w}\frac{g_p}p\le\frac S{2V}
 +\sum_{w<p\le V}\left(\frac1p-\frac1{2V}\right)
 +\frac V2\sum_{p>V}\frac1{p^2}.
\]
The prime number theorem gives
$-(\pi(V)-\pi(w))/(2V)+(V/2)\sum_{p>V}p^{-2}=o(1/\ell)$.
Also $S/(2V)\le(1+o(1))/\ell$. Mertens' formula now gives the upper bound
$\log(K_0\log V)+(1+o(1))/\ell$, as claimed.
\end{proof}

The entropy argument of Theorem \ref{one:almost} uses an average over the moduli to remove unwanted pairs. It therefore avoids the layer condition in Proposition \ref{prop:limit}. The proposition leaves open the possibility of exploiting cancellation among off-diagonal terms at a prescribed modulus or height.

\section{A pointwise estimate on the 1-line under RH}\label{one:pointwise}
\begin{proof}[Proof of Theorem~\ref{one:rh}]
We write $x=(\log t)^2$, $B=\log x=2\log_2 t$ and $D(s)=-\zeta'(s)/\zeta(s)$. For $s=\alpha+it$ with $1\le\alpha\le2$, put $a=\alpha-1/2$ and $v=\alpha-1$. All estimates in the proof are uniform in $\alpha$.

\medskip\noindent\emph{A smoothed explicit formula.}
Let $U_\alpha$ be a sum of three independent exponential random variables with rates $2a,\alpha,\alpha$. Put $W_\alpha(u)=\PP(U_\alpha\le u)$ and $V_\alpha(u)=1-W_\alpha(u)$. Its Laplace transform in the form needed below is
\[
 K_\alpha(w)=\int_0^\infty W_\alpha(u)e^{-wu}\dd u
 =\frac{2a\alpha^2}{w(w+2a)(w+\alpha)^2}\qquad(\RE w>0).
\]
The density is $O(u^2e^{-\alpha u})$ by convolution, since all rates are at least $\alpha$. Hence $V_\alpha(u)+|V_\alpha'(u)|\ll(1+u^2)e^{-\alpha u}$ for $u\ge0$. Inversion gives
\[
 I_\alpha(t)=\sum_{n\le x}\frac{\Lambda(n)}{n^s}W_\alpha(\log(x/n))
   =\frac{1}{2\pi i}\int_{(1)} D(s+w)x^wK_\alpha(w)\dd w.
\]
Move to $\RE(s+w)=1/B$. The pole at $w=0$ is the only pole of $K_\alpha$ crossed. Its other poles have $\RE(s+w)\le0$. The pole of $\zeta$ contributes $O(t^{-4})$. Counting zeros with multiplicity, we obtain
\begin{equation}\label{one:explicit}
 D(s)=I_\alpha(t)+\sum_{\rho}x^{\rho-s}K_\alpha(\rho-s)
      +O(B^2/\log t).
\end{equation}
Indeed the local partial fraction formula \cite[Theorem 9.6(A)]{Tit} and RH give $D(1/B+i\tau)\ll\log(2+|\tau|)$. On this line the kernel is $O((B^{-1}+|\Im w|)^{-3})$ for $|\Im w|\le1$ and $O(|\Im w|^{-4})$ otherwise. The new integral is $O(B^2\log t/x)$. To justify the move, choose horizontal sides with $\Im(s+w)$ at distance $\gg1/\log|\Im(s+w)|$ from every zero ordinate, using the $O(\log(2+|\tau|))$ bound for their number in a unit interval. The logarithmic derivative on these sides is $O(\log^2|\Im(s+w)|)$.

\medskip\noindent\emph{The contribution of the zeros.}
For $\rho=1/2+i\gamma_\rho$ put $y_\rho=\gamma_\rho-t$. Then
\[
 |K_\alpha(\rho-s)|=\frac{2a\alpha^2}{(a^2+y_\rho^2)(1/4+y_\rho^2)}.
\]
By the Hadamard product for the completed function $\xi$ and Stirling's formula, for $1/2\le c\le3/2$,
\[
 S(c)=\sum_\rho\frac{c}{c^2+y_\rho^2}
 =\RE\frac{\xi'}{\xi}(1/2+c+it)
 =\tfrac12\log(t/(2\pi))-\RE D(1/2+c+it)+O(t^{-1}),
\]
where the derivative of the remainder is also $O(t^{-1})$. On the circles about $2+it$ with radii $1-1/B$ and $5/4$, absolute convergence and the local partial fraction formula give bounds $O(B)$ and $O(\log t)$ for $D$, respectively. RH ensures analyticity on the larger disk. The three-circles theorem at radius $1+1/B$ gives $O(B)$ since the exponent of the outer bound is $O(1/B)$. Cauchy's estimate then gives $S(c)=\tfrac12\log t+O(B)$ and $S'(c)=O(B^2)$.

For $a>1/2$ partial fractions now give
\[
 \sum_\rho |K_\alpha(\rho-s)|
 =\frac{2a\alpha^2}{a^2-1/4}\left(2S(1/2)-\frac{S(a)}a\right)
 =2\alpha\log t+O(B^2).
\]
Here $a+1/2=\alpha$. The derivative estimate makes the error uniform as $a\downarrow1/2$, and the assertion at equality follows by continuity. Since $x^{-a}=x^{-v}/\log t$, \eqref{one:explicit} implies
\begin{equation}\label{one:zeros}
 |D(s)-I_\alpha(t)|\le2\alpha x^{-v}+O(B^2/\log t).
\end{equation}

\medskip\noindent\emph{The contribution removed by smoothing.}
For $v>0$ the exponential moment equals
$\E e^{vU_\alpha}=(1+2v)(1+v)$. Therefore
\[
 \int_0^\infty e^{vu}V_\alpha(u)\dd u
 =\frac{\E e^{vU_\alpha}-1}{v}=2\alpha+1
\]
with the same value by continuity at $v=0$. For $f(r)=r^{-\alpha}V_\alpha(\log(x/r))$ on $[1,x]$ we have $|f(r)|+r|f'(r)|\ll x^{-\alpha}(1+B^2)$. Partial summation with the RH estimate $\sum_{p\le r}\log p=r+O(\sqrt r\log^2(2r))$ gives
\begin{align}
 \sum_{p\le x}\frac{\log p}{p^\alpha}V_\alpha(\log(x/p))
 &=x^{-v}\int_0^B e^{vu}V_\alpha(u)\dd u+O(B^4/\sqrt x)\notag\\
 &=(2\alpha+1)x^{-v}+O(B^4/\sqrt x).\label{one:removed}
\end{align}
The omitted tail contributes $O(B^2/x)$. At $\alpha=1$, combine \eqref{one:zeros} and \eqref{one:removed} using nonnegativity of the weights to obtain
\begin{align*}
 |D(1+it)|
 &\le \sum_{n\le x}\frac{\Lambda(n)}n-3+2+O(B^4/\sqrt x)\\
 &= B-\gamma-1+O(B^4/\sqrt x).
\end{align*}
The last equality follows from the RH prime number theorem by partial summation, with the constant determined by $D(1+w)=1/w-\gamma+O(w)$ as $w\downarrow0$.

\medskip\noindent\emph{Integration and the reciprocal.}
For $p\le x$ let
\[
 c_p=(\log p)\int_1^2 p^{-\alpha}V_\alpha(\log(x/p))\dd\alpha .
\]
We have $0\le c_p\le1/p$ and $c_p\ll B^3/x$. Integrating \eqref{one:zeros} horizontally, starting from the absolutely convergent series for $\log\zeta(2+it)$, gives
\begin{align*}
 \log|\zeta(1+it)|
 &=\sum_{p\le x}\left(\log|1-p^{-1-it}|^{-1}-c_p\cos(t\log p)\right)+E,\\
 |E|&\le \int_0^1 2(1+v)x^{-v}\dd v+O(B^4/\sqrt x).
\end{align*}
Indeed the unweighted integral for $p^j\le x$ and the corresponding term at $2+it$ sum to $p^{-j(1+it)}/j$. The series at $2+it$ beyond $x$ costs $O(1/x)$. The smoothing error for higher powers is
$\ll (B^2/x)\sum_{p^j\le x,\,j\ge2}\log p\ll B^4/\sqrt x$.
Restoring $p^j>x$ for $p\le x$ costs $O(x^{-1/2})$ by splitting at $\sqrt x$.

Put $A_+(p)=-\log(1-1/p)$ and $A_-(p)=\log(1+1/p)$. With either sign the summand above is bounded above by $A_\pm(p)-c_p+2c_p$ for $p\le\sqrt x$. For $p>\sqrt x$ use $1/p-c_p\ge0$ in the linear term to obtain $A_\pm(p)-c_p+O(p^{-2})$. The total additional error is $O(B^3/\sqrt x)$. Integrating \eqref{one:removed} thus yields
\begin{align*}
 \pm\log|\zeta(1+it)|&\le\sum_{p\le x}A_\pm(p)
   +\int_0^1 \big(2(1+v)-(3+2v)\big)x^{-v}\dd v+O(B^4/\sqrt x)\\
 &=\sum_{p\le x}A_\pm(p)-\frac1B+O(B^4/\sqrt x).
\end{align*}
Finally the two Mertens sums are $\log(e^\gamma B)$ and $\log(K_0B)$, respectively, up to $O(B^2/\sqrt x)$ by partial summation under RH and $1+1/p=(1-p^{-2})/(1-1/p)$. Exponentiation proves the result.
\end{proof}

\appendix
\section{Optimizing the intervals of a finite profile}\label{app:finite}

For $\CE,\mathcal E_\sigma^+,\CD$ and $\mathcal D_\sigma^+$, consider a finite list of costs and gains $(C_i,G_i)_{i=0}^n$ starting at $(0,0)$, with positive increments and strictly decreasing slopes $s_i=\Delta G_i/\Delta C_i$. Set $x_i=s_i^{1/\sigma}$, $x_{n+1}=0$ and $S_\sigma=\sum_{i=1}^n\Delta G_i\,s_i^{(1-\sigma)/\sigma}$. The supremum of the quotient over this list is $S_\sigma^\sigma/(1-\sigma)$.

Indeed, state $i$ on $(x_{i+1},x_i]$ and state zero above $x_1$ maximize $x^{-\sigma}G-C$ pointwise, since increment $i$ is nonnegative precisely for $x\le x_i$. Summing increments gives
\[
 \int_0^\infty C(x)\dd x=\sum_i\Delta C_i x_i=S_\sigma,\qquad
 \int_0^\infty x^{-\sigma}G(x)\dd x=\frac{S_\sigma}{1-\sigma}.
\]
Dilate each competitor to the same cost and integrate the pointwise comparison. Cutting off at $x=\delta$ and letting $\delta\downarrow0$ leaves the supremum unchanged. A second cost with $K_0=0$ has integral $\sum_i\Delta K_i x_i$, whose ratio to $S_\sigma$ is invariant under dilation.
\section{A certificate for the common constant}\label{app:cert}

We construct a profile satisfying \eqref{eq:assume} for which
$C_{\rm edge}>0.62727$ in \eqref{eq:cost}. The supplementary file
\texttt{endpoint/weights.txt} lists all the integers specifying the
profile on a finite partition. The command
\texttt{python3 endpoint/certificate.py} checks the data and the
inequalities below using integer square roots and rational arithmetic
from the Python standard library. The proof requires only this
particular profile and makes no optimality assumption.

\subsection{The two ends of the profile}
Put $r=101/100$, $J=1218$, $K=1470$, $x_0=r^{-J}$ and $R=r^K$.
Use $\delta_0$ for $x\ge R$. On $0<x<x_0$ take
\[
 m=\lceil 2x^{-1/3}\rceil,\qquad
 v_j=\frac{(m-|j|)_+}{\sqrt{S_m}},\qquad
 S_m=\frac{m(2m^2+1)}{3}.
\]
There are no projections on these two ranges.
The squared differences of consecutive coordinates give
$1-G=m/S_m$. For independent random variables $Z,Z'$ of law $v_j^2$,
the triangle inequality and a finite sum give
\[
 1-G\le \frac38 x^{2/3},\qquad
 d=\tfrac12\E|Z-Z'|\le\E|Z|
 =\frac{m(m^2-1)}{2(2m^2+1)}
 \le \frac12 x^{-1/3}+\frac14 .
\]
Hence the total loss at the left endpoint in $1+A_*-B_*$ is at most
\begin{equation}\label{eq:cert-tail}
 \int_0^{x_0}\left(\frac{1-G(x)}x+d(x)\right)\dd x
 \le \frac{21}{16}r^{-812}+\frac14r^{-1218}.
\end{equation}
The right endpoint contributes zero. The intervals of constancy of
$m$ accumulate only at zero.

\subsection{The finite partition}
For $-J\le i<K$ the row with index $i$ specifies the cell
$[r^i,r^{i+1})$. Before the vertical bar the row contains $i$ followed by
nonnegative integers $w_0,w_1,\ldots$ with $w_0>0$, extended by zeros.
Set
\[
 S=w_0^2+2\sum_{j\ge1}w_j^2,\qquad
 v_j=\frac{w_{|j|}}{\sqrt S},\qquad
 p_j=\frac{w_j^2}{S}\ (j\ge0),\qquad T_k=\sum_{j\ge k}p_j.
\]
The unmodified distance and gain are
\[
 d=2\sum_{k\ge1}T_k(1-T_k),\qquad
 G=\frac2S\sum_{k\ge1}w_{k-1}w_k .
\]
For $i<-610$ or $i\ge422$ these are used without projections and
the part after the bar is empty. On every other cell we make the
following modifications, using a separate interval for each cell.

\medskip\noindent\emph{Spherical projections.}
For $-610\le i<-58$ the two successive blocks of nine integers after
the bar specify an odd and an even direction, respectively. Divide
each entry by $10^{12}$ to obtain $a_1,\ldots,a_9$ and set $a_k=0$
for $k>9$. For each direction put
\[
 D=\sum_{k\ge1}a_k^2,\quad F_j=\sum_{1\le k\le j}a_k,\quad
 W=\sum_{j\ge1}p_jF_j^2
   -2\1_{\rm even}\left(\sum_{j\ge1}p_jF_j\right)^2.
\]
The verifier checks $D,W>0$. The coordinate pairs of the unit
direction are $(a_k,-a_k)/\sqrt{2D}$ in the odd case and
$(a_k,a_k)/\sqrt{2D}$ in the even case, so the two directions are
orthogonal. The values before centering at $j$ and $-j$ have
squared modulus $F_j^2/(2D)$ for $j>0$. Only the even direction
can have nonzero mean. Thus the variance in \eqref{eq:sphprofile}
is $V=W/D$.

Take $\eta=\sqrt{2W}$. The distance is reduced by
\[
 \rho(\eta)V=\sqrt{\frac{8W}{1+8W}}\,\frac WD
\]
for each direction. On each of the two reflected edges at level
$k$ its contribution to the exponent loss in \eqref{eq:sphprofile}
is $\eta^2 a_k^2/(2DV)=a_k^2$. If $t$ is the sum of the two losses,
use $e^{-t}\ge\max(0,1-t+t^2/2-t^3/6)$ in the gain.

\medskip\noindent\emph{Signed subsets.}
For $-58\le i<422$ the row contains twelve weights. The three pairs
of integers after the bar correspond to thresholds $k=1,2,3$.
The pair $(0,0)$ leaves that threshold unchanged. Otherwise divide
by $10^{15}$ to obtain $(a,d)$ in Lemma~\ref{lem:signed}, with
$b=2T_k$. The verifier checks $0<b<1$, $a>0$ and
$0<d<\min(b-a,1-b)$. Apply \eqref{eq:triple} and
\eqref{eq:sigprofile}, leaving all higher thresholds unchanged.
In particular the reduction of the original distance at this
threshold is $(U+V-b^2)/2$.

\subsection{Verification of the bound}
In the spherical reduction and in each of $A_0,B_0,C_0$ of
\eqref{eq:triple}, replace a square root $\sqrt u$ by
$10^{-22}\lfloor\sqrt{10^{44}u}\rfloor$.
This gives lower bounds on the spherical reduction and on $U,V$.
For $V$ the denominator $(A_0+B_0)^2$ decreases, so the subtracted
term increases. The signed gain factor in \eqref{eq:triple} is exact.
Thus on every cell we have rational bounds $g_i^-\le G_*$ and
$d_i^+\ge d_*$. With $U_0=10^{11}$ the verifier checks that the
indices occur once each in order and gives
\begin{align*}
 P_*&=\sum_{i=-J}^{K-1}\lfloor U_0g_i^-\rfloor-JU_0
       =6\,312\,591\,883\,335,\\
 Q_*&=\sum_{i=-J}^{K-1}\left(1+
       \lfloor U_0r^i(r-1)d_i^+\rfloor\right)
       =100\,020\,192\,250.
\end{align*}
Each cell has logarithmic length $\log r$ and ordinary length
$r^i(r-1)$. Exactly $J$ cells lie below $1$. Put $z_0=1/201$.
Since $r=(1+z_0)/(1-z_0)$,
\[
 h_-=2(z_0+z_0^3/3+z_0^5/5)<\log r .
\]
As $P_*>0$, the cell bounds, \eqref{eq:cert-tail} and
$\log B_*\le B_*-1$ give
\[
 C_{\rm edge}\ge1+A_*-B_*
 \ge 1+\frac{h_-P_*-Q_*}{U_0}
       -\frac{21}{16}r^{-812}-\frac14r^{-1218}
 >0.62727 .
\]
The last comparison is rational. The finite partition together
with the left endpoint construction satisfies \eqref{eq:assume}.
All projections are fixed independently of $Y$, so the number of
layers in Proposition~\ref{prop:weight} is bounded by a fixed
power of $L$.

\end{document}